\documentclass[a4paper,12pt]{amsart}

\usepackage{graphicx} 

\usepackage[utf8]{inputenc}
\usepackage[T1]{fontenc}
\usepackage{lmodern}
\usepackage[english]{babel}
\usepackage{microtype}
\usepackage{stackengine}
\usepackage{comment}

\usepackage[a4paper, left=2.5cm, right=2.5cm, top=3cm, bottom=2cm]{geometry}

\usepackage{amsmath,amssymb,amsfonts,amsthm}
\usepackage{mathtools,accents, upgreek,xcolor}
\usepackage{mathrsfs,aliascnt,braket,bm,esint}
\usepackage{graphicx} 

\usepackage{etoolbox}
\makeatletter
\patchcmd{\@maketitle}
  {\ifx\@empty\@dedicatory}
  {\ifx\@empty\@date \else {\vskip3ex \centering\footnotesize\@date\par\vskip1ex}\fi
   \ifx\@empty\@dedicatory}
  {}{}
\patchcmd{\@adminfootnotes}
  {\ifx\@empty\@date\else \@footnotetext{\@setdate}\fi}
  {}{}{}
\makeatother

\newcommand{\measrestr}{%
  \,\raisebox{-.127ex}{\reflectbox{\rotatebox[origin=br]{-90}{$\lnot$}}}\,%
}

\newcommand{\bR}{\mathbb{R}}
\newcommand{\bS}{\mathbb{S}}

\newcommand{\fh}{\mathfrak{h}}
\newcommand{\fD}{\mathfrak{D}}
\newcommand{\fT}{\mathfrak{T}}
\newcommand{\fS}{\mathfrak{S}}
\newcommand{\fB}{\mathfrak{B}}
\newcommand{\fC}{\mathfrak{C}}

\newcommand{\cB}{\mathcal{B}}
\newcommand{\cC}{\mathcal{C}}
\newcommand{\cD}{\mathcal{D}}

\newcommand{\cF}{\mathcal{F}}
\newcommand{\cG}{\mathcal{G}}

\newcommand{\cL}{\mathcal{L}}

\newcommand{\cS}{\mathcal{S}}

\newcommand{\dist}{\mathsf{d}}

\newcommand{\vol}{\mathrm{vol}}
\newcommand{\eps}{\ensuremath{\varepsilon}}

\theoremstyle{theorem}
\newtheorem{theorem}{Theorem}

\theoremstyle{definition}
\newtheorem{bump}{Bump}[section]
\newtheorem{definition}{Definition}[section]

\newtheorem{lemma}[bump]{Lemma}
\newtheorem{corollary}[bump]{Corollary}
\newtheorem{prop}[bump]{Proposition}
\newtheorem{rem}[bump]{Remark}

\theoremstyle{remark}
\newtheorem{remark}{Remark}[section]

\newcommand{\df}{\coloneqq}

\newcommand{\di}{\mathop{}\!\mathrm{d}}
\DeclareMathOperator{\AMV}{AMV}

\DeclareMathOperator{\Lip}{Lip}

\DeclareTextFontCommand{\comment}{\color{purple}}

\mathtoolsset{showonlyrefs}

\title[Finsler AMV and spectral applications]{Finsler Asymptotic Mean Value Laplacians\\ and spectral applications}

\author{Manuel Dias}
\address{M.~Dias: Department of Mathematics and Data Science, Vrije Universiteit Brussel, Pleinlaan 2, B-1050 Elsene, Belgium.}
\email{manuel.dias@vub.be}

\author{Marcin Gryszówka}
\address{M.~Gryszówka : Faculty of Mathematics, Informatics, and Mechanics, University of Warsaw, ul. Banacha 2, 02-097, Warsaw, Poland.}
\email{m.gryszowka@uw.edu.pl} 

\author{David Tewodrose}
\address{D.~Tewodrose : Department of Mathematics and Data Science, Vrije Universiteit Brussel, Pleinlaan 2, B-1050 Elsene, Belgium.}
\email{david.tewodrose@vub.be}

\begin{document}

\maketitle

\begin{abstract}
We introduce a linear Asymptotic Mean Value Laplacian $\mathfrak{L}$ and its $L^2$ symmetrized version $\tilde{\mathfrak{L}}$ on measured Finsler manifolds, including non-reversible ones. We establish closed pointwise formulas for these operators, and compute them explicitly on Minkowski, Berwald, Randers and $(\alpha,\beta)$ spaces. We also prove the following spectral results. First, we show that the approximating operators $\tilde{\mathfrak{L}}_r$ admit at least $k(r)$ isolated eigenvalues given by a linear min-max formula involving Korevaar--Schoen type energies, with  $k(r) \to +\infty$ as $r \to 0$. We also establish a Hersch-type bound, strictly above the Riemannian one, for Randers metrics of the two-dimensional sphere. Lastly, for Hilbert geometries, we establish bounds on the first eigenvalue and describe the bottom of the spectrum of $\tilde{\mathfrak{L}}$.
\end{abstract}

\tableofcontents

\section{Introduction}

The Laplace operator of a measured Finsler manifold is usually defined by integration by parts, as proposed by Shen in \cite{Shen98,Shen01}. However, the non-linearity of the Finsler gradient transfers to this Finsler Laplacian, and the associated energy is not quadratic in general. This makes spectral analysis much harder. For instance, linear Grassmannians can no longer be used to define min-max variational eigenvalues; they must be substituted by other dimension-like functions, like the Krasnosel'skii degree, more akin to this non-linear scenario. In this paper, we propose another notion of Finsler Laplacian, a linear one, and we provide related spectral analytical results. We also compare our approach with the linear Finsler Laplacians introduced by Centore \cite{Centore} and Barthelmé \cite{Barth}.\\

On a metric measure space, the pointwise Asymptotic mean value (AMV) Laplacian measures the infinitesimal defect for a function to satisfy the mean-value property. This operator is defined as
\[
\mathfrak{L} f \df \lim\limits_{r \downarrow 0} \mathfrak{L}_r f, \qquad \mathfrak{L}_r f(p) \df \frac{1}{r^2} \fint_{B_r(p)} f(y)-f(p) \di \mu(y),
\]
whenever and however this limit makes sense. Here $f$ is a locally integrable function on a metric measure space $(M,\dist,\mu)$, and $B_r(p)$ is the open ball centered at $p$ with radius $r$. When $M$ is a smooth manifold, if $\dist,\mu$ are the distance and volume measure induced by a Riemannian metric $g$, then a second-order Taylor expansion in normal coordinates shows that $\mathfrak{L} = c_m\Delta_g$, where $\Delta_g$ is the corresponding non-positive Laplace--Beltrami operator, and $c_m \df 1/[2(m+2)]$. It is natural to ask what happens when the Riemannian metric $g$ is replaced by a Finsler structure $F$.

Two important differences must immediately be emphasized. First, $F$ does not necessarily induce a distance on $M$. It does so if and only if it is reversible. Therefore, we define $\mathfrak{L}_r$ as an average involving forward and backward balls:
\[
\mathfrak{L}_r \df \frac{\mathfrak{L}_r^+ + \mathfrak{L}_r^-}{2},\qquad \mathfrak{L}_r^\pm f(p) \df \frac{1}{r^2} \fint_{B_r^\pm(p)} f(y)-f(p) \di \mu(y).
\]
This recovers the metric-measure formula in case $F$ is reversible. Secondly, $F$ does not induce a canonical volume measure on $M$, but concurrent measures encoding different features of the Finsler structure. Therefore, we work with a generic smooth positive measure on $M$. Such a measure comes with a map $S:TM\to \bR$, the so-called $S$-curvature, that accounts for the infinitesimal variation of the measure along geodesics.\\

Our first main result provides an explicit formula for the pointwise AMV Laplacian $\mathcal{L}$ and its $L^2$-symmetrized counterpart $\tilde{\mathcal{L}}$ on any measured Finsler manifold. We refer to the beginning of Section \ref{sec:pointwise} for the definition of the approximating operators $\tilde{\mathcal{L}}_r$ of which $\tilde{\mathcal{L}}$ is the limit. Both formulas involve the forward unit tangent ball $\mathcal{B}_1^{F+}(p)$, the covariant derivative $\nabla_v^v \,df$, and the tangent measure $\mu_p$. All these notions are recalled in Section \ref{sec:preliminaries}. The formula for $\tilde{\mathfrak{L}}$ also features a function $\Theta$ that describes how much $\mu$ differs from the Busemann--Hausdorff measure $\mu_F^{BH}$ induced by $F$. In particular, $\mathfrak{L}=\tilde{\mathfrak{L}}$ when $\mu=\mu_F^{BH}$.

\begin{theorem}\label{th:main1}
    Let $(M,F,\mu)$ be a measured Finsler manifold. For any $f \in \cC^\infty(M)$ and $p \in M$, the limits $\mathfrak{L}f(p)$ and $\tilde{\mathfrak{L}} f(p)$ exist, and
\begin{align*}\label{eq:main21}
        \mathfrak{L} f(p) &  =  \frac{1}{2}
    \fint_{\mathcal{B}_1^{F+}(p)}
        (\nabla_{v}^{v}
        \, df)_p(v)
            \di \mu_p(v)-\fint_{\mathcal{B}_1^{F+}(p)}
            d_pf
            (v)
            S(p,v)
\di\mu_p(v),
\end{align*}

\begin{equation}\label{eq:main22}
\tilde{\mathfrak{L}} f(p) = \mathfrak{L}f(p) -
    \frac{1}{2}
    \frac{1}{\Theta(p)}
    \fint_{\mathcal{B}_1^{F+}(p)}
    {d_p\Theta (v)}
    d_pf (v)
    \di \mu_p(v).
\end{equation}
Moreover, the convergences $\mathfrak{L}_r f \to \mathfrak{L} f$ and $\tilde{\mathfrak{L}}_r f \to \tilde{\mathfrak{L}} f$ are locally uniform.
\end{theorem}

We establish Theorem \ref{th:main1} in Section \ref{sec:pointwise} by means of a Taylor expansion in exponential coordinates. A technical issue here is that, in general, the Finsler exponential map is not $\cC^2$ at the origin, so that second-order Taylor expansion cannot be performed directly. Therefore, we expand in radial directions where the exponential is smooth passed the origin, and verify that the remainder term is uniform with respect to the angular variable. The latter check is done via a cylindrical change of coordinates whose details are discussed in Section \ref{sec:exp}. A first-order Taylor expansion of the volume density also brings the $S$-curvature into play.

In Section \ref{sec:exs}, we use Theorem \ref{th:main1} to provide explicit formulas in local coordinates for the operators $\mathfrak{L}$ and $\tilde{\mathfrak{L}}$ on remarkable classes of Finsler structures such as Minkowski, Berwald, Randers, and $(\alpha,\beta)$. In particular, we prove that $\mathfrak{L}$ is different from Barthelmé's Laplacian by computing it on Katok--Ziller metrics on $\bS^2$ and comparing with \cite{Barth}.

\hfill

The linearity of the $L^2$ symmetric operators $\tilde{\mathfrak{L}}_r$ allows us to perform linear spectral analysis. In this regard, we prove the following.

\begin{theorem}\label{th:main2}
Let $(M,F,\mu)$ be a compact connected measured Finsler manifold. For any integer $k \ge 2$, there exists $r_k>0$ such that for any $r \in (0,r_k)$, the operator $-\tilde{\mathfrak{L}}_r$ admits $k+1$ eigenvalues $$ 0 = \lambda_0(-\tilde{\mathfrak{L}}_r) < \lambda_1(-\tilde{\mathfrak{L}}_r) \le  \ldots \le \lambda_k(-\tilde{\mathfrak{L}}_r).$$ 
\end{theorem}

To prove this result, we consider variational eigenvalues $\tilde{\lambda}_{i,r}$ defined by the usual min-max formula applied to forward/backward variants of the Korevaar--Schoen $r$-approximate energies. Then we show that the infimum of the essential spectrum of $-\tilde{\mathfrak{L}}_r$ blows up as $r \to 0$. Finally, we construct a uniform family of test functions ensuring that each variational eigenvalue may be bounded above independently of $r$. Then the Courant--Fischer--Polyà min-max principle implies that $\tilde{\lambda}_{i,r}$ is the $i$-th eigenvalue of $-\tilde{\mathfrak{L}}_r$ for small enough $r$.\\

The limit operator $\tilde{\mathfrak{L}}$ is also linear and $L^2$ symmetric, so we can initiate its spectral analysis as well. In this regard, we recall that Hersch established in \cite{Hersch1970} the celebrated result:
\[
\max_{g \in \mathcal{R}(\mathbb{S}^2)} \lambda_1(-\Delta_g) \, \vol_g(\mathbb{S}^2) = 8 \pi,
\]
where the round metric is the unique maximizer. Here $\mathcal{R}(\mathbb{S}^2)$ is the space of smooth Riemannian metrics on the two-dimensional sphere $\mathbb{S}^2$. We prove a version of this result for Randers metrics, which are natural Finsler structures associated with Zermelo's navigation problem. To match with the Riemannian picture, we consider the rescaled operator $-c_2^{-1} \tilde{\mathfrak{L}} = -8\tilde{\mathfrak{L}}$.

\begin{theorem}
    Let $\cF_{\text{Rand}}(\bS^2)$ be the space of Randers metrics on $\bS^2$. Then
    \[
    8 \pi < \sup_{F \in \cF_{\text{Rand}}(\bS^2)} \lambda_1(-8 \mathfrak{L}_{F})\, \mu^{F}_{BH}(\bS^2) \le  24 \pi
    \]
    where $\mathfrak{L}_{F}$ is the $\AMV$ Laplacian of $(M,F,\mu^F_{BH})$.
\end{theorem}

A remarkable consequence of this result is the existence of Finsler structures on $\mathbb{S}^2$ whose associated area-normalized first $\AMV$ eigenvalues lie above Hersch's Riemannian threshold $8\pi$. This also reveals a qualitative difference with Barthelmé's Laplacian for which no Hersch bound holds; the latter result was established by Barthelmé--Colbois in \cite[Theorem E]{BC13}.

Hilbert geometries are another example of Finsler manifolds. Barthelmé-Colbois-Crampon-Verovic \cite{barthelmeSpectralHilbertGeomtries} establish upper bounds on the first eigenvalue of these manifolds and the bottom of the essential spectrum for Barthelmé's Finsler Laplacian on these geometries. We adapt the proof technique to the AMV Laplacian, which is based on the fact that Hilbert geometries are asymptotically Riemannian.

In \cite{Centore}, Centore proposed a linear Laplace operator for reversible Finsler manifolds endowed with the Busemann--Hausdorff measure; this operator coincides with the AMV Laplacian. Our framework is substantially more general: we allow arbitrary smooth measures on possibly non-reversible Finsler manifolds, and in this generality the AMV Laplacian no longer coincides with its symmetrization.

On metric measures space, the AMV Laplacian appeared for the first time in an unpublished note of Kokkendorf \cite{Kokk}, who did not seem to be aware of Centore's paper. Later, Minne--Tewodrose \cite{MT1,MT2} and Adamowicz--Kijowski--Soultanis \cite{AKS1,AKS2} introduced this notion and investigated it in various contexts, without knowing the works of Centore and Kokkendorf. Recently, Dias--Tewodrose \cite{DT26} investigated the spectral analysis of the approximating operators $\tilde{\mathcal{L}}_r$ on doubling metric measure spaces, and established the spectral convergence of these operators to the Neumann Laplacian on smooth manifolds with boundary \cite{DT26}. More recently, Baudoin--Junné--Tewodrose computed the AMV Laplacian on equiregular sub-Riemannian manifolds of step two \cite{BJT26}, while Dias studied the $L^p$ convergence of this operator on singular completions of incomplete Riemannian manifolds \cite{Dias}.

\subsubsection*{Acknowledgments.} MD and DT are funded by the Research Foundation – Flanders (FWO) via the Odysseus II programme no.~G0DBZ23N. This work was also partially supported by the Simons Foundation grant (award no. SFI-MPS-T-Institutes-00010825) and from State Treasury funds as part of a task commissioned by the Minister of Science and Higher Education of Poland under the project “Organization of the Simons Semesters at the Banach Center - New Energies in 2026-2028” (agreement no. MNiSW/2025/DAP/491). MD and DT thank IMPAN for their hospitality during their research stays there where part of this work was conducted. Finally, the authors thank Tomasz Adamowicz for stimulating discussions, and Alexandru Pîrvuceanu for pointing out the reference \cite{Centore}. 

\subsubsection*{AI statement}

During the preparation of this article (Nov--Dec 2026), the authors used Mistral AI's Vibe assistant as a discussion tool to check conventions, locate references, and improve the wording of some passages. A preliminary version of Remark \ref{rem:example} was also drafted with its assistance and subsequently verified and rewritten by the authors. All mathematical content, proofs, and the final text are the authors' own, and the authors take full responsibility for them.

\section{Finsler geometry}\label{sec:preliminaries}

In this section, we provide a brief overview on Finsler manifolds. For a comprehensive introduction to these spaces, we refer to the monographs of Bao--Chern--Shen \cite{BCS}, Shen--Shen \cite{ShenShen}, and Ohta \cite{Ohta}. For preliminary background on smooth manifolds, we recommend Lee's book \cite{Lee}.

Throughout the paper, $\cL^m$ denotes the Lebesgue measure on $\mathbb{R}^m$, $\omega_m$ is the Lebesgue measure of the unit Euclidean ball $\mathbb{B}^m \subset \bR^m$, and $(e^i)$ is the canonical basis of $\mathbb{R}^m$. We write $\varphi_\# \mu$ for the push-forward of a measure $\mu$ by a map $\varphi$. We use Einstein's summation convention on repeated indices. The symbols $\pm$ and $\mp$ are used in the following manner:
\begin{itemize}
\item If $\pm$ appears in a formula, it means that the formula is valid with all $\pm$ replaced by $+$ and with all $\pm$ replaced by $-$. 
\item If $\pm$ and $\mp$ appear in a formula, then $\mp$ must be read as $-$ if $\pm$ is $+$ and as $+$ if $\pm$ is $-$. 
\item A formula of the form $\displaystyle\sum_{\pm}A(\pm)$ must be read as $A(+) + A(-)$.
\end{itemize}

\subsection{Finsler manifolds}

Let $M$ be a smooth, connected, $m$-dimensional manifold without boundary. Denote by $TM$ and $T^*M$ the tangent and cotangent bundle of $M$, respectively, and by $\widetilde{TM}$ the slit tangent bundle $TM \backslash \{0\}$. If $U$ is a subset of $M$, use similar notations $TU$, $T^*U$, $\widetilde{TU}$ for the restriction of these bundles to $U$. Denote by $\Gamma(E)$ the space of smooth sections of a smooth bundle $E$. For any $f \in \cC^1(M)$ and $p \in M$, write $d_pf \in T_p^*M$ for the differential of $f$ at $p$. If $N$ is another smooth, connected, $m$-dimensional manifold without boundary, and $\varphi : M \to N$ is differentiable, denote its differential at $p$ by $d_p \varphi : T_pM \to T_{\varphi(p)}N$.

For any $k \in \mathbb{N}^*\cup\{\infty\}$, a $\cC^k$ local chart of $M$ is a couple $(U, \varphi)$ where $U$ is an open subset of $M$ and $\varphi = (x^{1},\ldots,x^{m}) : U \to \bR^m$ is a $\cC^k$ diffeomorphism onto its image. It is centered at $p \in U$ if $\varphi(p)=0$. For any local chart $(U,\varphi)$ and any $p \in U$, we set
\begin{equation}\label{eq:identification}
\Phi_p \df d_{\varphi(p)} \varphi^{-1} : \bR^m \to T_pM.
\end{equation}
Since $\Phi_p$ is an isomorphism, it provides an explicit identification of $\bR^m$ with $T_pM$. We let $(\left. \frac{\partial}
    {\partial x^i}\right|_p \df \Phi_p(e^i))$ be the associated basis of $T_pM$, and we write $(v^{i})$ for the coordinates of $v \in T_pM$ in this basis.
    
    A local chart $(U,\varphi)$ on $M$ also induces a local chart on the tangent bundle $TM$. If $\pi : TM \to M$ is the canonical projection, this chart is $(T U,\tilde{\varphi})$ where $\tilde{\varphi}(p,v)\df (\varphi(p),(v^i))$ for any $(p,v) \in TU$, where $(v^{i})$ are the coordinates of $v$ in the basis $\left. \frac{\partial}
    {\partial x^i}\right|_p$ of $T_pM$. Then the map
    \[
    \tilde{\Phi}_{(p,v)} \df d_{\tilde{\varphi}(p,v)} \tilde{\varphi}^{-1} : \bR^{2m} \to T_{(p,v)}TM
    \]
    identifies $\bR^{2m}$ with $T_{(p,v)}TM$. We set $\left. \frac{\partial}
    {\partial v^i}\right|_p \df \tilde{\Phi}_p(e^i)$ for any $i \in \{m+1,\ldots,2m\}$.

\subsubsection{Finsler structures} A smooth Finsler structure on $M$ is a function $F : TM \to \bR_+$ that is smooth on $\widetilde{TM}$,  positively homogeneous on $TM$, and whose square has a positive definite Hessian everywhere on $\widetilde{TM}$. In this context, positive homogeneity means that $F(p,tv)=tF(p,v)$ for any $t > 0$ and $(p,v) \in TM$, and the Hessian of $F^2$ at $(p,v)$ is the bilinear form $g_{(p,v)}$ defined on $T_pM$ by
\[
g_{(p,v)}(w,w') \df \left. \frac{1}{2} \frac{\partial^2}{\partial s \partial t} \right|_{s=t=0} F^2(p,v + sw + t w')
\]
If $(\left. \frac{\partial}
    {\partial x_i}\right|_p)$ is the basis of $T_pM$ induced by a local chart $(U,\varphi)$ around $p$, we set
\[
g_{ij}(p,v) \df g_{(p,v)}\left( \left.\frac{\partial}
    {\partial x_i}\right|_p,\left.\frac{\partial}
    {\partial x_j}\right|_p\right)
\]
for any $i,j \in \{1,\ldots,m\}$.

\begin{definition}[Finsler manifold]
A Finsler manifold is a couple $(M,F)$ where $M$ is a smooth, connected manifold without boundary and $F$ is a smooth Finsler structure on $M$.
\end{definition}

\subsubsection{Reversible/non-reversible structures} Let $(M,F)$ be a Finsler manifold. The quasimetric induced by $F$ on $M$ is given by
\[
\dist(p,q) \df \inf L_F(\upeta)
\]
for any $p,q \in M$, where the infimum is taken over all piecewise $\cC^1$ paths $\upeta : [a,b] \to M$ such that $\upeta(a)=p$ and $\upeta(b)=q$, and the $F$-length of $\upeta$ is
\[
L_F(\upeta) \df \int_a^b F(\upeta(s),\upeta'(s))\di s.
\]
The forward and backward balls centered at $p$ with radius $r$ are
\[
B_r^+(p)\df \{q \in M: \dist(p,q)<r\} \quad \text{and} \quad B_r^-(p)\df \{q \in M: \dist(q,p)<r\},
\]
respectively. The Finsler structure $F$ is reversible if and only if $\dist$ is a distance, in which case $\dist$ is intrinsic, and the two previous sets coincide with the open metric ball $B_r(p)$ for $\dist$.

From the Finsler structure $(M,F)$, one can define the so-called reverse Finsler structure $\overleftarrow{F}$ by setting $$\overleftarrow{F}(p,v) \df F(p,-v)$$ for any $(p,v) \in TM$. Similarly to $F$, this structure defines a quasimetric $\overleftarrow{\dist}$ through the length of curves. Forwards balls for this structure are backwards balls for the original one, that is
\begin{align}
    \overleftarrow
    {B}^+_r(p)
    :=
    \left\{
        y \in M:
        \overleftarrow{\dist}(p,y)
        <
        r
    \right\}
    =
    B^-_r(p).
\end{align}

The number $$\Lambda_F\df \sup_{(p,v) \in TM } \frac{F(p,-v)}{F(p,v)} = \sup_{(p,v) \in TM } \frac{\overleftarrow{F}(p,v)}{F(p,v)}\in [1,+\infty]$$ is the so-called reversibility constant of the Finsler manifold $(M,F)$. When $\Lambda_F<+\infty$,
    \[
    \Lambda_F^{-1}\,  \dist(y,x) \le \dist(x,y) \le \Lambda_F \,  \dist(y,x)
    \]
    for any $x, y \in M$. This happens, for example, when $M$ is compact, since in this case the set $\{F=1\}\subset TM$ is compact, so that $\Lambda_F = \max_{(p,v)\in \{F=1\}} \overleftarrow{F}(p,v) < +\infty$ by continuity of $\overleftarrow{F}$. Note also that $\Lambda_F=1$ if and only if $F$ is reversible. 

\subsubsection{Tangent balls and spheres}

From now on, we consider a fixed Finsler manifold $(M,F)$. For any $p \in M$ and $r>0$, the forward tangent ball at $p$ with radius $r$ is the set
\[
\cB_r^{F+}(p) \df \{v \in T_pM : F(p, v) < r\}.
\]
Its backward version is
\[
\cB_r^{F-}(p) \df \{v \in T_pM : F(p, - v) < r\} = -\cB_r^{F+}(p).
\]
These balls are strictly convex domains of $T_pM$. Similarly, the forward and backward tangent spheres at $p$ with radius $r$ are
\begin{align*}
\cS_r^{F+}(p)  & \df \{v \in T_pM : F(p, v) = r\} = \partial \cB_r^{F^+}(p), \\
\cS_r^{F-}(p)  & \df \{v \in T_pM : F(p, - v) = r\} = -  \cS_r^{F+}(p)= \partial \cB_r^{F^-}(p),
\end{align*}
respectively. These balls and spheres obey the scaling property:$$\cB_r^{F\pm}(p) = r \cB_1^{F\pm}(p), \qquad \cS_r^{F\pm}(p) = r \cS_1^{F\pm}(p).$$
Moreover, the sets $\cS_r^{F\pm}(p)$ are smooth hypersurfaces of $T_pM$ surrounding the origin. They may be endowed with the Riemannian metrics defined by:
\[
[{g}_{p,r}^\pm]_v(\xi_1,\xi_2) \df g_{(p,\pm v)} (\xi_1,\xi_2) \qquad \forall v \in \cS_r^{F\pm}(p), \forall  \xi_1,\xi_2 \in T_v \cS_r^{F\pm}(p),\]
for which the antipodal involution $\cS_r^{F+}(p) \ni v \mapsto -v \in \cS_r^{F-}(p)$ is a Riemannian isometry. For any subset $A \subset M$, we set
\[
\cS_1^{F\pm}(A) \df \{(p,v) \in TM:F(p,\pm v)=1\}.
\]
Note that the fiberwise antipodal involution maps one set onto the other. The set $\cS_1^{F+}(M)$ is sometimes called the indicatrix of $(M,F)$.

If $F$ is reversible, then the forward sets coincide with their backward counterpart, and we denote them by
\begin{align*}
     \cB_r^F(p) & \df \{v \in T_pM : F(p,v) < r\},\qquad 
     \cS_r^F(p)  \df \{v \in T_pM : F(p, v) = r\},
\end{align*}
respectively. We write $g_{p,r}$ for the corresponding Riemannian metric on $\cS_r^F(p)$.

\subsubsection{Tangent balls and spheres in charts}

For a given local chart $(U,\varphi)$ around $p$, recall the associated isomorphism $\Phi_p : \bR^m \to T_pM$ defined in \eqref{eq:identification}. Set
\begin{align*} \mathfrak{B}^{\varphi\pm}_r(p) & \df \{\eta \in \bR^m :  F(p,\pm\Phi_p(\eta))<r\} = \Phi_p^{-1}(\mathcal{B}_r^{F\pm}(p)),\\
\mathfrak{S}^{\varphi\pm}_r(p) & \df \{\eta \in \bR^m :  F(p,\pm\Phi_p(\eta))=r\} = \Phi_p^{-1}(\mathcal{S}_r^{F\pm}(p)).
\end{align*}
Being restrictions of linear isomorphisms, the maps $$\Phi_p: \mathfrak{B}^{\varphi(\pm)}_r(p) \to \cB_r^{F(\pm)}(p) \quad \text{and} \quad \Phi_p: \mathfrak{S}^{\varphi(\pm)}_r(p) \to \cS_r^{F(\pm)}(p)$$ are smooth diffeomorphisms. The linearity of $\Phi_p$ and the positive homogeneity of $F$ transport the symmetry and scaling properties of the tangent balls $\cB_r^{F\pm}(p)$:
\[
\mathfrak{B}^{\varphi+}_r(p) = -\mathfrak{B}^{\varphi-}_r(p), \qquad  \mathfrak{B}^{\varphi\pm}_r(p) = r \mathfrak{B}^{\varphi\pm}_1(p).
\]
The same identities hold for the spheres $\mathfrak{S}^{\varphi\pm}_r(p)$.  Moreover, there exists a constant $C\ge 1$ depending on $F$, $\varphi$, and $p$, such that for any $\eta \in \mathfrak{S}_r^{\varphi\pm}(p)$,
\begin{equation}\label{eq:O(r)}
    C^{-1}r \le |\eta| \le C r
\end{equation}
For any subset $A \subset M$, we set
\[
\fS_1^{\varphi\pm}(A) \df \{(p,\xi) \in A \times \mathbb{R}^m:F(p,\pm \Phi_p(v))=1\}.
\]

If $F$ is reversible, then the forward and backward sets coincide, and we denote them by 
\begin{align*} \mathfrak{B}^{\varphi}_r(p) & \df \{\eta \in \bR^m :  F(p,\Phi_p(\eta))<r\},  \qquad \mathfrak{S}^{\varphi}_r(p)  \df \{\eta \in \bR^m :  F(p,\Phi_p(\eta))=r\},
\end{align*}
respectively.

\subsubsection{Geodesics and exponential map} A geodesic on the Finsler manifold $(M,F)$ is a continuous path  $\upeta : [0, L] \to M$ for which there exists $c \ge 0$ such that for any $a \in [0,L]$ there exists $\eps >0$ such that, for any $s< t$ in $[0, L] \cap [a - \eps, a + \eps]$, $$\dist(\upeta(s), \upeta(t)) = c(t - s).$$ It is called minimal if $\dist(\upeta(0),\upeta(L)) = cL$, and arc-length if $c=1$.  Any geodesic $\upeta$ satisfies
\begin{equation}\label{eq:arc_length_param}
    F(\upeta,\upeta')=1.
\end{equation}
If $(U,\varphi)$ is a local chart around $\upeta(0)$, then the geodesic equations hold, namely
\begin{equation}\label{eq:geodesic_equation}
\upeta_i''  = -  \gamma^i_{jk}\left(\upeta,\upeta'\right)\upeta_j'\upeta_j'
\end{equation}
for any $i \in \{1,\ldots,m\}$, in a set  $[0,\eps] \subset [0,L]$. Here $(\upeta_i')$ are the coefficients of $\upeta'$ in the moving frame $(\frac{\partial}{\partial x^{i}})$ along $\upeta$, the functions $(\upeta_i'')$ are their derivatives, and $\{\gamma^i_{jk} : \widetilde{TU} \to \bR\}$ are the formal Christoffel symbols of the second kind induced by $(U,\varphi)$,
\[
\gamma^i_{jk} \df  \frac{1}{2} g^{i\ell} \left(\frac{\partial g_{\ell k}}{\partial x^{j}} + \frac{\partial g_{j \ell}}{\partial x^{k}} - \frac{\partial g_{j k}}{\partial x^{\ell}} \right) \cdot
\]
Finsler geodesics may alternatively be described as integral curves for the geodesic spray. In the local chart $(U,\varphi)$, set
 \[G^{i}(p,v) \df  \gamma_{jk}^{i}(p,v)v^{j}v^k,
\]
for any $(p,v) \in \widetilde{TU}$ and $i \in \{1,\ldots,m\}$. The functions $\{G^{i}\}$ are the local coordinates of a smooth vector field $G$ on $\widetilde{TM}$ called the geodesic spray of $F$. The geodesic equations \eqref{eq:geodesic_equation} are then the local expression of the global equality
\[
\mathfrak{z}' = -G(\mathfrak{z}) \qquad \text{where} \quad \mathfrak{z} = (\upeta,\upeta').
\]
By the fundamental theorem on flows \cite[Theorem 9.12]{Lee}, there exists a unique smooth maximal flow
$\mathcal{GF} : \mathcal{D} \to TM$
generated by $G$. Here $\mathcal{D}$ is the open subset of $\mathbb{R} \times \widetilde{TM}$ defined by
\[
\mathcal{D} = \{(r,p,v)  : r \in I_{p,v}\},
\]
where $I_{p,v}$ is the maximal domain of the geodesic $\upeta_{p,v} : I_{p,v} \to M$ such that $\upeta_{p,v}(0)=p$ and $\upeta_{p,v}'(0)=v$. On the star-shaped open set $$\mathcal{D}_p \df \{ v \in T_pM : 1 \in I_{p,v}\},$$ the exponential map at $p$ is defined by $$\exp_p(v) \df \upeta_{p,v}(1).$$
 This map is a $\cC^1$ diffeomorphism and a radial isometry from $\mathfrak{B}^{F+}_r(p)$ onto $B_r^{+}(p)$ for any sufficiently small $r>0$. As a consequence, the inverse exponential map $\exp_p^{-1}$ defines a $\cC^1$ local chart centered at $p$. The exponential map $\exp_p$ is smooth on $\mathcal{D}_p \backslash \{0\}$, but it is not $\cC^2$ on $\mathcal{D}_p$ in general, only $\cC^{1,1}$. However, for every $(p,v) \in TM$, there exists a maximal number $\eps_{p,v}>0$ such that the map $t \mapsto \exp_p(tv)=\upeta_{p,v}(t)$ is smooth on $(-\eps_{p,v},\eps_{p,v})$.

\subsubsection{Covariant derivative} Consider a local chart $(U,\varphi)$ of $M$. The covariant derivative of $X \in \Gamma(TU)$ with respect to $Y\in \Gamma(TU)$ with reference vector field $V \in \Gamma(\widetilde{TU})$ is the smooth vector field $\nabla_{Y}^V
    X$ defined by
\begin{equation}
    \nabla_{Y}^V
    X(p)
    :=
    \left(
        \frac{\partial X^i}
        {\partial x_j}(p)
        +
\Gamma^i_{kj}(p,V(p))
        X^k(p)
    \right)Y^j(p) \, 
    \left. \frac{\partial}
    {\partial x_i} \right|_p
\end{equation}
for any $p \in U$,
where $(X^i),(Y^i)$ are the coefficients of $X,Y$ in the local frame $(\frac{\partial}{\partial x_i})$,  and $\{\Gamma^{i}_{kj} : \widetilde{TU} \to \bR\}$ are the coefficients of the Chern connection associated with $(U,\varphi)$. The previous coefficients may be defined as follows. The local chart $(U,\varphi)$ induces the
the nonlinear connection coefficients$$N^i_j (p,v)
\df
    \frac{1}{2}
    \frac{\partial G}
    {\partial v_j}
    (p,v),$$
and the coordinates of the Cartan tensor
\[
 A_{ijk}(p,v)=\frac{F(v)}{2}\frac{\partial g_{jk}}{\partial v^k}(p,v),
\]
for any $(p,v) \in \widetilde{TU}$. Then
\begin{equation}
    \Gamma^i_{jk}\df\gamma^i_{jk}-\frac{1}{F} g^{il}(A_{lkn}N^n_j+A_{jln}N^n_k-A_{jkm}N^n_l).
\end{equation}
Notice that, for any $(p,v) \in \widetilde{TU}$,
\begin{equation}
    \Gamma^i_{jk}(p,v)v^jv^k=\gamma^i_{jk}(p,v)v^jv^k=G^i(p,v).
\end{equation}
Indeed, because $A_{ijk}$ are symmetric and $g_{ij}$ are $0$-homogeneous with respect to the vector variable, we get that $\sum_{k=1}^n A_{ijk}v^k=0$. We also point out that, if $\overleftarrow{G}$ is the geodesic spray of the reverse Finsler structure, then for any $(p,v) \in \widetilde{TU}$, the local coordinates of $\overleftarrow{G}$ satisfy $$\overleftarrow{G}^i(p,-v) = G^i(p,v).$$

The covariant derivative of $\alpha \in \Gamma(T^*U)$ with respect to $Y$ with reference vector field $V$ is the smooth one-form $\nabla_Y^V\alpha $ defined by the relation
\[
\nabla_Y^V\alpha (X) \df Y \cdot \alpha (X) - \alpha(\nabla_Y^VX)
\]
for any smooth vector field $X$ on $U$.
In particular, if $f \in \cC^2(U)$, then 
\[
\nabla_V^V\, df(V) = V \cdot (V \cdot f) - df(\nabla_V^V V).
\]

The value of $\nabla_{Y}^W
    X$ at $p \in M$ does not depend on the values of $Y$ and $V$ on $M\backslash \{p\}$, so we may write $\nabla_{y}^v
    X(p)$ instead of $\nabla_{Y}^V
    X (p)$, where $y\df Y(p)$ and $v \df V(p)$. We can therefore write
\begin{align}\label{eq:cov_der}
    (\nabla_v^v df)_p(v) & =\frac{\partial^2f}{\partial x^i\partial x^j}(p)v^iv^j-\frac{\partial f}{\partial x^i}(p)\, \Gamma^i_{jk}(p,v)v^jv^k \nonumber\\
    & = \frac{\partial^2f}{\partial x^i\partial x^j}(p)\, v^iv^j-\frac{\partial f}{\partial x^i}(p) \, G^i(p,v).
\end{align}

 The covariant derivative along a smooth curve is defined along the same lines. In particular, if $\upeta:(-\eps,\eps) \to M$ is a geodesic, then
\begin{equation}
    \nabla_{\upeta'}^{\upeta'}
    \upeta'
    =
    0.
\end{equation}
As a consequence, for any $f \in \cC^2(M)$,
\[
\nabla_{\upeta'}^{\upeta'}\, df(\upeta') =\upeta' \cdot (\upeta' \cdot f) =  (f \circ \upeta)''.
\]

\subsubsection{Curvature tensor and Jacobi fields}

Consider $p \in M$. Then the curvature tensor of $(M,F)$ is the map $R: TM \mapsto T^*M \otimes TM$ where $R(p,v)=R_v(p,\cdot)$ is defined by
\begin{equation}
    R_v(p,w)
:=
    \sum_{i,j=1}^m
        R^i_j(p,v)
        w_j
        \left. \frac{\partial}
        {\partial x_i} \right|_p
\end{equation}
for any $(p,v) \in TM$ and $w \in T_pM$, where
\begin{equation}
    R^i_j(p,v)
:=
    \frac{\partial G^i}
    {\partial x_j}(p,v)
-
    \sum_{k=1}^m
    \left(
        \frac{\partial N^i_j}
        {\partial x_k}
        (p,v)v_k
        -
        \frac{\partial N^i_j}
        {\partial x_k}
        (v)G^k(p,v)
    \right)
    -
    \sum_{k=1}^m
    N^i_k(p,v)
    N^k_j(p,v).
\end{equation}
For any geodesic $\upeta:(-\eps, \eps) \to M$, a vector field $J$ along $\upeta$ is called a Jacobi field if
\begin{equation}
    \nabla^{\upeta'}_{\upeta'}
    \nabla^{\upeta'}_{\upeta'}
    J
    +
    R_{\upeta'}(\upeta,J)
    =
    0.
\end{equation}

\subsection{Measured Finsler manifolds}

Let $M$ be a smooth, connected, $m$-dimensional manifold without boundary. A smooth positive measure on $M$ is a Borel, $\sigma$-finite measure $\mu$ such that, for any smooth local chart $(U,\varphi)$, the push-forward measure $\varphi_\# \mu$ is absolutely continuous with respect to the Lebesgue measure with positive and smooth Radon--Nikodym derivative. For such a measure $\mu$, let $\omega_\mu \in \Lambda^m\left(T^*M\right)$ be the associated top volume form.

\begin{definition}
A measured Finsler manifold is a triple $(M,F,\mu)$ where $M$ is a smooth, connected manifold without boundary, $F$ is a smooth Finsler structure on $M$, and $\mu$ is a smooth positive measure on $M$.
\end{definition}

\subsubsection{Tangent measures} Let $(M,F,\mu)$ be a measured Finsler manifold. For $p \in M$, consider a $\cC^1$ local chart $(U,\varphi)$ around $p$. Let $\sigma_\varphi$ be the Radon--Nikodym derivative of $\varphi_\# \mu$ with respect to the Lebesgue measure, i.e.
\[
\varphi_\# \mu = \sigma_\varphi\,  \cL^m.
\]
The tangent measure of $\mu$ at $p$ is the Radon measure on $T_pM$ defined as
\begin{equation}\label{eq:tangent_measure}
\mu_p \df (\Phi_p)_\# \big( 
\sigma_\varphi\left(\varphi(p)\right)
\mathcal{L}^m \big)
\end{equation}
where $\Phi_p$ is given by \eqref{eq:identification}. One can check that the right-hand side does not depend on the choice of the local chart $(U,\varphi)$, so that $\mu_p$ is well-defined. For any $p \in M$, we also set
\begin{equation}\label{eq:beta}
\Theta(p) \df \mu_p\left(\mathcal{B}_1^{F\pm}(p)\right) = \sigma_\varphi(\varphi(p))\, \mathcal{L}^m\big(\mathfrak{B}^{\varphi\pm}_1(p)\big).
\end{equation}
Note that the value of $\Theta(p)$ does not depend on the choice of forward or backward balls, because the Lebesgue measure is invariant under the action of the antipodal map: 
$$
\mathcal{L}^m\big(\mathfrak{B}^{\varphi+}_1(p)\big) = \mathcal{L}^m\big(\mathfrak{B}^{\varphi-}_1(p)\big).
$$

\begin{rem}
In the Riemannian case, the tangent measure of the canonical Riemannian volume measure $\mu$ is always the Lebesgue measure $\cL^m$, and $\Theta$ is constantly equal to $\omega_m$. If $\mu$ is replaced by a weighted version, $e^{-\psi}v_g$ with $\psi \in \cC^\infty(M)$ non-identically zero, then the tangent measure at $p$ is $e^{-\psi(p)}\cL^m$, and $\Theta$ coincides with the variable function $\omega_me^{-\psi}$.
\end{rem}

\subsubsection{Canonical measures} Unless it is Riemannian, a Finsler manifold $(M,F)$ has no canonical volume measure, because the quantity
\[
\sqrt{\det (g_{ij}(p,v))}
\]
is not uniquely determined on each $T_pM$. However, several natural measures may be introduced. Let us briefly discuss two of them.

The Busemann--Hausdorff measure $\mu_{BH}$ is defined as follows. Let $(U,\varphi)$ be a local chart of $M$. For any $p \in U$, set 
\[
\omega_m^\varphi(p)\df \mathcal{L}^m(\mathfrak{B}^{\varphi\pm}_1(p)).
\]
Prescribe the Radon--Nikodym derivative of $\varphi_\#( \mu_{BH}\measrestr U)$ with respect to $\mathcal{L}^m$ as 
\[
\sigma_\varphi^{BH} \df \frac{\omega_m}{\omega_m^\varphi \circ \varphi^{-1}} \, \cdot
\]
This defines a Radon measure $\mu_{BH}$ on $M$. Moreover, for any $p \in U$,
\[
\Theta(p) = \sigma_\varphi^{BH}(\varphi(p))\, \mathcal{L}^m\big(\mathfrak{B}^{\varphi\pm}_1(p)\big) = \frac{\omega_m}{\omega_m^\varphi(p)} \, \mathcal{L}^m\big(\mathfrak{B}^{\varphi\pm}_1(p)\big) = \omega_m.
\]
In the reversible case, the Busemann--Hausdorff measure coincides with the $m$-dimensional Hausdorff measure induced by the length distance $\dist$ from $F$.

The Holmes--Thompson measure $\mu_{HT}$ may be defined in a similar way. Let 
$F^*:T^*M\rightarrow[0,\infty)$ be the dual Finsler norm: for any $(p,\alpha) \in TM$,
\[ F^*(p,\alpha):=\sup_{\substack{v\in T_pM\\ F(p,v)\le 1}}\alpha(v).
\]
 Introduce the dual tangent balls $(\cB_r^{F\pm})^*(p) \df \{\alpha \in T_p^*M : F^*(p,\pm \alpha) < r\}$ for any $p \in M$ and $r>0$.
For a local chart $(U,\varphi)$ around $p \in M$, consider the isomorphism
\begin{equation}
\label{eq:cotangentspaceIsomorphism}
\Upsilon_p : \mathbb{R}^m \to T_p^*M, \qquad \Upsilon_p(a_i) \df \sum_{i=1}^m a_i \varphi^*(dx_i)
\end{equation}
where $(dx_i)$ is the frame induced by $\varphi$ on $T^*U$. Define $(\mathfrak{B}^{\varphi\pm}_1)^*(p) \df  \Upsilon_p^{-1}((\mathcal{B}_1^{F\pm})^*(p))$ and 
\[
(\omega_m^\varphi)^*(p)\df \mathcal{L}^m((\mathfrak{B}^{\varphi\pm}_1)^*(p)).
\]
Prescribe the Radon--Nikodym derivative of $\varphi_\#( \mu_{HT}\measrestr U)$ with respect to $\mathcal{L}^m$ as 
\[
\sigma_\varphi^{HT} \df \frac{(\omega_m^\varphi)^* \circ \varphi^{-1}} {\omega_m}\, \cdot
\]
This defines a Radon measure $\mu_{HT}$ on $M$.
Moreover, for any $p \in U$,
\[
\Theta(p) = \sigma_\varphi^{HT}(\varphi(p))\, \mathcal{L}^m\big(\mathfrak{B}^{\varphi\pm}_1(p)\big) = \frac{\mathcal{L}^m\big((\mathfrak{B}^{\varphi\pm}_1)^*(p)\big)\mathcal{L}^m\big(\mathfrak{B}^{\varphi\pm}_1(p)\big)}{\omega_m} \, \cdot
\]

\begin{rem}
It was proved by Duràn \cite{Duran} that $\mu_{HT} \le \mu_{BH}$, with equality if and only if the Finsler structure is Riemannian.
\end{rem}

\subsubsection{$S$-curvature} The $S$-curvature of a measured Finsler manifold $(M,F,\mu)$ is the function $S : TM \to \bR$ defined as follows. Let $(U,\varphi)$ be a local chart, and $\sigma_\varphi$ the Radon--Nikodym derivative of $\varphi_\# \mu$ with respect to the Lebesgue measure. For any $(p,v) \in TU$, set
\[
\delta(p,v)\df \ln \left( \frac{\sqrt{\det ( g_{ij}(p,v))}}{\sigma_\varphi\left(\varphi\left(p\right)\right)} \right) \, \cdot
\]
Note that this quantity does not depend on the choice of the local chart $(U,\varphi)$, because any change of chart induces a multiplicative factor of same magnitude in both the numerator and the denominator. Then the $S$-curvature at $(p,v) \in TU$ is defined as
\[
S(p,v) \df \left. \frac{\di}{\di t} \right|_{t=0} \delta(\upeta_{p,v}(t),\upeta'_{p,v}(t))
\]
where $\upeta_{p,v}:(-\eps,\eps)\to M$ is the maximal geodesic such that $\upeta_{p,v}(0)=p$ and $\upeta_{p,v}'(0)=v$. The $S$-curvature is positively homogeneous with respect to $v$. If $\overleftarrow{S}(p,v)$ is the $S$-curvature of the reverse Finsler structure, then
\begin{equation}\label{eq:reverse_S}
    \overleftarrow{S}(p,v)
=
    -S(p,-v).
\end{equation}
In particular, if $F$ is reversible, 
\begin{equation}\label{eq:antisym_of_S}
    S(p,-v) = -S(p,v).
\end{equation}

\subsubsection{Moments}

We conclude this section with the following result.

\begin{lemma}\label{lem:moments}
Let $(M,F,\mu)$ be a measured Finsler manifold, and $p \in M$. Consider $L,Q:T_p M \to \bR$, respectively, $1$- and $2$-homogeneous.  For any $r>0$,
\begin{equation}
    \int_{\cB^{F+}_r(p)} L(v) \di \mu_p(v) = -  \int_{\cB^{F-}_r(p)} L(v) \di \mu_p(v),
\end{equation}
\begin{equation}
    \int_{\cB^{F+}_r(p)} Q(v) \di \mu_p(v) =   \int_{\cB^{F-}_r(p)} Q(v) \di \mu_p(v).
\end{equation}
\end{lemma}

\begin{proof}
Let $\iota$ be the antipodal involution $\xi \mapsto -\xi$ on $\bR^m$. Since $L(\Phi_p(-\xi))=-L(\Phi_p(\xi))$ for any $\xi \in \bR^m$, the changes of variables provided by the isomorphisms
\[
\mathfrak{B}^{\varphi+}_r(p) \stackrel{\Phi_p }\to \cB^{F+}_r(p) \stackrel{\iota}\to \cB^{F-}_r(p) \stackrel{\Phi_p^{-1}}\to \mathfrak{B}^{\varphi-}_r(p)
\]
gives
\begin{align*}
    \int_{\cB^{F+}_r(p)} L(v) \di \mu_p(v) & = \iota(\varphi(p)) \int_{\mathfrak{B}^{\varphi+}_r(p)} L(\Phi_p(\xi)) \di \xi\\
    & = \iota(\varphi(p)) \int_{\mathfrak{B}^{\varphi-}_r(p)} L(\Phi_p(-\xi)) \di \xi \\
    & = - \int_{\cB^{F-}_r(p)} L(v) \di \mu_p(v).
\end{align*}
The result for $Q$ is obtained similarly, using that $Q(\Phi_p(-\xi))=Q(\Phi_p(\xi))$ for any $\xi \in \mathbb{R}^m$.
\end{proof}

\section{Radial Taylor expansions}\label{sec:exp}

In this section, we establish the key technical results that allow us to perform a Taylor expansion in normal coordinates. Until the end of the section, the triple $(M,F,\mu)$ is a fixed $m$-dimensional measured Finsler manifold.

\subsection{Radial expansion of functions} The first key result is the following.

\begin{prop}\label{prop:2}
   For any $f \in \cC^\infty(M)$ and $p \in M$, there exist an open neighborhood $V_f \subset M$ of $p$, a constant $C_f>0$, and a function $\mathrm{Rem}_f:TV_f \to \mathbb{R}$ such that for any $(q,v) \in \cS_1^{F+}(V_f)$, for small enough $\rho >0$,
    \[
    (f\circ \upeta_{q,v})(\rho) - (f\circ \upeta_{q,v})(0) =  (f\circ \upeta_{q,v})'(0) \,  \rho  + \frac{1}{2}  (f\circ \upeta_{q,v})''(0) \, \rho^2 + \mathrm{Rem}_f(q,v) \rho^3 \, 
    \]
   with $$|\mathrm{Rem}_f(q,v)| \le C_f.$$
\end{prop}

\begin{proof}[Proof of Proposition \ref{prop:2}]
Recall that $\mathcal{D}=\{(r,q,v)  : r \in I_{q,v}\} \subset \mathbb{R} \times \widetilde{TM}$, where $I_{q,v}$ is the maximal domain of the geodesic $\upeta_{q,v}$, is the domain of  the geodesic flow
$\mathcal{GF} : \mathcal{D} \to TM$. For any $(q,v)\in \cS_1^{F+}(M)$ and $\rho \in I_{q,v}$,
\[
f \circ \upeta_{q,v}(\rho) = f\circ \cG\cF(\rho,q,v).
\]
Then the smoothness of $\cG\cF$ implies that any $p$ admits a compact neighborhood $K_f$ on which the Taylor expansion of order 2 of the map
$$\rho \mapsto \cG\cF(\rho,q,v)$$
admits a remainder term that is uniform in $(q,v) \in \cS^{F+}_1(K_f)$. To conclude, we just consider any open neighborhood of $p$ contained in $K_f$.
\end{proof}

\subsection{Density expansion: statement}

 For any $p \in M$, we let $h_p$ be the Radon--Nikodym derivative of $\exp_p^* \mu$ with respect to $\mu_p$ so that
\[
\exp_p^* \mu = h_p \, \mu_p.
\] The second key result  writes as follows.

\begin{prop}\label{prop:1}
For any $p \in M$, there exist an open neighborhood $V \subset M$ of $p$, a constant $C>0$ and a function $\mathrm{Rem}:TV \to \mathbb{R}$, such that for any $(q,v) \in TV$,
    \[
    h_q(v) = 1-S(q,v) + \mathrm{Rem}(q,v) \quad \text{with} \quad |\mathrm{Rem}(q,v)| \le C F^2(p,v).
    \]
\end{prop}

The rest of this section is dedicated to the proof of this statement. From now on, the point $p \in M$ is fixed. We consider a $C^\infty$ local chart $(U,\varphi)$ centered at $p$, that is, $\varphi(p)=0$. For any $q \in U$, we let $\Phi_q\df d_{\varphi(q)}\varphi^{-1}$ be the identification of $\bR^m$ with $T_qM$ induced by $\varphi$.
        
        \subsection{Polar decomposition} 
        
        We first establish a polar decomposition of the tangent space $T_qM$ and the Euclidean space $\mathbb{R}^m$ adapted to the Finsler structure $F$ at $q$, for any $q \in M$. For this purpose, we introduce the maps 
        $$T_q : \bR \times \mathcal{S}_1^{F+}(q) \to T_qM, \qquad T_q(r,w) \df rw,$$
        $$\mathfrak{T}_q : \bR \times \mathfrak{S}_1^{\varphi+}(q) \to \bR^m, \qquad \mathfrak{T}_q(r,\xi) \df r\xi.$$

\begin{lemma}
\label{lem:inverseOfT}
For any $q \in M$, the maps 
$$T_q : (0,+\infty) \times \mathcal{S}_1^{F+}(q) \to T_qM \backslash \{0\},$$
        $$\mathfrak{T}_q : (0,+\infty) \times \mathfrak{S}_1^{\varphi+}(q) \to \bR^m \backslash \{0\}.$$
        are smooth diffeomorphisms with inverses given by
\[
T_q^{-1}(v) \df \left( F(q,v),\frac{v}{F(q,v)} \right), \qquad T_q^{-1}(\xi) \df \left( F(q,\Phi_q(\xi)),\frac{\xi}{F(q,\Phi_q(\xi))} \right),
\]
respectively. The restrictions $$T_q : (0,1) \times \mathcal{S}_1^{F+}(q) \to \mathcal{B}_1^{F+}(q) \backslash \{0\},$$ 
$$\mathfrak{T}_q : (0,1) \times \mathfrak{S}_1^{\varphi+}(q) \to \mathfrak{B}_1^{\varphi+}(q) \backslash \{0\}$$ 
are smooth diffeomorphisms as well.
\end{lemma}

\begin{proof}
This is a direct consequence of the homogeneity and the positive definiteness of $F(q,\cdot)$ and the fact that $\Phi_q$ is an isomorphism from $\bR^m \backslash \{0\}$ onto $T_qM \backslash \{0\}$.
\end{proof}

 Let $dx_1\wedge\dots\wedge dx_m$ be the Euclidean volume form in $\mathbb{R}^m$, and let $d\vol_{\mathfrak{S}(q)}$ be the $(m-1)$-dimensional volume form on $\mathfrak{S}_1^{\varphi+}(q)$ induced by the ambient Euclidean metric  of $\bR^m$, with outward pointing orientation. For any $\xi \in \mathbb{R}^m$, set $$\mathfrak{F}_q
        \left(
            \xi
        \right)
    \df
        F(q, \Phi_q (\xi)).$$

\begin{lemma}
\label{lem:DisintegrationWithFinslerSpheres}
        For any $(r,\xi) \in (0,+\infty) \times \mathfrak{S}_1^{\varphi+}(q)$,
    \begin{equation}
       \big[\mathfrak{T}_q^*(dx_1\wedge \dots \wedge dx_m) \big]_{(r,\xi)}
    =
            \frac{r^{m-1}}
            {\left\|\nabla\mathfrak{F}_q(\xi)\right\|}
            \left[dr\wedge
            d\vol_{\mathfrak{S}_1^{\varphi+}(q)}\right]_{(r,\xi)}
    \end{equation}
where $\|\cdot\|$ is the Euclidean norm.
\end{lemma}
\begin{proof}
Consider vectors $v_1,\dots,v_{m-1}\in T_{\xi}\mathfrak{S}_1^{\varphi+}(q)$ orthonormal for the Euclidean scalar product. Then
\[
\left[ d\vol_{\mathfrak{S}(q)}\right]_{\xi}(v_1,\dots,v_{m-1})=1.
   \]
For all $i\in \{1,\dots,m-1\}$,
   \[
   \langle\nabla\mathfrak{F}_q(\xi),v_i\rangle=0,
   \]
  so $\left(\frac{\nabla\mathfrak{F}_q(\xi)}{\|\nabla\mathfrak{F}_q(\xi)\|},v_1,\dots,v_{m-1}\right)$ is an orthonormal basis of $\mathbb{R}^m$. Then
\[
   dx_1\wedge\dots\wedge dx_m\Bigg(\frac{\nabla\mathfrak{F}_q(\xi)}{\|\nabla\mathfrak{F}_q(\xi)\|},v_1,\dots,v_{m-1}\Bigg)=1.
   \]
   Moreover,
   \begin{align*}
       \xi&=\Bigg\langle \xi, \frac{\nabla\mathfrak{F}_q(\xi)}{\|\nabla\mathfrak{F}_q(\xi)\|}\Bigg\rangle \frac{\nabla\mathfrak{F}_q(\xi)}{\|\nabla\mathfrak{F}_q(\xi)\|}+\sum_{i=1}^{m-1}\langle \xi,v_i\rangle v_i\\
       &=\frac{1}{\|\nabla \mathfrak{F}_q(\xi)\|}\frac{\nabla\mathfrak{F}_q(\xi)}{\|\nabla\mathfrak{F}_q(\xi)\|}+\sum_{i=1}^{m-1}\langle \xi,v_i\rangle v_i
   \end{align*}
   where the second equality holds because $\mathfrak{F}_q$ is positively $1$-homogeneous:
   \[
   \langle \xi, \nabla\mathfrak{F}_q(\xi)\rangle  = d_\xi \mathfrak{F}_q(\xi) = \left. \frac{d}{dr} \right|_{r=1} \mathfrak{F}_q(r\xi) = \left. \frac{d}{dr} \right|_{r=1} r \mathfrak{F}_q(\xi)= \mathfrak{F}_q(\xi) = 1.
   \]
Set
   \[
   g(r,\xi) \df \big[\mathfrak{T}_q^*(dx_1\wedge \dots \wedge dx_m) \big]_{(r,\xi)}(\partial r,v_1,\dots,v_{m-1})
   \]
   so that
   \[
   \big[\mathfrak{T}_q^*(dx_1\wedge \dots \wedge dx_m) \big]_{(r,\xi)}=g(r,\xi)\left[dr \wedge d\vol_{\mathfrak{S}(q)}\right]_{(r,\xi)}.
   \]
   Then
   \begin{align*}
       g(r,\xi)&=dx_1\wedge\dots\wedge dx_m\big(d_{(r,\xi)}\mathfrak{T}_q(\partial r),d_{(r,\xi)}\mathfrak{T}_q(v_1),\dots,d_{(r,\xi)}\mathfrak{T}_q(v_{m-1})\big)\\
       &=dx_1\wedge\dots\wedge dx_m(\xi,rv_1,\dots,rv_{m-1})\\
       &=r^{m-1}dx_1\wedge\dots\wedge dx_m\Bigg(\frac{1}{\|\nabla \mathfrak{F}_q(\xi)\|}\frac{\nabla\mathfrak{F}_q(\xi)}{\|\nabla\mathfrak{F}_q(\xi)\|}+\sum_{i=1}^{m-1}\langle \xi,v_i\rangle v_i,v_1,\dots,v_{m-1}\Bigg)\\
       &=r^{m-1}dx_1\wedge\dots\wedge dx_m\Bigg(\frac{1}{\|\nabla \mathfrak{F}_q(\xi)\|}\frac{\nabla\mathfrak{F}_q(\xi)}{\|\nabla\mathfrak{F}_q(\xi)\|},v_1,\dots,v_{m-1}\Bigg)\\
       &=\frac{r^{m-1}}{\|\nabla\mathfrak{F}_q(\xi)\|} \, \cdot
   \end{align*}
\end{proof}

\subsection{Cylindrical extension} For any $q \in M$, the map
\[
\Psi_q  \df \exp_q \circ \, \Phi_q : \fD_q \to M, \qquad  \qquad \fD_q  \df \Phi_q^{-1}(\mathcal{D}_q) \subset \bR^m,
\]
defines a $\cC^1$ local chart on $M$, and for any $v \in T_qM$, the map
$r \mapsto \Psi_q(rv)$ is smooth in a neighborhood of $0$. Consider the function \[\fh_q:\fD_q \to \bR \qquad \text{such that }\qquad 
  \Psi_q^*\omega_\mu
=
    \fh_q \, \big(  \, \Theta(q)\, dy_1 \wedge \dots \wedge dy_m\big)
\]  
where $\omega_\mu \in \Lambda^m\left(T^*M\right)$ is the volume top form induced by $\mu$. This function inherits the regularity of $\Psi_q$, that is,  it is $\cC^{1,1}$ on $\fD_q$, $\cC^\infty$ on $\fD_q\backslash \{0\}$, and for any $v \in T_qM$ the map $r \mapsto \fh_q(rv)$ is smooth in a neighborhood of $0$.

The smoothness of the geodesic flow $\cG\cF:\cD \to M$ implies that, for any compact neighborhood $K \subset U$ of $p$, there exists $\eps_K >0$ such that for any $(q,v) \in \fS_1^{\varphi+}(K)$, the geodesic $\upeta_{q,v}$ is defined on $(-2\eps_K,2\eps_K).$ For any $q \in K$, set
\begin{align*}
  \tilde{\Psi}_q   & \df \Psi_q \circ \fT_q: (-2\eps_K,2\eps_K) \times \fS_1^{\varphi+}(q) \to M,
\end{align*}
and consider $\tilde{\fh}_q : (-2\eps_K,2\eps_K) \times \fS_1^{\varphi+}(q)\to \bR$ such that 
$$\tilde{\Psi}_q^*\omega_\mu
=
     \tilde{\fh}_q \, \big( \Theta(q) \,  dr \wedge d\vol_{\mathfrak{S}(q)} \big).$$
Note that the smoothness of the flow implies that the function $\tilde{\fh}_q$
is smooth on the open cylinder $(-2\eps_K,2\eps_K)\times \fS_1^{\varphi+}(q)$. Consider the compact cylinder
\[
\fC^{\varphi+} \df [0,\eps_K] \times \fS_1^{\varphi+}(K).
\]

\begin{lemma}\label{lem:h_tilde_remainder}
There exists $C>0$ such that for any $(r,q,v) \in \fC^{\varphi+}$,
    \begin{equation}\label{eq:H}
    |\tilde{\fh}_q
        (r,v)| \le Cr^{m-1}.
    \end{equation}
    In particular, for any $(q,w) \in \fS_1^{\varphi+}(K)$ and $k \in \{0,m-2\}$,
    \begin{equation}
        \frac{\partial^k \tilde{\fh}_q}
        {\partial r^k}
        (0,w)
        =
        0.
    \end{equation}
\end{lemma}

\begin{proof}
For $(q,w) \in \fS_1^{\varphi+}(K)$, consider an Euclidean orthonormal basis $v_1,\dots,v_{m-1}\in T_w\mathfrak{S}_1^{\varphi+}(q)$. By the chain rule, for any $r\in [0,\eps_K]$,
    \[
     d_{(r,w)}\tilde{\Psi}_q\left(1,0\right) =d_{rw}\Psi_q(w), \qquad 
    d_{(r,w)}\tilde{\Psi}_q\left(0, v_i\right) =d_{rw}\Psi_q(rv_i).
    \]
    Thus
\begin{align*}
        \tilde{\fh}_q(r,w)&=\Theta(p)^{-1}\big(\tilde{\Psi}_q^*\omega_\mu\big)_{(r,w)}((1,0),(0,v_1),\dots,(0,v_{m-1}))\\
        &=\Theta(p)^{-1}r^{m-1}(\omega_\mu)_{\Psi_q(rw)}\Big(d_{rw}\Psi_q(w),d_{rw}\Psi_q(v_1),\dots,d_{rw}\Psi_q(v_{m-1})\Big).
    \end{align*}
By property of the geodesic flow, the map $(r,q,w) \mapsto \Psi_q(rw)$
is $C^{1}$ on $\fC^{\varphi+}$, hence
\[
(r,q,w) \mapsto (\omega_\mu)_{\Psi_q(rw)}\Big(d_{rw}\Psi_q(w),d_{rw}\Psi_q(v_1),\dots,d_{rw}\Psi_q(v_{m-1})\Big)
\]
is continuous on $\fC^{\varphi+}$, so it is  bounded because $\fC^{\varphi+}$ is compact. The function $\Theta$ is positive and continuous so it is bounded below on $K$ by a positive constant, thus $\Theta(p)^{-1}$ is bounded above on $K$. This ensures the existence of $C>0$ as claimed.

To prove the result regarding the partial derivatives of $\tilde{\fh}_q$, notice that \eqref{eq:H}
implies first $\tilde{\fh}_q
        (0,w)
        =
        0$, then
        \[
       \left| \frac{\tilde{\fh}_q
        (r,w) - \tilde{\fh}_q
        (0,w)}{r}\right| \le Cr^{m-2}
        \]
        Letting $r \to 0$ yields $\frac{\partial \tilde{\fh}_q}
        {\partial r}
        (0,w)
        =
        0$. The higher-order derivatives may be treated by induction.
\end{proof}

For any $q \in K$, consider $$\widehat{\fh}_q : \fC^{\varphi+}(q)\rightarrow [0,\infty), \qquad \fC^{\varphi+}(q) \df [0,\eps_K] \times \fS_1^{\varphi+}(q)$$ defined by
    \begin{equation}
        \widehat{\fh}_q(r,w)
    :=
        \begin{cases}
            \frac{\tilde{\fh}_q(r,w)}
            {r^{m-1}}
            &
            \text{if } r> 0,\\
            \frac{1}{(m-1)!}\frac{\partial^{m-1}\tilde{\fh}_q}{\partial r^{m-1}}(0,w)
            &
            \text{if } r=0,
        \end{cases}
       \qquad \text{for any $w \in \fS_1^{\varphi+}(q)$}.
    \end{equation}

\begin{lemma}
\label{lem:overlineHisSmooth}
 For any $q \in K$, the function $\widehat{\fh}_q$ is continuous. Moreover, the partial derivatives $\frac{\partial \widehat{\fh}_q}{\partial r}$ and $\frac{\partial^2 \widehat{\fh}_q}{\partial r^2}$ exist and are continuous in $\fC^{\varphi+}(q)$.
\end{lemma}
\begin{proof}
The map $\widehat{\fh}_q$ is smooth on $\fC^{\varphi+}(q) \setminus (\{0\}\times \mathfrak{S}_1^{\varphi+}(x))$ because it coincides with the smooth map $\tilde{\fh}_q$ on this set. Thus, we only need to show $\cC^2$ regularity in $\{0\}\times \mathfrak{S}_1^{\varphi+}(x)$.

     Let us first show continuity. Consider $\overline{w} \in \mathfrak{S}_1^{\varphi+}(q)$ and $\{(r_n,w_n)\} \subset (0,\eps_K] \times \fS_1^{\varphi+}(q)$ such that $(r_n,w_n) \rightarrow (0,\overline{w})$.  
    By Lemma \ref{lem:h_tilde_remainder}, the Taylor expansion of order $m-1$ of the function $r \mapsto \tilde{\fh}_q(r,w)$ at $0$ writes as
    \begin{equation}
        \tilde{\fh}_q(r,w)
    =
        \frac{1}{(m-1)!}
        \frac{\partial^{m-1} \tilde{\fh}_q(0,w)}
        {\partial r^{m-1}}
        r^{m-1}
    +
        O(r^{m}),
    \end{equation}
    where $O(\cdot)$ is uniform in $(q,w) \in \mathfrak{S}_1^{\varphi+}(K)$ by compactness. Thus
    \begin{align}
        \lim_{n\rightarrow\infty}
        \widehat{\fh}_q(r_n,w_n)
    &=
        \lim_{n\rightarrow\infty}
        \frac{1}{r_n^{m-1}}
        \left(
            \frac{1}{(m-1)!}
        \frac{\partial^{m-1} \tilde{\fh}_q(0,w_n)}
        {\partial r^{m-1}}
        r_n^{m-1}
        +
        O\left(r_n^m\right)
        \right)\\
    &=
        \lim_{n\rightarrow\infty}
        \left(
            \frac{1}{(m-1)!}
        \frac{\partial^{m-1} \tilde{\fh}_q(0,w_n)}
        {\partial r^{m-1}}
        +
        O\left(r_n\right)
        \right)\\
        &=
        \frac{1}{(m-1)!}
        \frac{\partial^{m-1} \tilde{\fh}_q\left(0,\overline{w}\right)}
        {\partial r^{m-1}}
    =
        \widehat{\fh}_q\left(0,\overline{w}\right).
    \end{align}
Here we use that $\tilde{\fh}_q(0,\cdot)$ is smooth.

    Let us now show that $r \mapsto \widehat{\fh}_q(r,\overline{w})$ is differentiable at $0$ for any $\overline{w}\in \fS_1^{\varphi+}(q)$. By the Taylor expansion of order $m$ of $r \mapsto \tilde{\fh}_q(r,\overline{w})$ at $0$, we have
    \begin{align}
    \label{eq:taylorExpansion1}
        \tilde{\fh}_q
        \left(
            r,\overline{w}
        \right)
    =
        \frac{1}{(m-1)!}
        \frac{\partial^{m-1}\tilde{\fh}_q}
        {\partial r^{m-1}}
        \left(0,\overline{w}\right)
        r^{m-1}
        +
        \frac{1}{m!}
        \frac{\partial^{m}\tilde{\fh}_q}
        {\partial r^{m}}
        \left(0,\overline{w}\right)
        r^{m}
        +
        O\left(r^{m+1}\right)
    \end{align}
    where $O(\cdot)$ is uniform in $(q,w) \in \mathfrak{S}_1^{\varphi+}(K)$ by compactness. Thus,
    \begin{align}
        &\lim_{r \rightarrow 0}
        \frac
        {
        \widehat{\fh}_q\left(r,\overline{w}\right)
        -
        \widehat{\fh}_q\left(0,\overline{w}\right)
        }
        {r}\\
    =&\lim_{r\rightarrow 0}
        \frac{1}{r}
        \left(
            \frac
            {\tilde{\fh}_q\left(r,\overline{w}\right)}
            {r^{m-1}}
            -
            \frac{1}{(m-1)!}\frac{\partial^{m-1}\tilde{\fh}_q}{\partial r^{m-1}}\left(0,\overline{w}\right)
        \right)\\
    =&
        \lim_{r \rightarrow 0}
        \frac
        {1}
        {r}
        \Bigg(
            \frac{1}{r^{m-1}}
            \left(
                \frac{1}{(m-1)!}
                \frac{\partial^{m-1}\tilde{\fh}_q}
                {\partial r^{m-1}}
                \left(0,\overline{w}\right)
                r^{m-1}
                +
                \frac{1}{m!}
                \frac{\partial^{m}\tilde{\fh}_q}
                {\partial r^{m}}
                \left(0,\overline{w}\right)
                r^{m}
                +
                O\left(r^{m+1}\right)
            \right)\\
        &\quad\quad\quad\quad
        -
            \frac{1}{(m-1)!}\frac{\partial^{m-1}\tilde{\fh}_q}{\partial r^{m-1}}\left(0,\overline{w}\right)
        \Bigg)\\
    =&
        \lim_{r \rightarrow 0}
        \frac{1}{m!}
        \frac{\partial^{m}\tilde{\fh}_q}{\partial r^{m}}\left(0,\overline{w}\right)
        +
        O(r)
    =
         \frac{1}{m!}
        \frac{\partial^{m}\tilde{\fh}_q}{\partial r^{m}}\left(0,\overline{w}\right).
    \end{align}
    This shows the desired differentiability at $0$, and proves that
    \begin{equation}
    \label{eq:firstDerivEq}
    \frac{\partial \widehat{\fh}_q}{\partial r}\left(0,\overline{w}\right)
    =
    \frac{1}{m!}
        \frac{\partial^{m}\tilde{\fh}_q}{\partial r^{m}}\left(0,\overline{w}\right).
    \end{equation}
   
    Let us show that $\frac{\partial \widehat{\fh}_q}{\partial r} $ is continuous at $\left(0,\overline{w}\right)$. Consider a sequence $(r_n,w_n) \rightarrow \left(0,\overline{w}\right)$ as before. By the product rule, for any $(r,w) \in [0,\eps_K] \times \fS_1^{\varphi+}(q)$,
    \begin{align}
    \label{eq:productRule1}
        \frac{\partial \widehat{\fh}_q}
        {\partial r}
        (r,w)
    =
        \frac{1}{r^{m-1}}
        \left(
            \frac{\partial \tilde{\fh}_q(r,w)}
            {\partial r}
            -
            (m-1)
            \frac{\tilde{\fh}_q(r,w)}
            {r}
        \right).
    \end{align}
    We can Taylor expand $r \mapsto \frac{\partial\tilde{\fh}_q}{\partial r}(r,w)$ at $0$ to obtain
    \begin{align}
    \label{eq:TaylorExpansion2}
        \frac{\partial \tilde{\fh}_q(r,w)}
            {\partial r}
        =
            \frac{1}{(m-2)!}
            \frac{\partial^{m-1} \tilde{\fh}_q}
            {\partial r^{m-1}}(0,w)
            r^{m-2}
        +
            \frac{1}{(m-1)!}
            \frac{\partial^{m} \tilde{\fh}_q}
            {\partial r^{m}}(0,w)
            r^{m-1}
        +
            O\left(r^{m}\right),
    \end{align}
    where $O(\cdot)$ is uniform with respect to $(q,w) \in \mathfrak{S}_1^{\varphi+}(K)$. Using equations \eqref{eq:taylorExpansion1}, \eqref{eq:productRule1} and \eqref{eq:TaylorExpansion2}, we have
    \begin{align}
        &\lim_{n\rightarrow\infty}
        \left(
            \frac{\partial \widehat{\fh}_q}
            {\partial r}
            \left(
                r_n,w_n
            \right)
        \right)\\
    =&
        \lim_{n\rightarrow\infty}
        \frac{1}{r_n^{m-1}}
        \Bigg(
            \frac{1}{(m-2)!}
            \frac{\partial^{m-1} \tilde{\fh}_q}
            {\partial r^{m-1}}(0,w_n)
            r_n^{m-2}
        +
            \frac{1}{(m-1)!}
            \frac{\partial^{m} \tilde{\fh}_q}
            {\partial r^{m}}(0,w_n)
            r_n^{m-1}
        +
            O\left(r_n^{m}\right)\\
    &\quad\quad
        -
        \frac{(m-1)}{r_n}
        \left(
            \frac{1}{(m-1)!}
            \frac{\partial^{m-1}\tilde{\fh}_q}
            {\partial r^{m-1}}
            \left(0,w_n\right)
            r_n^{m-1}
            +
            \frac{1}{m!}
            \frac{\partial^{m}\tilde{\fh}_q}
            {\partial r^{m}}
            \left(0,w_n\right)
            r_n^{m}
            +
            O\left(r_n^{m+1}\right)
        \right)
        \Bigg)\\
    =&
        \lim_n
        \left(
            \left(
                \frac{1}{(m-1)!}
                -
                \frac{m-1}{m!}
            \right)
            \frac{\partial^m \tilde{\fh}_q}
            {\partial r^m}
            \left(
                0,w_n
            \right)
            +
            O(r_n)
        \right)
    =
        \frac{1}{m!}
        \frac{\partial^m \tilde{\fh}_q}
            {\partial r^m}
            \left(
                0,\overline{w}
            \right)
    =
        \frac{\partial \widehat{\fh}_q}
        {\partial r}
        \left(0,\overline{w}\right),
    \end{align}
    where we use that $\tilde{\fh}_q(0,\cdot)$ is smooth to get the penultimate equality, and \eqref{eq:firstDerivEq} for the last one. This shows the desired continuity.

    Now we show that, for any $\overline{w} \in \fS_1^{\varphi+}(q)$, the function $r\mapsto \frac{\partial \widehat{\fh}_q}{\partial r}\left(r,\overline{w}\right)$ is differentiable at $0$, and that  $\frac{\partial^2 \widehat{\fh}_q}{\partial r^2}$ is continuous at $(0,\overline{w})$. By Taylor expansion at $0$ of the maps $$r \mapsto\tilde{\fh}_q\left(r,\overline{w}\right), \qquad  r \mapsto\frac{\partial \tilde{\fh}_q}{\partial r}\left(r,\overline{w}\right),\qquad r \mapsto \frac{\partial^2 \tilde{\fh}_q}{\partial r^2}\left(r,\overline{w}\right), $$
    \begin{align}
    \label{eq:TaylorExp3}
        \tilde{\fh}_q\left(r,\overline{w}\right)
    &=
        \sum_{j=m-1}^{m+1}
        \frac{1}{j!}
        \frac{\partial^{j}\tilde{\fh}_q}
        {\partial r^{j}}
        \left(0,\overline{w}\right)
        r^{j}
        +
        O\left(r^{m+2}\right)\\
    \label{eq:TaylorExp4}
        \frac{\partial \tilde{\fh}_q}
        {\partial r}
        \left(r,\overline{w}\right)
    &=
        \sum_{j=m-1}^{m+1}
        \frac{1}{(j-1)!}
        \frac{\partial^{j}\tilde{\fh}_q}
        {\partial r^{j}}
        \left(0,\overline{w}\right)
        r^{j-1}
        +
        O\left(r^{m+1}\right)\\
    \label{eq:TaylorExp5}
    \frac{\partial^2 \tilde{\fh}_q}
        {\partial r^2}
        \left(r,\overline{w}\right)
    &=
        \sum_{j=m-1}^{m+1}
        \frac{1}{(j-2)!}
        \frac{\partial^{j}\tilde{\fh}_q}
        {\partial r^{j}}
        \left(0,\overline{w}\right)
        r^{j-2}
        +
        O\left(r^{m}\right)
    \end{align}
    where $O(\cdot)$ is uniform with respect to $(q,w) \in \fS_1^{\varphi+}(K)$. 
    Thus, by equations \eqref{eq:productRule1} and \eqref{eq:firstDerivEq} we have
    \begin{align}
    &\lim_{r \rightarrow 0}
        \frac{1}{r}
        \left(
            \frac{\partial \widehat{\fh}_q}
            {\partial r}
            \left(
                r,\overline{w}
            \right)
        -
            \frac{\partial \widehat{\fh}_q}
            {\partial r}
            \left(
                0,\overline{w}
            \right)
        \right)\\
    =&
    \lim_{r \rightarrow 0}
        \frac{1}{r}
        \left(
            \frac{1}{r^{m-1}}
            \left(
                \frac{\partial \tilde{\fh}_q(r,w)}
                {\partial r}
                -
                (m-1)
                \frac{\tilde{\fh}_q(r,w)}
                {r}
            \right)
        -
            \frac{1}{m!}
            \frac{\partial^{m}\tilde{\fh}_q}{\partial r^{m}}\left(0,\overline{w}\right)
        \right)\\
    =&
        \lim_{r \rightarrow 0}
        \frac{1}{r}
        \Bigg(
            \frac{1}{r^{m-1}}
            \Bigg(
                \sum_{j=m-1}^{m+1}
                \frac{1}{(j-1)!}
                \frac{\partial^{j}\tilde{\fh}_q}
                {\partial r^{j}}
                \left(0,\overline{w}\right)
                r^{j-1}
            +
                O\left(r^{m+1}\right)\\
    &\quad\quad
        -
            \frac{\left(m-1\right)}{r}
            \left(
                \sum_{j=m-1}^{m+1}
                \frac{1}{j!}
                \frac{\partial^{j}\tilde{\fh}_q}
                {\partial r^{j}}
                \left(0,\overline{w}\right)
                r^{j}
            \right)
            +
            O\left(r^{m+2}\right)\Bigg)
            -
            \frac{1}{m!}
            \frac{\partial^{m}\tilde{\fh}_q}{\partial r^{m}}\left(0,\overline{w}\right)
        \Bigg)\\
    =&
        \lim_{r \rightarrow 0}
        \frac{1}{r}
        \Bigg(
            \left(
                \frac{1}{m!}
                -
                \frac{(m-1)}{(m+1)!}
            \right)
            \frac{\partial^{m+1} \tilde{\fh}_q}
            {\partial r^{m+1}}
            \left(
                0, \overline{w}
            \right)
            r
            +
            O\left(r^2\right)
        \Bigg)
    =
        \frac{2}{(m+1)!}
        \frac{\partial^{m+1} \tilde{\fh}_q}
            {\partial r^{m+1}}
            \left(
                0, \overline{w}
            \right).
    \end{align}
    This shows
    \begin{align}
        \frac{\partial^2 \widehat{\fh}_q}
        {\partial r^2}
        \left(
            0, \overline{w}
        \right)
    =
        \frac{2}{(m+1)!}
        \frac{\partial^{m+1} \tilde{\fh}_q}
            {\partial r^{m+1}}
            \left(
                0, \overline{w}
            \right).
    \end{align}
    To show continuity, consider $(r_n,w_n) \rightarrow \left(0,\overline{w}\right)$ as above. First, we use the product rule to obtain, for any $r>0$ and $w \in \fS_1^{\varphi+}(q)$,
    \begin{align}
    \label{eq:productRule2}
         \frac{\partial^2 \widehat{\fh}_q}
        {\partial r^2}
        \left(
            r, w
        \right)
    =
        \frac{1}{r^{m-1}}
        \left(
            \frac{\partial^2 \tilde{\fh}_q(r,w)}
            {\partial r^2}
            -
            \frac{2(m-1)}
            {r}
            \frac
            {\partial \tilde{\fh}_q(r,w)}
            {\partial r}
            +
            m(m-1)
            \frac{\tilde{\fh}_q(r,w)}
            {r^2}
        \right).
    \end{align}
    Substituting the expansions \eqref{eq:TaylorExp3}, \eqref{eq:TaylorExp4}, \eqref{eq:TaylorExp5} into \eqref{eq:productRule2} we have
    \begin{align}
        &
        \lim_{n\rightarrow\infty}
        \frac{\partial^2 \widehat{\fh}_q}
        {\partial r^2}
        \left(
            r_n, w_n
        \right)\\
    =&\lim_{n\rightarrow\infty}
        \frac{1}{r_n^{m-1}}
        \Bigg(
            \sum_{j=m-1}^{m+1}
            \frac{1}{(j-2)!}
            \frac{\partial^{j}\tilde{\fh}_q}
            {\partial r_n^{j}}
            \left(0,w_n\right)
            r^{j-2}
            +
            O\left(r_n^{m}\right)\\
    &\quad\quad
        -
        \frac{2(m-1)}{r}
        \left(
            \sum_{j=m-1}^{m+1}
            \frac{1}{(j-1)!}
            \frac{\partial^{j}\tilde{\fh}_q}
            {\partial r^{j}}
            \left(0,\overline{w}\right)
            r^{j-1}
            +
            O\left(r^{m+1}\right)
        \right)\\
    &\quad\quad
        +
        \frac{m(m-1)}{r^2}
        \left(
            \sum_{j=m-1}^{m+1}
            \frac{1}{j!}
            \frac{\partial^{j}\tilde{\fh}_q}
            {\partial r^{j}}
            \left(0,\overline{w}\right)
            r^{j}
            +
            O\left(r^{m+2}\right)
        \right)
    \Bigg)\\
    =&
        \lim_{n\rightarrow\infty}
        \frac{1}{r^{m-1}_n}
        \left(
            \left(
                \frac{1}{(m-1)!}
                -
                \frac{2(m-1)}{m!}
                +
                \frac{m(m-1)}{(m+1)!}
            \right)
            \frac{\partial^{m+1} \tilde{\fh}_q}
            {\partial r^{m+1}}
            \left(r_n, w_n\right)
            r_n^{m-1}
        +
            O\left(r_n^{m}\right)
        \right)\\
    =&
        \frac{2}{(m+1)!}
        \frac{\partial^{m+1} \tilde{\fh}_q}
            {\partial r^{m+1}}
            \left(0, \overline{w}\right)
=
        \frac{\partial^2 \widehat{\fh}_q}
        {\partial r^2}
        \left(
            0, \overline{w}
        \right).
    \end{align}
    This shows the desired continuity, finishing the proof.
\end{proof}

\subsection{Differentiating the density}

Recall that $(e^{1},\ldots,e^{m})$ denotes the orthonormal basis of $\bR^m$. Since
\[
[dy_1 \wedge \ldots \wedge dy_m] (e^1,\ldots,e^m) = 1 
\]
we obtain that, for any $q \in U$ and $\xi \in \fD_q$,
\[
\fh_q(\xi) = \Theta(q)^{-1}[\Psi_q^*\omega_\mu]_\xi(e^{1},\ldots,e^{m}).
\]
Then
\begin{align*}
d_0 \fh_q(\xi) & = \left.\frac{\partial}{\partial t}\right|_{t=0} \fh_q(t\xi) =  \Theta(q)^{-1}\left.\frac{\partial}{\partial t}\right|_{t=0}[\Psi_q^*\omega_\mu]_{t\xi}(e^1,\ldots,e^m) \, \cdot
\end{align*}
The previous time-derivative may be computed as follows.
\begin{lemma}
\label{lem:covariantDerivative}
    For any $q \in U$ and $\xi\in\fS_1^{\varphi+}(q)$, consider a non-zero vector field $X$ defined in a neighborhood $V \subset M$ of the image of $(-\eps_K,\eps_K)$ through the geodesic $\upeta \df \upeta_{q,\Phi_q(\xi)}$ and such that
    $X(\upeta)=\upeta'$. Then
    \[
    \left.\frac{\partial}{\partial t}\right|_{t=0}\big[\Psi_q^*\omega_\mu\big]_{t\xi}(e^1,\ldots,e^m)  = 
\big[\nabla_X^X\omega_\mu\big]_q\left(d_q\Psi_q(e^1),\dots,d_q \Psi_q(e^m)\right).
    \]
\end{lemma}
\begin{proof}
     Let $v_1, \dots,v_{m-1} \in \mathbb{R}^{m-1}$ be such that $(\xi,v_1, \dots,v_{m-1})$ is an orthonormal basis. Then
    \[
\big[\Psi_q^*\omega_\mu\big]_{t\xi}(e_1,\dots,e_m)=\big[\Psi_q^*\omega_\mu\big]_{t\xi}(\xi,v_1,\dots,v_{m-1}).
    \]
   Let $J_1,\ldots,J_m$ be the Jacobi fields along $\upeta$ such that $J_i(p)=0$ and $\nabla_X^XJ_i(p)=d_0\Psi_q(v_i)$.
    Then for any $t \in [0,\eps_K]$,
    \[
X(\upeta(t))=d_{t \xi}\Psi_q(\xi),\qquad 
    J_i(\upeta(t))=d_{t\xi}\Psi_q(tv_i).
    \]
   Notice that $\nabla_X^XX=0$ along $\upeta$ because  $\upeta$ is a geodesic. We can then perform the following computation, where all the expressions are evaluated in $\upeta(t)$:
    \begin{align}
         X\cdot\Psi_q^*\omega_{\mu}(\xi,v_1,\dots,v_{m-1})&
        =X\cdot\omega_\mu(X,J_1/t,\dots,J_{m-1}/t)\\
        &=[\nabla_X^X\omega_\mu](X,J_1/t,\dots,J_{m-1}/t)\\
        &\phantom{=}+\omega_\mu(\nabla_X^XX,J_1/t,\dots,J_{m-1}/t)\\
        &\phantom{=}+\sum_{i=1}^m \omega_\mu\big(X,\dots,\nabla_X^X(J_i/t),\dots\big)\\
        &=\nabla_X^X\omega_\mu(X,J_1/t,\dots,J_{m-1}/t)\\
        &\phantom{=}+\sum_{i=1}^m \omega_\mu\big(X,\dots,\frac{1}{t}\left(\nabla_X^XJ_i-J_i/t\right),\dots\big). \label{eq:X_nabla}
    \end{align}
    Now we calculate the norm of the vector $\frac{1}{t}\left(\nabla^X_XJ_i-J_i/t\right)$.
    Notice that since $\Psi_q$ is a $C^{1,1}$ function, we have that $d_q\Psi$ is Lipschitz and so, since $\|v_i\|=1$, there must exist $M>0$ independent of $\xi$ such that for all $t\in(-\eps_q,\eps_q)$
    \begin{equation}
    \label{eq:bound_Ji}
    F(\upeta(t),J_i(\upeta(t))\le Mt.
    \end{equation}
    On the other hand we have that $Y_i=\nabla_XJ_i$ satisfies the equation
    \[
    \nabla_X^XY_i=\nabla_X^X\nabla_X^XJ_i=-R_X(J_i).
    \]
    We can write this in the local coordinates $(x^{i})$ induced by $\varphi$. Let $\zeta_\xi(t)=\varphi(\Psi_q(t\xi))$, $\tilde{Y}_i=(d\varphi)_*Y_i$ and $\tilde{J}_i=(d\varphi)_*J_i$. Thus for all $j$
    \[
    \frac{d}{dt}\tilde{Y}_i^j(\zeta_\xi(t))+\sum_{l,k=1}^m
    \Gamma^j_{l,k}\left(\zeta'_\xi(t)\right)\left(\zeta'_\xi(t)\right)^l\tilde{Y}_i^k(\zeta_\xi(t))=-\sum_{k=1}^mR_k^j\left(\zeta'_\xi(t)\right)\tilde{J}_i^k.
    \]
    We can add all equations for $j=1,\dots,m$ and multiply by $\|\tilde{Y}_i(\zeta_\xi(t))\|$ to obtain
    \begin{align*}
    \frac{1}{2}\frac{d}{dt}&\|\tilde{Y}_i(\zeta_\xi(t))\|^2=\\
    &\Bigg(-\sum_{j,k=1}^mR^j_k(\zeta'_\xi(t))\tilde{Y}_i^k(\zeta_\xi(t))-\sum_{j,l,k=1}^m\Gamma_{l,k}^j(\zeta'_\xi(t))(\zeta'_\xi(t))^l\tilde{J}_i^k(\zeta_\xi(t)) \Bigg)\|\tilde{Y}_i(\zeta_\xi(t))\|.
    \end{align*}
    Use the fact that $\Gamma_{l,k}^j(\zeta'_\xi(t))$, $R^j_k(\zeta'_\xi(t))$ and $(\zeta'_\xi(t))^l$ are uniformly bounded with respect to $\xi$ to conclude that there exists $K>0$ independent of $\xi$ such that 
    \[
    \frac{1}{2}\frac{d}{dt}\|\tilde{Y}_i(\zeta_\xi(t))\|^2\le K\Big(\|\tilde{Y}_i(\zeta_\xi(t))\|^2+\|\tilde{Y}_i(\zeta_\xi(t))\|\Big).
    \]
    From this we conclude that 
    \[
    \frac{d}{dt}\|\tilde{Y}_i(\zeta_\xi(t))\|\le K\Big(\|\tilde{Y}_i(\zeta_\xi(t))\|+1\Big).
    \]
    Notice that $\|\tilde{Y}_i(0)\|=1$ and so integrating we conclude
    \begin{equation}
        \label{eq:norm_tilde_Y}
        \|\tilde{Y}(\zeta_\xi(t))\|\le 2 e^{Kt} \le 2 e^{K \eps_q}
    \end{equation}
    and this bound is independent of the direction $\xi$. We can also define a vector field $Z_i$ such that $$Z_i(\Psi_q(t\xi))=t\nabla_X^XJ_i-J_i.$$ Using equations \eqref{eq:bound_Ji} and \eqref{eq:norm_tilde_Y} we can find $\tilde{C}>0$ independent of $\xi$ such that
    \begin{equation}
        \label{eq:tilde_C}
        F(\Psi_q(t\xi),Z_i(\Psi_q(t\xi)))\le \tilde{C}t.
    \end{equation}
    This vector field also satisfies the equation 
    \[
    \nabla_X^XZ_i=-tR_X(J_i).
    \]
    In coordinates $(x^{i})$ with $\tilde{Z}_i=(d\varphi)_*Z_i$, this reads
    \[
    \frac{d}{dt}\tilde{Z}_i^j(\zeta_\xi(t))=-t \sum_{j,k=1}^mR^j_k(\zeta'_\xi(t))\tilde{Z}_i^k(\zeta_\xi(t))-t \sum_{j,l,k=1}^m\Gamma_{l,k}^j(\zeta'_\xi(t))(\zeta'_\xi(t))^l\tilde{J}_i^k(\zeta_\xi(t)).
    \]
    Using equations \eqref{eq:bound_Ji} and \eqref{eq:tilde_C}, we can find $\tilde{K}$ independent of $\xi$ such that 
    \[
    \Big\|\frac{d}{dt}\tilde{Z}_i^j(\zeta_\xi(t))\Big\|\le \tilde{K}t^2.
    \]
    Integrating and using the fact that $\tilde{Z}_i^j(0)=0$, we must have
    \[
    \|\tilde{Z}_i^j(\zeta_\xi(t))\|=O(t^3)
    \]
    or equivalently
    \begin{equation}
    \label{eq:Z_bound}
    F(\Psi_q(t\xi),Z_i(\Psi_q(t\xi)))=O(t^3)
    \end{equation}
    with the bound independent of $\xi$.
    With this, using \eqref{eq:X_nabla} and \eqref{eq:Z_bound}, we conclude that
    \begin{align*}
        \frac{d}{dt}\big[\Psi_q^*\omega_\mu\big]_{t\xi}(\xi,v_1,\dots,v_{m-1})&=\big[\nabla^X_X\omega_\mu\big]_{\Psi_q(t\xi)}(X,J_1/t,\dots,J_{m-1}/t)+O(t)\\
        &=\big[\Psi_q^*(\nabla_X^X\omega_\mu)\big]_{t\xi}(\xi,v_1,\dots,v_{m-1})+O(t)\\
        &=\big[\Psi_q^*(\nabla_X^X\omega_\mu)\big]_{t\xi}(e_1,\dots,e_m)+O(t)
    \end{align*}
    which implies the desired result as $t \to 0$.
\end{proof}

\begin{lemma}
\label{lem:derivative_h}
    There exists a neighborhood $V$ of $p$ such that, for any $q \in V$ and $\xi \in \bR^m$,
    \begin{equation}
            d_0 \fh_q
        (
        \xi)
        =
        -\fh_q(0)\, S\left(q,
            \Phi_q\left(
                \xi
            \right)
        \right).
    \end{equation}
\end{lemma}
\begin{proof}
    Consider the geodesic given by $\upeta : (-\eps_K,\eps_K) \to M$ sending $t$ to $\Psi_p(t\xi)$. We can find a neighborhood $V$ of $\upeta\left((-\eps_K,\eps_K)\right)$ and a non zero vector field $X$ such that $X(\upeta) = \upeta'$. Consider the Riemannian metric in $V$ given by
    \begin{equation}
        \left(
            g_X
        \right)_q
        \left(
            \xi_1,\xi_2
        \right)
        =
        g_{(q,X(q))}\left(
            \xi_1, \xi_2
        \right) \qquad \forall\,  q \in V, \, \forall \,\xi_1,\xi_2 \in T_qM.
    \end{equation}
    Let $\di\vol_{g_X}$ and  $\nabla_X^{g_X}$ be the volume form and Levi-Civita connection induced by $g_X$, respectively. We observe that
    \[
    \nabla_X^{g_X}\di\vol_{g_X}=0.
    \]
    By \cite[Proposition 4.6]{Ohta}, we also have
    \begin{equation}
        \nabla_X^{X}\di\vol_{g_X}
        =
        0.
    \end{equation}
    Now we compute, for any $q \in V$:
    \begin{align*}
        [\omega_\mu]_q&=[(\Psi_p^{-1})^*(\fh_q\, \Theta(q)\, dy_1\wedge\dots\wedge dy_m)]_q\\
        &=\left[ (\Psi_q^{-1})^*\Big(e^{-\delta(\Psi_q(\cdot),X(\Psi_q(\cdot)))}\sqrt{\det(g_{ij}(\Psi_q(\cdot),X(\Psi_q(\cdot)))}\, \Theta(q)\, dy_1\wedge\dots\wedge dy_m\Big)\right]_q\\
        &=e^{-\delta(q,X(q))}\left[(\Psi_q^{-1})^*\Big(\sqrt{\det(g_{ij}(\Psi_q(\cdot),X(\Psi_q(\cdot)))}\, \Theta(q)\, dy_1\wedge\dots\wedge dy_m\Big)\right]_q\\
        &=e^{-\delta(q,X(q))}[\di\vol_{g_X}]_q
    \end{align*}
    where we use that $\delta$ is independent of the local chart to justify the  second line. We now take the covariant derivative with respect to $X$ with reference vector $X$:
\begin{align*}
[\nabla_X^X\omega_\mu]_q&=[\nabla_X^X(e^{-\delta(\cdot,X(\cdot))}\di\vol_{g_X})]_q=\big(\nabla_X^Xe^{-\delta(\cdot,X(\cdot))}\big)(q)[\di\vol_{g_X}]_q+e^{-\delta(q,X(q))}[\nabla_X^X\di\vol_{g_X}]_q\\
&= \left( \left.\frac{d}{dt}\right|_{t=0}e^{-\delta(\Psi_q(t\xi),X(\Psi_q(t\xi)))}\right)[\di\vol_{g_X}]_q+0\\
&=-\Big(\left.\frac{d}{dt}\right|_{t=0}\delta(\Psi_q(t\xi),X(\Psi_q(t\xi)))\Big)e^{-\delta(q,X(q))}\big[\di\vol_{g_X}\big]_q\\
&=-S(q,X(q))\frac{\fh_q(0)}{\sqrt{{\det(g_{ij}(q,X(q))}}}\big[\di\vol_{g_X}\big]_q.
\end{align*}
By Lemma \ref{lem:covariantDerivative} and the fact that $\di\vol_{g_X}(d_q\Psi_q(e_1),\dots,d_q\Psi_q(e_m))=\sqrt{{\det(g_{ij}(q,X(q))}}$ we get the desired equality.
\end{proof}

\subsection{Density expansion: proof}
We are now in a position to establish Proposition \ref{prop:1}. We prove the equivalent coordinate version.

\begin{prop}\label{prop:Taylor_density}
For any $p \in M$, there exist an open neighborhood $V \subset M$ of $p$, a constant $C>0$ and a function $\mathfrak{Rem}:\fB_1^{\varphi+}(V)\to \mathbb{R}$, such that for any $(q,v) \in \fB_1^{\varphi+}(V)$,
    \begin{equation}
        \fh_q(\xi)
    =
        \fh_q(0) 
        -
        \fh_q(0)\, S
        \big(
            q,
            \Phi_q
            \left(
            \xi
            \right)
        \big)
        +
        \mathfrak{Rem}(q,\xi) \qquad \text{with} \qquad |\mathfrak{Rem}(q,\xi) |\le C\|\xi\|^2
        \end{equation} 
\end{prop}
\begin{proof}
    Define $h_{q,F}(r,w) := \widehat{\fh}_q(r,w)\left\|\nabla \mathfrak{F}_q(w)\right\|$. By Lemma \ref{lem:inverseOfT} and Lemma \ref{lem:DisintegrationWithFinslerSpheres}, we have for all $\xi \in \fD_q \setminus \{0\}$,
    \begin{align}
        \left(
            \mathfrak{h}_p \, \Theta(p)\, dy_1 \wedge \dots dy_m
        \right)_\xi
    &=
        \left(\Psi_p^* \omega_\mu\right)_\xi
    =        
    \left(
        \left(\mathfrak{T}_q^{-1}\right)^* \left( \Psi_q \circ \mathfrak{T}_q\right)^*\omega_\mu
    \right)_{\xi}\\
    &=
    \left(
        \left(\mathfrak{T}_q^{-1}\right)^*
        \tilde{\Psi}_q^*
        \omega_\mu
    \right)_\xi\\
    &=
    \left(
        \left(
            \mathfrak{T}_q^{-1}
        \right)^*
        \left(
            \frac{\left\|\nabla \mathfrak{F}_q(w)\right\|\tilde{\fh}_q}{r^{m-1}}
            \frac{r^{m-1}}
            {\left\|\nabla \mathfrak{F}_q(w)\right\|}
            dr\wedge d\vol_{\mathfrak{S}_1^{\varphi+}(q)}
        \right)
    \right)_\xi\\
    &=
        \left(
        \left(
            \mathfrak{T}_q^{-1}
        \right)^*
        \left(
            h_{q,F}
            \frac{r^{m-1}}
            {\left\|\nabla \mathfrak{F}_q(w)\right\|}
            dr\wedge d\vol_{\mathfrak{S}_1^{\varphi+}(q)}
        \right)
    \right)_\xi\\
    &=
        h_{q,F}\left(\mathfrak{T}_q^{-1}\left(\xi\right)\right)
        \left(\, \Theta(p)\, dy_1\wedge \dots \wedge dy_m\right)_\xi
    \end{align}
    so $\mathfrak{h}_q =
        h_{q,F}\circ \mathfrak{T}_q^{-1}$. By the continuity of $\mathfrak{h}_q$ and $h_{q,F}$, given $w \in \mathfrak{S}_1^{\varphi+}(q)$, we have
    \begin{equation}
    \label{eq:h_and_hF}
        \mathfrak{h}_q(0)
        =
        \lim_{t \rightarrow 0}
        \mathfrak{h}_q(tw)
        =
        \lim_{t \rightarrow 0}
        h_{q,F}\circ \mathfrak{T}_q^{-1} (tw)
        =
        \lim_{t \rightarrow 0}
        h_{q,F}(t,w)
        =
        h_{q,F}(0,w).
    \end{equation}
    What is more, we also have
    \begin{equation}
    \label{eq:derivative_h_and_hF}
    \left.\frac{\partial}{\partial r}\right|_{r=0}h_{q,F}(r,w)=\left.\frac{\partial}{\partial r}\right|_{r=0}\mathfrak{h}_q\circ \mathfrak{T}_q(r,w)=d_0\mathfrak{h}_q(w).
    \end{equation}
    By Lemma \ref{lem:overlineHisSmooth}, the first and second derivatives in $r$ of $h_{q,F}$ exist and are continuous. Consider the remainder given by
    \begin{equation}
        \text{Rem}_q(r,w)
    =
        \begin{cases}
        \frac{1}{r^2}
        \left|
        h_{q,F}(r,w)
        -
        h_{q,F}(0,w)
        -
        r
        \frac{\partial h_{q,F}}
        {\partial r}
        (0,w)
        \right|
        &
        \text{if } r >0\\
        &
        \\
        \left|
        \frac{\partial^2}
        {\partial r^2}
        h_{q,F}(0,w)
        \right|
        &
        \text{if } r = 0
        \end{cases}.
    \end{equation}
    Let us show that the function $\text{Rem}_q(r,w)$ is continuous in $\fC^{\varphi+}(q)$. It is clearly continuous at points $(r,w) \in \fC^{\varphi+}(q)$, where $r \neq 0$, by Lemma \ref{lem:overlineHisSmooth}. On the other hand, if we have a sequence $r_n \rightarrow 0$ and $w_n \rightarrow w \in \fC^{\varphi+}(q)$, by the mean value theorem and Lemma \ref{lem:overlineHisSmooth}, there exists $\tilde{r}_n \in (0,r_n)$ such that
    \begin{align}
        \lim_{n \rightarrow \infty}
        \text{Rem}_q(r_n,w_n)
    =&
        \lim_{n \rightarrow \infty}
        \frac{1}{r_n^2}
        \left|
        h_{q,F}(r_n,w_n)
        -
        h_{q,F}(0,w_n)
        -
        r_n
        \frac{\partial h_{q,F}}
        {\partial r}
        (0,w_n)
        \right|\\
    =&
        \lim_{n \rightarrow \infty}
        \left|
            \frac
            {\partial^2 h_{q,F}}
            {\partial r^2}
            \left(\tilde{r}_n, w_n\right)
        \right|
    =
        \left|
            \frac
            {\partial^2 h_{q,F}}
            {\partial r^2}
            (0, w)
        \right|
    =
        \text{Rem}_q(0,w).
    \end{align}By the Weierstrass extreme value theorem, the function $\text{Rem}_q$ is bounded on the compact set $[0,\eps_K] \times \mathfrak{S}_1^{\varphi+}(q) \subset \fC^{\varphi+}(q)$. Thus there exists $C>0$ such that $\text{Rem}_q(r,w) \leq C$, showing that
    \begin{equation}
        h_{q,F}(r,w)
    =
        h_{q,F}(0,w)
        +
        r
        \frac{\partial h_{q,F}}
        {\partial r}(0,w)
        +
        O\left(r^2\right)
    \end{equation}
    where $O(\cdot)$ is uniformly bounded with respect to $w \in \mathfrak{S}_1^{\varphi+}(q)$.
    Hence, due to \eqref{eq:h_and_hF} and \eqref{eq:derivative_h_and_hF}, we get
    \[
    \mathfrak{h}_q(rw)=h_{q,F}(r,w)=\mathfrak{h}_q(0)+d_0\mathfrak{h}_q(w)r+O(r^2).
    \]    The quantity $\text{Rem}_q(r,w)$ varies continuously with respect to $q$ as well, hence the map
    \[\mathfrak{Rem}:\fS_1^{\varphi+}(V)\to \mathbb{R}, \qquad \mathfrak{Rem}(q,w) \df \text{Rem}_q\left( F(q,w), \frac{w}{F(q,w)} \right)
    \]
    is continuous. Therefore, the previous $O(r^2)$ is also uniform in $q$. Then we apply Lemma \ref{lem:derivative_h} to deduce the claimed result.
\end{proof}

\section{Pointwise formulas}\label{sec:pointwise}

In this section, we prove Theorem \ref{th:main1}. For this purpose, let us provide the precise definition of the operators involved there. Consider a measured Finsler manifold  $(M,F,\mu)$. For any $p,q \in M$ and $r>0$, set
\begin{align*}
k_r(p,q) & \df \frac{1}{2r^2} \left( \frac{1_{B_r^+(p)}(q)}{\mu(B_r^+(p))} + \frac{1_{B_r^-(p)}(q)}{\mu(B_r^-(p))} \right),\\
\tilde{k}_r(p,q) & \df \frac{1}{4r^2}\left( \frac{1_{B_r^+(p)}(q)}{\mu(B_r^+(p))} + \frac{1_{B_r^-(p)}(q)}{\mu(B_r^-(p))} + \frac{1_{B_r^+(p)}(q)}{\mu(B_r^+(q))}  + \frac{1_{B_r^-(p)}(q)}{\mu(B_r^-(q))}\right).
\end{align*}
For any $f \in \cC^\infty(M)$, set
\begin{align*}
\mathfrak{L}_rf(p) & \df  \int_X k_r(p,q)(f(q)-f(p)) \di \mu(q),\\
\tilde{\mathfrak{L}}_rf(p) & \df  \int_X \tilde{k}_r(p,q)(f(q)-f(p)) \di \mu(q).
\end{align*}
The $L^2$ study carried out in Section \ref{sec:L2} motivates these definitions. 

\subsection{Proof of the formula for $\mathfrak{L}$}

\subsubsection*{Step 1.}  We prove that there exists $C>0$ locally independent of $p$ such that for any $r>0$,
\begin{equation}
\label{eq:differenceOfMeasureBalls}
\left|\mu(B_r^\pm(x)) -r^m\mu_p(\cB_1^+(p)) \right| \le Cr^{m+1}.
\end{equation}

Let us begin with $\mu(B_r^+(x))$. Apply an exponential change of coordinates and then Proposition \ref{prop:1} to get
\begin{align*}
    \mu(B_r^+(x)) &  = \int_{\cB_r^+(p)} h_p(v) \di v\\
    & = \int_{\cB_r^+(p)} h_p(0)(1-S(p,v)) + \mathrm{Rem}(p,v)\di v\\
   & = \mu_p(\cB_r^+(p)) - h_p(0) \int_{\cB_r^+(p)}S(p,v)\di v + \int_{\cB_r^+(p)}\mathrm{Rem}(p,v)\di v.
\end{align*}
But 
\[
\mu_p(\cB_r^+(p)) = r^m \mu_p(\cB_1^+(p)),
\]
\[
h_p(0)\int_{\cB_r^+(p)}S(p,v)\di v = r^{m+1}\int_{\cB_1^+(p)}S(p,v)\di \mu_p(v),
\]
and Proposition \ref{prop:1} ensures there exists $C'>0$ locally independent of $p$ such that
\begin{align*}
\left| \int_{\cB_r^+(p)}\mathrm{Rem}(p,v)\di v \right|  \le \int_{\cB_r^+(p)} |\mathrm{Rem}(p,v)| \di v& \le C' \int_{\cB_r^+(p)} F^2(p,v) \di v&\\
& \le C'r^2\cL^m(\cB_r^+(p))\\
&= C'r^{m+2}\cL^m(\cB_1^+(p)).
\end{align*}
The continuous dependence  with respect to $p$ of $\int_{\cB_1^+(p)}S(p,v)\mu_p(v)$ and $\cL^m(\cB_1^+(p))$ implies the existence of $C>0$ locally independent of $p$ such that
\[
\left|
- h_p(0)\int_{\cB_r^+(p)}S(p,v)\di v + \int_{\cB_r^+(p)}\mathrm{Rem}(p,v)\di v
\right| \le Cr^{m+1}.
\]
This gives the desired result for $\mu(B_r^+(x))$.
The same argument applied to the reverse Finsler structure $\overleftarrow{F}$ yields 
\[
\left|\mu(B_r^-(x)) - r^m \mu_p(\overleftarrow{\cB}_1^+(p)) \right| \le Cr^{m+1}.
\]
The claim follows because $\overleftarrow{\cB}_1^+(p) = \cB_1^-(p)$ and $\mu_p(\cB_1^-(p)) = \mu_p(\cB_1^+(p))$.

\subsubsection*{Step 2.} We provide a decomposition in three pieces of the integrals
\[
\int_{B_r^\pm(p)} f(q)-f(p) \di \mu(q).
\]

Let us begin with the integral over $B_r^+(p)$. Consider the measures
\begin{align*}
    \sigma_p & \df T^*\nu_p \in \mathcal{M}(\mathbb{R}_+^* \times  \cS^{+}_1(p))\\
   \alpha_p & \df \pi_\# \sigma_p \in \mathcal{M}(\cS^{+}_1(p)))
\end{align*}
where $\pi : \mathbb{R}_+^* \times  \cS^+_1(p) \to \cS^+_1(p)$ is the projection onto the second variable. Let
\[
\{\tau_{p,\theta}\}_{\theta \in \cS^{+}_1(p)} \subset  \mathcal{M}(\mathbb{R}_+)
\]
be the disintegration of $\sigma_p$ with respect to $\pi$ (see e.g.~\cite[Section 10.6]{Bogachev}). We use change of variables via $\exp_p$ ($\tilde{f}\df f \circ \exp_p$), then via $T_p$, disintegration, and Proposition \ref{prop:2}, to write
\begin{align*}
    \int_{B_r^+(p)} f(y)-f(p) \di \mu(y) & = \int_{\mathcal{B}_r^+(p)} \tilde{f}(v)-\tilde{f}(0) \di \nu_p(v) \\
    & = \int_{(0,r] \times \cS^+_1(p)} \tilde{f} \circ T_p(\rho,\theta)-\tilde{f}(0) \di \sigma_{p}(\rho,\theta) \\
    & = \int_{\cS^+_1(p)} \int_0^r  \tilde{f} \circ T_p(\rho,\theta)-\tilde{f}(0) \di \tau_{p,\theta}(\rho) \di \alpha(\theta) \\
    & = \int_{\cS^+_1(p)} \int_0^r  (f \circ \upeta_{p,\theta}) (\rho)-(f \circ \upeta_{p,\theta}) (0) \di \tau_{p,\theta}(\rho) \di \alpha(\theta) \\
    & = \mathrm{I}_r(p) + \mathrm{II}_r(p) + \mathrm{III}_r(p)
\end{align*}
where
\begin{align*}
    \mathrm{I}_r(p) &  \df  \int_{\cS^+_1(p)} \int_0^r  (f \circ \upeta_{p,\theta})'(0) \, \rho  \di \tau_{p,\theta}(\rho) \di \alpha(\theta) \\
    \mathrm{II}_r(p)  & \df \frac{1}{2}\int_{\cS^+_1(p)} \int_0^r  (f \circ \upeta_{p,\theta})''(0) \, \rho^2 \di \tau_{p,\theta}(\rho) \di \alpha(\theta) \\
    \mathrm{III}_r(p) &  \df \int_{\cS^+_1(p)} \int_0^r  \mathrm{Rem}_f(p, \theta) \, \rho^3 \di \tau_{p,\theta}(\rho) \di \alpha(\theta).
\end{align*}

Similarly, using that $B_r^-(p)=\overleftarrow{B}_r(p)$,
\begin{align*}
\int_{B_r^-(p)} f(q)-f(p) \di \mu(q) & = \int_{\overleftarrow{B}_r(p)} f(q)-f(p) \di \mu(q)\\
& =  \overleftarrow{\mathrm{I}_r}(p) +  \overleftarrow{\mathrm{II}_r}(p) +  \overleftarrow{\mathrm{III}_r}(p)
\end{align*}
with
\begin{align*}
    \overleftarrow{\mathrm{I}_r}(p) &  \df  \int_{\overleftarrow{\cS}^+_1(p)} \int_0^r  (f \circ \upeta_{p,\theta})'(0) \, \rho  \di \overleftarrow{\tau}_{p,\theta}(\rho) \di \overleftarrow{\alpha}(\theta) \\
    \overleftarrow{\mathrm{II}_r}(p)  & \df \frac{1}{2}\int_{\overleftarrow{\cS}^+_1(p)} \int_0^r  (f \circ \upeta_{p,\theta})''(0) \, \rho^2 \di \overleftarrow{\tau}_{p,\theta}(\rho) \di \overleftarrow{\alpha}(\theta) \\
    \overleftarrow{\mathrm{III}_r}(p) &  \df \int_{\overleftarrow{\cS}^+_1(p)} \int_0^r  \mathrm{Rem}_f(p, \theta) \, \rho^3 \di \overleftarrow{\tau}_{p,\theta}(\rho) \di \overleftarrow{\alpha}(\theta).
\end{align*}

\subsubsection*{Step 3.} We prove that there exists $C>0$ locally independent of $p$ such that for any $r>0$,
\[
\left | \frac{\mathrm{I}_r(p) + \overleftarrow{\mathrm{I}_r}(p)}{2r^2}  + r^m \int_{\cB_1^+(p)} d_p f(v)\,  S(p,v) \di \mu_p(v) \right| \le C r^{m+1}.
\]

Since $(f \circ \upeta_{p,\theta})'(0) = d_pf(\theta)$, we obtain 
\begin{align*}
    \mathrm{I}_r(p) &  = \int_{\cS^+_1(p)} \int_0^r d_pf(\rho\theta)  \di \tau_{p,\theta}^+(\rho) \di \alpha^+(\theta) \\
    & = \int_{\cS^+_1(p)} \int_0^r d_pf\circ T_p(\rho,\theta)  \di \tau_{p,\theta}^+(\rho) \di \alpha^+(\theta)\\
     & = \int_{(0,r]\times \cS^+_1(p)} d_pf\circ T_p(\rho,\theta) \di \sigma_{p}^+(\rho,\theta)\\
    & = \int_{\cB_r^{+}(p)} d_pf(v) \di \nu_p(v) = \int_{\cB_r^{+}(p)} d_pf(v) h_p(v)\di v.
\end{align*}
Thanks to Proposition \ref{prop:1},
\begin{align*}
\mathrm{I}_r(p) & =  \int_{\cB_r^+(p)} d_pf(v) \di v -  \int_{\cB_r^+(p)} d_pf(v)\, S(p,v)\di v  + \int_{\cB_r^+(p)} d_pf(v)\, \mathrm{Rem}(p,v)\di v \\
& =  r^{m+1}\int_{\cB_1^+(p)} d_pf(v) \di v -  r^{m+2}\int_{\cB_1^+(p)} d_pf(v)\, S(p,v)\di v\\
& \qquad \qquad \qquad \qquad \quad \qquad \quad + \int_{\cB_r^+(p)} d_pf(v)\, \mathrm{Rem}(p,v)\di v.
\end{align*}
Similarly,
\begin{align*}
\overleftarrow{\mathrm{I}_r}(p) & = \int_{\overleftarrow{\cB}_r^{+}(p)} d_pf(v) \overleftarrow{h_p}(v)\di v\\
& = r^{m+1}\int_{\overleftarrow{\cB}_1^+(p)} d_pf(v) \di v - r^{m+2}\int_{\overleftarrow{\cB}_1^+(p)} d_pf(v)\, \overleftarrow{S}(p,v) \di v\\
& \qquad \qquad \qquad \qquad \quad \qquad \quad+ \int_{\overleftarrow{\cB}_r^+(p)}d_pf(v)\,  \overleftarrow{\mathrm{Rem}}(p,v) \di v.
\end{align*}
Apply the identity $\overleftarrow{\cB}_1^+(p)=\cB_1^-(p)$ and the change of variables $v = -w$ to get
\[
\int_{\overleftarrow{\cB}_1^+(p)} d_pf(v) \di v  = \int_{\cB_1^-(p)} d_pf(v) \di v  = \int_{\cB_1^+(p)} d_pf(-w) \di w = -\int_{\cB_1^+(p)} d_pf(w) \di w,
\]
and
\begin{align*}    
\int_{\overleftarrow{\cB}_1^+(p)} d_pf(v)\, \overleftarrow{S}(p,v) \di v & = 
-\int_{\overleftarrow{\cB}_1^+(p)} d_pf(v) \,  S(p,-v) \di \mu_p(v)\\
&  = -\int_{\cB_1^-(p)} d_pf(v) \,  S(p,-v) \di \mu_p(v) \\
& = \int_{\cB_1^+(p)} d_pf(w) \,  S(p,w) \di \mu_p(w).
\end{align*}
Thus
\begin{align*}
\frac{\mathrm{I}_r(p) + \overleftarrow{\mathrm{I}_r}(p)}{2r^2} & =   r^m \int_{\cB_1^+(p)} d_p f(v)\,  S(p,v) \di \mu_p(v) \\
& + \int_{\cB_r^+(p)} d_pf(v)\, \mathrm{Rem}(p,v)\di v+ \int_{\overleftarrow{\cB}_r^+(p)}d_pf(v)\,  \overleftarrow{\mathrm{Rem}}(p,v) \di v
\end{align*}
Proposition \ref{prop:1} also grants the existence of $C>0$ locally independent of $p$ such that
\begin{align}
& \phantom{=} \left| \int_{\cB_r^+(p)} d_pf(v)\, \mathrm{Rem}(p,v)\di v + \int_{\overleftarrow{\cB}_r^+(p)}d_pf(v)\,  \overleftarrow{\mathrm{Rem}}(p,v) \di v\right|\\
& \le  C \left( \int_{\cB_r^+(p)} |d_pf(v)| \, F^2(p,v) \di \mu_p(v) +  \int_{\overleftarrow{\cB}_r^+(p)} |d_pf(v)| \, \overleftarrow{F}^2(p,v) \di \mu_p(v)\right)\\
& \le C r^2 \left( \int_{\cB_r^+(p)} |d_pf(v)| \di \mu_p(v) +  \int_{\overleftarrow{\cB}_r^+(p)}  |d_pf(v)| \di \mu_p(v)\right)\\
& = C r^{3+m} \left( \int_{\cB_1^+(p)} |d_pf(v)| \di \mu_p(v) +  \int_{\overleftarrow{\cB}_1^+(p)}  |d_pf(v)| \di \mu_p(v)\right).
\end{align}
Since the previous integrals depend continuously on $p$, they may be bounded locally uniformly. This yields to the conclusion.

\subsubsection*{Step 4.} We prove that there exists $C>0$ locally independent of $p$ such that for any $r>0$,
\[\left| 
\frac{\mathrm{II}_r(p) + \overleftarrow{\mathrm{II}_r}(p)}{2r^2}  - r^m \int_{B_1^+(p)}  (\nabla_{v}^{v} df)_p(v)  \di \mu_p(v) \right| \le Cr^{m+1}.
\]
 Since $(f \circ \upeta_{p,\theta})''(0) = (\nabla_\theta^\theta df)_p(\theta)$, we obtain
\begin{align*}
    \mathrm{II}_r(p) &  = \int_{\cS^+_1(p)} \int_0^r (\nabla_{\rho\theta}^\theta df)_p(\rho \theta)  \di \tau_{p,\theta}(\rho) \di \alpha(\theta) \\
    & = \int_{\cS^+_1(p)} \int_0^r (\nabla_{T_p(\rho,\theta)}^\theta df)_p(T_p(\rho,\theta)) \di \tau_{p,\theta}(\rho) \di \alpha(\theta)\\
     & = \int_{(0,r]\times \cS^+_1(p)} (\nabla_{T_p(\rho,\theta)}^\theta df)_q(T_p(\rho,\theta)) \di \sigma_{p}(\rho,\theta)\\
    & = \int_{\cB_r^+(p)} (\nabla_{v}^{v} df)_p(v) \di \nu_p(v) = \int_{\cB_r^+(p)} (\nabla_{v}^{v} df)_p(v)\,  h_p(v)\di (v).
\end{align*}
Apply Proposition \ref{prop:1} like in Step 2. Since $(\nabla_{v}^{v} df)_p(v)$ is positively $2$-homogeneous, this gives
\begin{align*}
\mathrm{II}_r(p) & =  r^{m+2}\int_{\cB_1^+(p)} (\nabla_{v}^{v} df)_p(v) \di v -  r^{m+3}\int_{\cB_1^+(p)} (\nabla_{v}^{v} df)_p(v)\, S(p,v)\di v\\
& \qquad \qquad \qquad \qquad \qquad \qquad \quad + \int_{\cB_r^+(p)} (\nabla_{v}^{v} df)_p(v)\, \mathrm{Rem}(p,v)\di v.
\end{align*}
Similarly,
\begin{align*}
\overleftarrow{\mathrm{II}_r}(p) & =  r^{m+2}\int_{\overleftarrow{\cB}_1^+(p)} (\overleftarrow{\nabla}_{v}^{v} df)_p(v) \di v -  r^{m+3}\int_{\overleftarrow{\cB}_1^+(p)} (\overleftarrow{\nabla}_{v}^{v} df)_p(v)\, \overleftarrow{S}(p,v)\di v\\
& \qquad \qquad \qquad \qquad \qquad \qquad \quad + \int_{\overleftarrow{\cB}_r^+(p)} (\overleftarrow{\nabla}_{v}^{v} df)_p(v)\, \overleftarrow{\mathrm{Rem}}(p,v)\di v.
\end{align*}
The identity $\overleftarrow{\cB}_1^+(p)=\cB_1^-(p)$, the change of variables $v = -w$, and the equality between the covariant derivatives $\overleftarrow{\nabla}^{-w}$ and $\nabla^w$ yields
\begin{align*}
\int_{\overleftarrow{\cB}_1^+(p)} (\overleftarrow{\nabla}_{v}^{v} df)_p(v) \di v & = \int_{\cB_1^-(p)} (\overleftarrow{\nabla}_{v}^{v} df)_p(v) \di v\\
& = \int_{\cB_1^+(p)} (\overleftarrow{\nabla}_{w}^{-w} df)_p(w) \di w = \int_{\cB_1^+(p)} (\nabla_{w}^{w} df)_p(w) \di w.
\end{align*}
Moreover, the continuous dependence with respect to $p$ of the integrals 
\[
\int_{\cB_1^+(p)} (\nabla_{v}^{v} df)_p(v)\, S(p,v)\di v, \qquad \int_{\overleftarrow{\cB}_1^+(p)} (\overleftarrow{\nabla}_{v}^{v} df)_p(v)\, \overleftarrow{S}(p,v)\di v,
\]
implies the existence of $C>0$ locally independent on $p$ such that
\[
\left| \int_{\cB_1^+(p)} (\nabla_{v}^{v} df)_p(v)\, S(p,v)\di v + \int_{\overleftarrow{\cB}_1^+(p)} (\overleftarrow{\nabla}_{v}^{v} df)_p(v)\, \overleftarrow{S}(p,v)\di v \right| \le C,
\]
\[
\left| \int_{\cB_r^+(p)} (\nabla_{v}^{v} df)_p(v)\, \mathrm{Rem}(p,v)\di v + \int_{\overleftarrow{\cB}_r^+(p)} (\overleftarrow{\nabla}_{v}^{v} df)_p(v)\, \overleftarrow{\mathrm{Rem}}(p,v)\di v \right| \le Cr^{m+3}.
\]
This implies the desired claim.

\subsubsection*{Step 5.} We prove that there exists $C>0$ locally independent of $p$ such that for any $r>0$,
\[
\left| \frac{\mathrm{III}_r(p)+\overleftarrow{\mathrm{III}_r}(p)}{2r^2}\right| \le Cr^{m+1}.
\]
We know from Proposition \ref{prop:2} that there exists $C'>0$ depending on $f$ but locally independent of $p$ such that
\begin{align*}
|\mathrm{III}_r(p)|  &  \le \int_{\cS^+_1(p)} \int_0^r  |\mathrm{Rem}_f(p, \theta)| \, \rho^3 \di \tau_{p,\theta}(\rho) \di \alpha(\theta)\\
& \le C'r^3 \int_{\cS^+_1(p)} \int_0^r  \di \tau_{p,\theta}(\rho) \di \alpha(\theta)\\
& = C'r^3 \mu(B_r^+(p)).
\end{align*}
Since $\mu_p(B_1^+(p))$ continuous depends on $p$, we can use Step 1 to guarantee the existence of $C''>0$ locally independent of $p$ such that $$\mu(B_r^+(p)) \le C''r^m.$$
Then
\[
|\mathrm{III}_r(p)| \le C'C'' r^{m+3}.
\]
The exact same argument yields
\[
    |\overleftarrow{\mathrm{III}_r}(p)| \le  \bar{C}r^{m+3}
\]
for another constant $\bar{C}$ locally independent of $p$. The claim follows from combining the two previous bounds. 

\subsubsection*{Step 6.} We conclude. For clarity, we use the Landau notation $O(\rho(r))$ to denote a quantity depending on $r$ whose absolute value is controlled from above by $\rho(r)$ locally uniformly with respect to $p$. First, notice that Step 1 implies
\begin{align*}
    \frac{1}{\mu(B_r^\pm(p))} & = \frac{1}{r^m\mu_p(\cB_1^+(p)) +O(r^{m+1})} = \frac{1}{r^m\mu_p(\cB_1^+(p))}\left( 1+ O(r)\right).
\end{align*}
Then
\begin{align*}
    \mathfrak{L}_rf(p) & = \frac{1}{2} \sum_\pm\mathfrak{L}_r^\pm f(p)\\
    & = \frac{1}{2r^2} \sum_\pm\frac{1}{\mu(B_r^\pm(p))} \int_{B_r^\pm(p)} f(q)-f(p) \di \mu(q)\\
    & = \frac{1}{r^m\mu_p(\cB_1^+(p))}\left( 1+ O(r)\right) \sum_\pm\frac{1}{2r^2}\int_{B_r^\pm(p)} f(q)-f(p) \di \mu(q)\\
    &  = \frac{1}{r^m\mu_p(\cB_1^+(p))}\left( 1+ O(r)\right) \left( \frac{\mathrm{I}_r(p)+\overleftarrow{\mathrm{I}_r}(p)}{2r^2} + \frac{\mathrm{II}_r(p)+\overleftarrow{\mathrm{II}_r}(p)}{2r^2} + \frac{\mathrm{III}_r(p)+\overleftarrow{\mathrm{III}_r}(p)}{2r^2}\right)\\
    & = \frac{1}{\mu_p(\cB_1^+(p))}\left( 1+ O(r)\right) \left( - \int_{\cB_1^+(p)} d_p f(v)\,  S(p,v) \di \mu_p(v) \right.\\
    & \qquad \qquad \qquad \qquad\qquad   \qquad \qquad  \left. +   \int_{B_1^+(p)}  (\nabla_{v}^{v} df)_p(v)  \di \mu_p(v) +O(r)\right)\\
    & =  - \fint_{\cB_1^+(p)} d_p f(v)\,  S(p,v) \di \mu_p(v) + \fint_{B_1^+(p)}  (\nabla_{v}^{v} df)_p(v)  \di \mu_p(v) +O(r)
\end{align*}
as desired.

\subsection{Proof the formula for $\tilde{\mathfrak{L}}$}

For any $p,q \in M$, set

\begin{align*}
k_r(p,q) & \df \frac{1}{2r^2} \left( \frac{1_{B_r^+(p)}(q)}{\mu(B_r^+(p))} + \frac{1_{B_r^-(p)}(q)}{\mu(B_r^-(p))} \right) = \frac{1}{2r^2}\sum_\pm\frac{1_{B_r^\pm(p)}(q)}{\mu(B_r^\pm(p))} ,\\
\tilde{k}_r(p,q) & \df \frac{1}{4r^2}\left( \frac{1_{B_r^+(p)}(q)}{\mu(B_r^+(p))} + \frac{1_{B_r^-(p)}(q)}{\mu(B_r^-(p))} + \frac{1_{B_r^+(p)}(q)}{\mu(B_r^+(q))}  + \frac{1_{B_r^-(p)}(q)}{\mu(B_r^-(q))}\right).\\
\check{k}_r(p,q) & \df \frac{1}{2r^2} \left( \frac{1_{B_r^+(p)}(q)}{\mu(B_r^+(q))} + \frac{1_{B_r^-(p)}(q)}{\mu(B_r^-(q))} \right)=  \frac{1}{2r^2}\sum_\pm\frac{1_{B_r^\pm(p)}(q)}{\mu(B_r^\pm(p))} \\
\tilde{k}_r(p,q) & \df \frac{1}{2}\left( k_r(p,q) + \check{k}_r(p,q) \right).
\end{align*}

\begin{lemma}
\label{lem:inverseVolumeExpansion}
    For any $p_0 \in M$ and $r>0$, there exist $r_0>0$ a neighborhood $V \subset M$ of $p_0$, a constant $C>0$ a function $\mathrm{Rem}:V^2 \times [0,r_0]\rightarrow \mathbb{R}$, such that for all $p \in V$, $0<r<r_0$ and $y \in B_r^+(p)$ we have
    \begin{align}
        \frac
        {
            \mu\left(B_r^+(p)\right)
        }
        {
            \mu\left(
                B_r^+(y)
            \right)
        }
    =
        1
    -
        \frac{d_p\Theta(\exp_p^{-1}y)}
        {\Theta(p)}
    +
        \mathrm{Rem}(p,y,r)
    \end{align}
    and
    \begin{align}
        |\mathrm{Rem}(p,y,r)|
    \leq
        Cr^2
    \end{align}
\end{lemma}
\begin{proof}
    First we observe given $p_0 \in M$, using Propositions \ref{prop:1} and \ref{prop:2}, there exist $r_0>0$, a neighborhood $p_0 \in V$, a constant $C>0$ and functions $\mathrm{Rem}_{i}:V^2 \times [0,r_0]\rightarrow \mathbb{R}$ for $i \in \{1,2\}$ such that for all $p \in V$ and $y \in B_r^+(p)$
    \begin{align}
        \mu(B_r^+(y))
    =
        \int_{\cB_r^+(y)}
        h_y(v)
        \di \mathcal{L}^m(v)
    &=
        \int_{\cB_r^+(y)}
        h_y(0)
        \left(
            1
            -
            S(y,v)
        \right)
        \di \mathcal{L}^m(v)
        +
        \mathrm{Rem}_{1}(p,y,r)\\
    &=
        r^m\Theta(y)
        -
        r^{m+1}
        \int_{\mathcal{B}_1^+(y)}
        S(y,v)
        \di\mu_y(v)
        +
        \mathrm{Rem}_{1}(p,y,r),\\
        \frac{1}{\Theta(y)}
        \int_{\mathcal{B}_r^+(y)}
        S(y,v)
        \di\mu_y(v)
    &=
        \frac{r^{m+1}}
        {\Theta(p)}
        \int_{\mathcal{B}_1^+(p)}
        S(p,v)
        \di\mu_p(v)
    +
        \mathrm{Rem}_{2}(p,y,r),\\
        \Theta(y)
    &=
        \Theta(p)
    +
        d_p\Theta
        \left(
            \exp_p^{-1}
            y
        \right)
    +
        \mathrm{Rem}_{3}(p,y,r)
    \end{align}
    \begin{align}
       &  \max_{i \in \{1,2\}}
        \sup_{(p,y \in V^2)}
        |\mathrm{Rem}_{i}(p,y,r)|
        \leq
        Cr^{m+2}
        ,
        \qquad \qquad 
        |\mathrm{Rem}_{3}(p,y,r)|
        \leq
        Cr^2,\\
       &  \qquad \qquad \frac{\left|
            \int_{\cB_r^+(y)}
            S(y,v)
        \di \mu_y(v)
        +
        \mathrm{Rem}_{1}(p,y,r)
        \right|}{r^m\Theta(y)}
        <
        Cr
        <
        \frac{1}{2},
        \\
       & \qquad \qquad \qquad  \frac{
        \left|
            d_p\Theta
        \left(
            \exp_p^{-1}
            y
        \right)
    +
        \mathrm{Rem}_{3}(p,y,r)
        \right|
        }
        {\Theta(p)}
        <
        Cr
        <
        \frac{1}{2}.
    \end{align}
    We will use the expansion $g(x)=\frac{1}{1+x} = 1 - x + O_g(x)$, such that there exists $C_g>0$ for $|x| \leq \frac{1}{2}$, we have $|O_g(x)| \leq C_gx^2$. Thus, we have
    \begin{align}
        \frac
        {\mu(B_r^+(p))}
        {\mu(B_r^+(y))}
    &=
        \frac
        {\mu(B_r^+(p))}
        {\mu(B_r^+(y))}\\
    &=
        \frac
        {\mu(B_r^+(p))}
        {r^m\Theta(y)
        -
        r^{m+1}
        \int_{\mathcal{B}_1^+(y)}
        S(y,v)
        \di\mu_y(v)
        +
        \mathrm{Rem}_{1}(p,y,r)}\\
    &=
        \frac
        {\mu(B_r^+(p))}
        {
            r^m\Theta(y)
        }
        \left(
            1
            +
            \frac{r}{\Theta(y)}\int_{\mathcal{B}_1^+(y)}
            S(y,v)
            \di\mu_y(v)
            -
            \frac{
            \mathrm{Rem}_{1}(p,y,r)}
            {r^m\Theta(y)}
        \right)\\
        &\quad\quad\quad+
        O_g\left(
            -\frac{r}{\Theta(y)}\int_{\mathcal{B}_1^+(y)}
            S(y,v)
            \di\mu_y(v)
            +
            \frac{
            \mathrm{Rem}_{1}(p,y,r)}
            {r^m\Theta(y)}
        \right)\\
    &=
        \frac
        {\mu(B_r^+(p))}
        {
            r^m\Theta(y)
        }
        \left(
            1
        +
            \frac{r}{\Theta(y)}\int_{\mathcal{B}_1^+(y)}
            S(y,v)
            \di\mu_y(v)
        \right)
    +
        \overline{\mathrm{Rem}}_1
        (p,y,r),
    \end{align}
    where
    \begin{align}
        \overline{\mathrm{Rem}}_1
        (p,y,r)
    & =
        -
        \frac
        {\mu(B^+_r(p))}
        {r^m \Theta(y)}
        \mathrm{Rem}_1(p,y,r)\\
        & 
        \phantom{=}+
        O_g\left(
            -\frac{r}{\Theta(y)}\int_{\mathcal{B}_1^+(y)}
            S(y,v)
            \di\mu_y(v)
            +
            \frac{
            \mathrm{Rem}_{1}(p,y,r)}
            {r^m\Theta(y)}
        \right),
    \end{align}
    and there exists $C_1>0$ such that
    \begin{align}
        \left|
        \overline{\mathrm{Rem}}_1
        (p,y,r)
        \right|
    \leq
        C_1 r^2
    \end{align}
    We also have
    \begin{align}
        \frac
        {\mu(B_r^+(p))}
        {\mu(B_r^+(y))}
    &=
    \frac{
        \left(
            r^m\Theta(p)
            -
            r^{m+1}
            \int_{\cB_1^+(p)}
            S(p,v)
            \di\mu_p(v)
            +
            \mathrm{Rem}_{1}(p,p,r)
        \right)
    }
    {r^m\Theta(y)}
    \\
    & \qquad \qquad \times \left(
        1
        +
            \frac{r}{\Theta(y)}\int_{\mathcal{B}_1^+(y)}
            S(y,v)
            \di\mu_y(v)
    \right)+
\overline{\mathrm{Rem}}_1
        (p,y,r)\\
    &=
        \frac{1}{\Theta(y)}
        \left(
            \Theta(p)
            -
            r
            \int_{\cB_1^+(p)}
            S(p,v)
            \di\mu_p(v)
        \right)\\
       & \phantom{=} \qquad \qquad  \times 
        \left(
        1
        +
            \frac{r}{\Theta(y)}\int_{\mathcal{B}_1^+(y)}
            S(y,v)
            \di\mu_y(v)
        \right)
        +
        \overline{\mathrm{Rem}}_2(p,y,r),
    \end{align}
    where
    \begin{align}
        \overline{\mathrm{Rem}}_2(p,p,r)
    =
        \frac{\mathrm{Rem}_{1}(p,y,r)}{r^m\Theta(y)}
        \left(
            1+r\int_{\cB^+_1(y)}
            S(y,v)\di\mu_y(v)
        \right)
        +
        \overline{\mathrm{Rem}}_1
        (p,y,r),
    \end{align}
    and there exists $C_2>0$ such that
    \begin{align}
        \left|
            \overline{\mathrm{Rem}}_2(p,y,r)
        \right|
        \leq
        C_2r^2.
    \end{align}
    Furthermore,
    \begin{align}
        \frac
        {\mu(B_r^+(p))}
        {\mu(B_r^+(y))}
    &=
    \frac{\Theta(p)}{\Theta(y)}
    \left(
        1
    -
        \frac{r}{\Theta(p)}
        \int_{\cB^+_1(p)}
            S(p,v)\di\mu_p(v)
    \right)\\
    & \qquad \qquad \times 
    \left(
        1
        +
        \frac{r}
        {\Theta(p)}
        \int_{\mathcal{B}_1^+(p)}
        S(p,v)
        \di\mu_p(v)
    +
        \frac{\mathrm{Rem}_{2}(p,y,r)}{r^m}
    \right)
        +
        \overline{\mathrm{Rem}}_{2}(p,y,r)\\
    &=
        \frac{\Theta(p)}
        {\Theta(y)}
        +
        \overline{\mathrm{Rem}}_3(p,y,r),
    \end{align}
    where
    \begin{align}
        \overline{\mathrm{Rem}}_3(p,y,r)
    &=
        -
        \frac{\Theta(p)}{\Theta(y)}
        \left(
            \frac{r}{\Theta(p)}
            \int_{\mathcal{B}_1^+(p)}
        S(p,v)
        \di\mu_p(v)
        \right)^2\\
    &\quad\quad+
        \frac{\Theta(p)}{\Theta(y)}
    \left(
        1
    -
        \frac{r}{\Theta(p)}
        \int_{\cB^+_1(p)}
            S(p,v)\di\mu_p(v)
    \right)
    \frac{\mathrm{Rem}_{2}(p,y,r)}{r^m}
    +
    \frac{\overline{\mathrm{Rem}}_{2}(p,y,r)}{r^m},
    \end{align}
    and there exists $C_3>0$ such that
    \begin{align}\left|
        \overline{\mathrm{Rem}}_3(p,y,r)
    \right|
    \leq
        C_3r^2.
    \end{align}
    Finally, we have
    \begin{align}
        \frac
        {\mu(B_r^+(p))}
        {\mu(B_r^+(y))}
    &=
        \frac
        {\Theta(p)}
        {\Theta(p)\left(1 + \frac{d_p\Theta(\exp_p^{-1}y)}{\Theta(y)}
        +
        \frac{
        \mathrm{Rem}_{3}(p,y,r)
        }{\Theta(y)}
        \right)} 
        +
        \overline{\mathrm{Rem}}_3(p,y,r)\\
    &=
        1
        -
        \frac{d_p\Theta(\exp_p^{-1}y)}{\Theta(y)}
        +
        \frac{
        \mathrm{Rem}_{3}(p,y,r)
        }{\Theta(y)}\\
        & \phantom{=}+O_g\left(\frac{d_p\Theta(\exp_p^{-1}y)}{\Theta(y)}
        +
        \frac{
        \mathrm{Rem}_{3}(p,y,r)
        }{\Theta(y)}\right)
        +
        \overline{\mathrm{Rem}}_3(p,y,r)
        ,
    \end{align}
    and taking
    \begin{align}
        \mathrm{Rem}(p,y,r)
    =
        \frac{
        \mathrm{Rem}_{3}(p,y,r)
        }{\Theta(y)}
        +
        O_g\left(\frac{d_p\Theta(\exp_p^{-1}y)}{\Theta(y)}
        +
        \frac{
        \mathrm{Rem}_{3}(p,y,r)
        }{\Theta(y)}\right)
        +
        \overline{\mathrm{Rem}}_3(p,y,r),
    \end{align}
    and there exists $C_4>0$ such that for all $p \in V$ and $y \in B_r(y)$ we have
    \begin{align}
        \left|
            \mathrm{Rem}(p,y,r)
        \right|
    \leq
        C_4 r^2,
    \end{align}
    finishing the proof.
\end{proof}

We are now in a position to prove the formula. Notice that
\begin{align*}    \tilde{\mathfrak{L}}_r f (p)
& =
    \int_{M}
        \tilde{k}_r(p,y)
        \left(
        f(y)
        -
        f(p)
        \right)
        \di \mu(y)\\
& =
    \frac{1}{2}
    \mathfrak{L}_r f(p)
+ \frac{1}{2}
    \int_{M}
    \check{k}_r(p,q)
    \left(
        f(y)
        -
        f(p)
    \right)
    \di\mu(y).
\end{align*}
By Lemma \ref{lem:inverseVolumeExpansion} we have
\begin{align}
    &\frac{1}{r^2}\int_{B^+_r(p)}
    \frac{1}{\mu(B_r^+(y))}
    \left(
        f(y)
    -
        f(p)
    \right)
    \di\mu(y)\\
=&
    \frac{1}{r^2}
    \int_{B^+_r(p)}
    \frac{1}{\mu(B_r^+(y))}
    \left(
        f(y)
    -
        f(p)
    \right)
    \di\mu(y)\\
=&
    \frac{1}{r^2}
    \int_{B^+_r(p)}
    \frac{1}{\mu(B^+_r(p))}
    \left(
        1 - 
        \frac
        {d_p\Theta(\exp_p^{-1}y)}
        {\Theta(p)}
        +
        \textup{Rem}(p,y,r)
    \right)
    \left(
        f(y)
    -
        f(p)
    \right)
    \di\mu(y)\\
=&
    \mathfrak{L}^+_rf(p)
+
    \frac{1}{r^2}
    \int_{B^+_r(p)}
    \frac{1}{\mu(B^+_r(p))}
    \left(
    -
        \frac
        {d_p\Theta(\exp_p^{-1}y)}
        {\Theta(p)}
        +
        \textup{Rem}(p,y,r)
    \right)
    \left(
        f(y)
    -
        f(p)
    \right)
    \di\mu(y).
\end{align}
We can use Proposition \ref{prop:2} and Lemma \ref{lem:inverseVolumeExpansion} to conclude there exists $C_1>0$ such that
\begin{align}
    \left|
    \frac{1}{r^2}
    \fint_{B_r^+(p)}
        \textup{Rem}(p,y,r)
        \left(
        f(y)
    -
        f(p)
    \right)
    \di\mu(y)
    \right| 
    \leq
    C_1 r \rightarrow 0,
\end{align}
as $r \rightarrow 0$. On the other hand, we have

\begin{align}
    &\frac{1}{r^2}
    \int_{B^+_r(p)}
    \frac{1}{\mu(B^+_r(p))}
        \frac
        {d_p\Theta(\exp_p^{-1}(y))}
        {\Theta(p)}
        \left(
            f(y)
        -
            f(p)
        \right)
        \di\mu(y)\\
=&
    \frac{1}{r^2}
    \int_{\cB^+_r(p)}
    \frac{1}{\mu(B^+_r(p))}
        \frac
        {d_p\Theta(v)}
        {\Theta(p)}
        \left(
            f(\exp_p(v))
        -
            f(p)
        \right)
        h_p(v)
        \di\mu_p(v)
\end{align}
By Propositions \ref{prop:1}, \ref{prop:2} and equation \eqref{eq:differenceOfMeasureBalls} we have
\begin{align}
    &\frac{1}{r^2}
    \int_{\cB^+_r(p)}
    \frac{1}{\mu(B^+_r(p))}
        \frac
        {d_p\Theta(v)}
        {\Theta(p)}
        \left(
            f(\exp_p(v))
        -
            f(p)
        \right)
        h_p(v)
        \di\mu_p(v)\\
=&
    \fint_{\cB^+_r(p)}
        \frac
        {d_p\Theta(v)}
        {\Theta(p)}
        df_p(v)
        \di\mu_p(v)
    +
    O(r).
\end{align}
Thus, we have
\begin{align}
    \frac{1}{r^2}\int_{B^+_r(p)}
    \frac{1}{\mu(B_r^+(y))}
    \left(
        f(y)
    -
        f(p)
    \right)
    \di\mu(y)
=
    \mathfrak{L}_r^+f(p)
    -
    \fint_{\cB^+_r(p)}
        \frac
        {d_p\Theta(v)}
        {\Theta(p)}
        df_p(v)
        \di\mu_p(v)
    +
    O(r).
\end{align}
Similarly,
\begin{align}
    \frac{1}{r^2}\int_{B^-_r(p)}
    \frac{1}{\mu(B_r^-(y))}
    \left(
        f(y)
    -
        f(p)
    \right)
    \di\mu(y)
=
    \mathfrak{L}_r^-f(p)
    -
    \fint_{\cB^-_r(p)}
        \frac
        {d_p\Theta(v)}
        {\Theta(p)}
        df_p(v)
        \di\mu_p(v)
    +
    O(r).
\end{align}
Thus, we conclude
\begin{align}
    \tilde{\mathfrak{L}}_rf(p)
=
    \frac{1}{2}\mathfrak{L}_rf(p)
    +
    \frac{1}{4}
    \left(
        \mathfrak{L}^+_rf(p)
        +
        \mathfrak{L}^-_rf(p)
        -
        2
        \fint_{\cB^+_r(p)}
        \frac
        {d_p\Theta(v)}
        {\Theta(p)}
        df_p(v)
        \di\mu_p(v)
    \right)
    +
    O(r),
\end{align}
Thus, we have
\begin{align}
    \lim_{r\rightarrow 0}
    \tilde{\mathfrak{L}}_rf(p)
    =
    \mathfrak{L}f(p)
    -
    \frac{1}{2}
    \fint_{\cB^+_r(p)}
        \frac
        {d_p\Theta(v)}
        {\Theta(p)}
        df_p(v)
        \di\mu_p(v)
\end{align}

\subsection{Expressions in coordinates}

In this section, we provide an explicit expression of the formulas from Theorem \ref{th:main1} in local coordinates. Let $(x^{i},v^{i})$ be the coordinates on $TU$ induced by a local chart $(U,\varphi)$. For the sake of brevity, we write $\sigma$ instead of $\sigma_\varphi\circ \varphi$. Note that for any $p \in U$,
      \[
     \Theta(p) = \sigma(p)\, \mathcal{L}^m\big(\mathfrak{B}^{\varphi\pm}_1(p)\big).
     \]
Set
\[
\ell(p)\df \mathcal{L}^m\big(\mathfrak{B}^{\varphi\pm}_1(p)\big) \]
and \[
M_{ij}^\varphi(p) \df \int_{\fB_1^{\varphi+}(p)} v^{i} v^{j} \di v,\qquad \overline{M}_{ij}^\varphi(p) \df \fint_{\fB_1^{\varphi+}(p)} v^{i} v^{j} \di v,\] for any $i,j \in \{1,\ldots,m\}$.

\begin{prop}
       Let $(M,F,\mu)$ be a measured Finsler manifold. For any $f \in \cC^\infty(U)$,
$$\mathfrak{L}f=\frac{1}{2\sigma^2\ell }\frac{\partial}{\partial x^j}\Bigg(\sigma^2\ell \overline{M}_{ij}^\varphi\frac{\partial f}{\partial x^i}\Bigg),$$
$$
\tilde{\mathfrak{L}}f =\frac{1}{2\sigma}\frac{\partial}{\partial x^j}\Bigg(\sigma\overline{M}_{ij}^\varphi\frac{\partial f}{\partial x^i}\Bigg).
$$
\end{prop}

\begin{proof}
Unless stated otherwise, all integrals in this proof are over $\mathcal{B}_1^{F+}(p)$. We also drop $(p)$ and $(p,v)$ for better readability. For any $(p,v) \in TU$,
    \[
    S(p,v)  = \frac{1}{2}\frac{\partial G^i}{\partial v^i}(p,v) - v^{i} \frac{\partial \ln \sigma_\varphi}{\partial x^{i}}(p)
    \]
see e.g., \cite[(4.2.5)]{ShenShen}. Using this and the formula for the covariant derivative in local coordinates \eqref{eq:cov_der}, we may rewrite the first formula in Theorem \ref{th:main1} as
\begin{align}\label{eq:L}
        \mathfrak{L} f 
        &=\fint\Bigg(\frac{1}{2}\Big(\frac{\partial^2f}{\partial x^i\partial x^j}v^iv^j-\frac{\partial f}{\partial x^i}G^i\Big)-\frac{\partial f}{\partial x^i}v^i\Big(\frac{1}{2}\frac{\partial G^j}{\partial v^j}-\frac{\partial\ln(\sigma)}{\partial x^j}v^j\Big)\Bigg)\di v \nonumber \\
        & = \frac{1}{2}\fint \frac{\partial^2f}{\partial x^i\partial x^j}v^iv^j \di v - \frac{1}{2} \fint \frac{\partial f}{\partial x^i}\Big( G^i-v^i\frac{\partial G^j}{\partial v^j}\Big) \di v + \fint \frac{\partial\ln(\sigma)}{\partial x^j}v^j\di v \nonumber \\
                & = \frac{1}{2}\frac{\partial^2f}{\partial x^i\partial x^j}\fint v^iv^j \di v - \frac{1}{2}\frac{\partial f}{\partial x^i} \fint \Big( G^i-v^i\frac{\partial G^j}{\partial v^j}\Big) \di v + \frac{\partial f}{\partial x^i} \frac{\partial\ln(\sigma)}{\partial x^j} \fint v^{i}v^j\di v.
    \end{align}
    
    By the product rule and the divergence theorem,
    \begin{align}\label{eq:A}
      \int \Big( G^i-v^i\frac{\partial G^j}{\partial v^j}\Big) \di v & = \int \frac{\partial}{\partial v^j}(v^iG^j)\di v=\int_{\cS}v^iG^j\nu^j\di A,
    \end{align}
    where $\nu^j$ is the $j$-th coordinate of the outer normal vector field on  $\partial \mathcal{B}_1^{F+}(p) = \cS_1^{F^+}(p)$ which we denote by $\cS$, for simplicity. The symbol $\di A$ denotes the surface measure of $\cS$. Let us prove that 
     \begin{align}\label{eq:B}
    \int_{\cS}&v^iG^j\nu^j\di A
         =\int_{\cS}v^iv^j\frac{\partial F}{\partial x^j}\frac{1}{\|\nabla_v F\|}\di A
     \end{align}
where $\|\nabla_v F\|$ is a shorthand for $F(p,\nabla_v F(p,v))$. For any $\xi \in \mathbb{R}^m \backslash \{0\}$, set $\tilde{\mathfrak{F}}_p(\xi) = F(p,\Phi_p(\xi))$. Since $\cS=\{\tilde{\mathfrak{F}}_p=1\}$, we get $$\nu^j=\frac{\frac{\partial F}{\partial v^j}}{\|\nabla_v F\|}$$ so that
    \begin{align*}
    \int_{\cS}&v^iG^j\nu^j\di A=\int_{\cS}v^iG^j\frac{\frac{\partial F}{\partial v^j}}{\|\nabla_v F\|}\di A.
    \end{align*}
    In order to rewrite $G^j\frac{\partial F}{\partial v^j}$, note that
\[
2F\frac{\partial F}{\partial v^j} = \frac{\partial F^2}{\partial v^j} = \frac{\partial^2 F^2}{\partial v^j\partial v^k}v^k=2 g_{jk}v^k.
\] 
     Multiply both extremal sides by $G^j/2$ and sum over $j$ to get
\[
F G^j\frac{\partial F}{\partial v^j}= G^j g_{jk}v^k
\]
      The geodesic equation $\ddot{\eta}^i+G^i(\dot{\eta})=0$ implies that \begin{align*}
    G^j&=\frac{1}{2}g^{jl}\Bigg(\frac{\partial^2F^2}{\partial x^n\partial v^l}v^n-\frac{\partial F^2}{\partial x^l}\Bigg).
    \end{align*}
     Thus 
     \begin{align*}
         FG^j\frac{\partial F}{\partial v^j}=G^jg_{jk}v^k =\frac{1}{2}\underbrace{g_{jk}g^{jl}}_{=\delta_{kl}}v^k\Bigg(\frac{\partial^2F^2}{\partial x^n\partial v^l}v^n-\frac{\partial F^2}{\partial x^l}\Bigg)& =\frac{1}{2}v^l\Bigg(\frac{\partial^2F^2}{\partial x^n\partial v^l}v^n-\frac{\partial F^2}{\partial x^l}\Bigg)\\
         &=\frac{1}{2}\Bigg(2v^n\frac{\partial F^2}{\partial x^n}-v^l\frac{\partial F^2}{\partial x^l}\Bigg)\\
         &=\frac{1}{2}v^j\frac{\partial F^2}{\partial x^j} = v^jF\frac{\partial F}{\partial x^j}
     \end{align*}
     where the fourth equality follows from Euler's Homogeneous Function Theorem applied with the $2$-homogeneous function $F^2$. Since $F=1$ on $\cS$, we get
     \[
     G^j\frac{\partial F}{\partial v^j}=v^j\frac{\partial F}{\partial x^j} \, \cdot
     \] 
This yields the desired \eqref{eq:B}.

To go further, let us prove
 \begin{equation}\label{eq:C}
         \int_{\cS}v^iv^j\frac{\partial F}{\partial x^j}\frac{1}{\|\nabla_v F\|}\di A = - \frac{\partial}{\partial x^j}\left( \int v^iv^j\di v \right).
  \end{equation}
By Reynolds Transport Theorem,
     \begin{align*}
         \frac{\partial}{\partial x^j}\left( \int v^iv^j\di v \right) &=\int_{\cS}v^iv^j(s_j(x,v)\cdot\nu)\di A,
     \end{align*}
     where $\nu$ denotes a unit outer normal vector to $\cS$ and $s_j(p,v)$ is the velocity  of the boundary point $(p,v)$ as $x^j(p)$ changes. We know that
     \[
     \nu=\frac{\nabla_v F}{\|\nabla_v F \|}.
     \]
     We now calculate $s_j\cdot\nu$. Consider $v:M \to TM$ such that $F(p,v(p))=1$ for any $p$. Then 
     \begin{align*}
        0 =  \left. \frac{\partial}{\partial x^j}\right|_p\left(F(p,v(p))\right)&=\frac{\partial F}{\partial x^j}(p,v(p))+\nabla_vF(p,v(p))\cdot\underbrace{\frac{\partial v}{\partial x^j}(p)}_{= s_j(p,v(p))}
     \end{align*}
     hence
     \[
     \nabla_vF(p,v(p))\cdot s_j(p,v(p))=-\frac{\partial F}{\partial x^j}(p,v(p)).
     \]
     This yields the desired \eqref{eq:C}.

     Combining \eqref{eq:A}, \eqref{eq:B} and \eqref{eq:C}, we obtain
     \[
     \int \Big( G^i-v^i\frac{\partial G^j}{\partial v^j}\Big) \di v = - \frac{\partial}{\partial x^j}\left( \int v^iv^j\di v \right).
     \]
     Plugging this into \eqref{eq:L}, we obtain
     \begin{align*}
         \mathfrak{L}f & = \frac{1}{2}\left[ \left( \frac{\partial^2f}{\partial x^i\partial x^j} + \frac{\partial f}{\partial x^i} \frac{\partial\ln(\sigma^2)}{\partial x^j}\right) \fint v^iv^j \di v   + \frac{1}{\ell}\frac{\partial f}{\partial x^i} \frac{\partial}{\partial x^j}\left( \int v^iv^j\di v \right) \right]
     \end{align*}
which is a developed form of the desired result.\\

Let us now prove the formula for $\tilde{\mathfrak{L}}$. From Theorem \ref{th:main1}, we know that
\[
\tilde{\mathfrak{L}} f(p) = \mathfrak{L}f(p) -
    \frac{1}{2}
    \frac{1}{\Theta(p)}
    \fint_{\mathcal{B}_1^{F+}(p)}
    {d_p\Theta (v)}
    d_pf (v)
    \di \mu_p(v).
\]
In local coordinates, we have
     \begin{align*}
     \frac{1}{2\Theta(p)}\fint_{\cB_1^{F+}(p)}d_p\Theta(v)d_pf(v)\di\mu_p(v)& =\frac{1}{2\Theta(p)\ell(p)}\Bigg[\frac{\partial\Theta}{\partial x^j}\frac{\partial f}{\partial x^i}M_{ij}^\varphi\Bigg](p)\\
     & =\frac{\sigma(p)}{2\Theta^2(p)}\Bigg[\frac{\partial\Theta}{\partial x^j}\frac{\partial f}{\partial x^i}M_{ij}^\varphi\Bigg](p)
     \end{align*}
     Let us drop $(p)$ for brevity. We obtain
     \begin{align*}
         \tilde{\mathfrak{L}}f & = \frac{1}{2\sigma^2\ell }\frac{\partial}{\partial x^j}\Bigg(\sigma^2\ell \, \overline{M}_{ij}^\varphi\frac{\partial f}{\partial x^i}\Bigg) - \frac{\sigma}{2\Theta^2}\frac{\partial\Theta}{\partial x^j}\frac{\partial f}{\partial x^i}M_{ij}^\varphi \\
          & = \frac{1}{2\sigma}\left( \frac{1}{\Theta }\frac{\partial}{\partial x^j}\Bigg(\sigma^2\ell \,  \overline{M}_{ij}^\varphi\frac{\partial f}{\partial x^i}\Bigg) - \frac{\sigma^2}{\Theta^2}\frac{\partial\Theta}{\partial x^j}\frac{\partial f}{\partial x^i}M_{ij}^\varphi \right) \\
        &=\frac{1}{2\sigma}\frac{\partial}{\partial x^j}\Bigg(\frac{\sigma^2}{\Theta}\ell \, \overline{M}_{ij}^\varphi\frac{\partial f}{\partial x^i}\Bigg) = \frac{1}{2\sigma}\frac{\partial}{\partial x^j}\Bigg(\sigma \, \overline{M}_{ij}^\varphi\frac{\partial f}{\partial x^i}\Bigg)
     \end{align*}
     as desired.
\end{proof}

Let us now compare the AMV and SAMV Laplacians associated with different measures on a same Finsler manifold.

\begin{prop}
    Suppose $\mu_1, \mu_2$ are smooth measures on a Finsler manifold $(M,F)$. Then the following holds (all integrals are over the set $\mathfrak{B}^{\varphi+}_1(p)$):
    \begin{equation}\label{no-tilda}
        \mathfrak{L}_{\mu_2}f(p)=\mathfrak{L}_{\mu_1}f(p)+\frac{1}{\Theta_{\mu_2}(p)}\int(S_{\mu_1}(p,v)-S_{\mu_2}(x,v))d_pf(v)\di\mu_{2,p}(v),
    \end{equation}    
    \begin{equation}\label{tilda}    \tilde{\mathfrak{L}}_{\mu_2}f(p)=\tilde{\mathfrak{L}}_{\mu_1}f(p)+\frac{1}{2\Theta_{\mu_2}(p)}\int(S_{\mu_1}(p,v)-S_{\mu_2}(p,v))d_pf(v)\di\mu_{2,p}(v)
    \end{equation}
\end{prop}

\begin{proof}
Recall that $\ell(p)= \mathcal{L}^m\big(\mathfrak{B}^{\varphi\pm}_1(p)\big)$ so that the $\mu_{k,x}$-volume of $B_x$ is
\[
\Theta_{\mu_k}(x) := \mu_{k,p}\big(\mathfrak{B}^{\varphi\pm}_1(p)\big) = \sigma_k(p)\ell(p).
\]
Recall that $M^{ij}(p)$, i.e. the second-moment matrix, is given by
\[
M_{ij}^{\varphi}(p) := \int v^i v^j \, dv,
\]
so that  $\frac{1}{\ell(p)} M_{ij}^{\varphi}(p) = \overline{M}_{ij}^\varphi(p) = \frac{1}{\Theta(p)} \int v^i v^j \, d\mu_{k,x}(v)$ for both $k \in \{1,2\}$.

From now on let us skip (p) for brevity.\\
Recall that for $k \in \{1,2\}$, the operator $\tilde{\mathfrak{L}}_{\mu_k}$ is defined by
\[
\tilde{\mathfrak{L}}_{\mu_k}f = \frac{1}{2\sigma}\frac{\partial}{\partial x^j}\Bigg(\sigma \, \overline{M}_{ij}^\varphi\frac{\partial f}{\partial x^i}\Bigg).
\]
Substituting $\frac{1}{\ell(p)} M_{ij}^{\varphi}(p) = \overline{M}_{ij}^\varphi(p)$  gives
\[
\tilde{\mathfrak{L}}_{\mu_k}f = \frac{1}{2\sigma_k}  \frac{\partial}{\partial x^j} \left( \sigma_k \frac{M_{ij}^{\varphi}}{\ell} \frac{\partial f}{\partial x^i} \right).
\]
Applying the product rule inside the sum yields
\begin{equation}\label{eq:expanded-tilde}
\tilde{\mathfrak{L}}_{\mu_k}f = \frac{1}{2}\frac{\partial}{\partial x^j} \left( \frac{M_{ij}^{\varphi}}{\ell} \frac{\partial f}{\partial x^i}\right) + \frac{1}{2}  \frac{M_{ij}^{\varphi}}{\ell} \frac{\partial \ln \sigma_k}{\partial x^j} \frac{\partial f}{\partial x^i}.
\end{equation}

Subtracting \eqref{eq:expanded-tilde} for $k=1$ from $k=2$, the first sum cancels, leaving
\begin{align}
\tilde{\mathfrak{L}}_{\mu_2}f - \tilde{\mathfrak{L}}_{\mu_1}f &= \frac{1}{2} \frac{M_{ij}^{\varphi}}{\ell} \left( \frac{\partial \ln \sigma_2}{\partial x^j} - \frac{\partial \ln \sigma_1}{\partial x^j} \right) \frac{\partial f}{\partial x^i}\nonumber \\
&= \frac{1}{2} \frac{M_{ij}^{\varphi}}{\ell} \frac{\partial}{\partial x^j} \left( \ln \frac{\sigma_2}{\sigma_1} \right) \frac{\partial f}{\partial x^i}. \label{eq:diff-densities}
\end{align}

For each measure $\mu_k$, its distortion $\tau_{\mu_k} : TM \setminus \{0\} \to \mathbb{R}$ is defined in local coordinates by
\[
\tau_{\mu_k}(p,v) := \ln \frac{\sqrt{\det \left( g_{ij}(p,v) \right)}}{\sigma_k(p)}.
\]
Taking the difference of distortions gives:
\[
\tau_{\mu_1}(p,v) - \tau_{\mu_2}(p,v) = \ln \frac{\sigma_2(p)}{\sigma_1(p)}.
\]
Let $\gamma(t)$ be the unit-speed geodesic with $\gamma(0)=x$ and $\dot{\gamma}(0)=v$, satisfying the geodesic equation $\ddot{\gamma}^j(t) + G^j(\gamma(t), \dot{\gamma}(t)) = 0$. By definition, the $S$-curvature $S_{\mu_k}(p,v)$ is the directional derivative of $\tau_{\mu_k}$ along the geodesic curve $(\gamma(t), \dot{\gamma}(t))$. Since $\ln \frac{\sigma_2(p)}{\sigma_1(p)}$ depends only on the base point $p$ and not on $v$, its vertical derivatives vanish identically, giving
\begin{equation}\label{eq:scurv-diff}
S_{\mu_1}(p,v) - S_{\mu_2}(p,v) = \left.\frac{d}{dt}\right|_{t=0} \bigl(\tau_{\mu_1} - \tau_{\mu_2}\bigr)\bigl(\gamma(t), \dot{\gamma}(t)\bigr) =  \frac{\partial}{\partial x^j} \left( \ln \frac{\sigma_2(p)}{\sigma_1(p)} \right) v^j.
\end{equation}

Multiplying \eqref{eq:scurv-diff} by $d_pf(v)$ and taking the mean integral over $\mathfrak{B}^{\varphi+}_1(p)$ with respect to $\mu_{2,p}$ (noting that $\frac{d\mu_{2,p}(v)}{\Theta(p)} = \frac{dv}{\ell(p)}$), we obtain
\begin{align*}
\frac{1}{\Theta} \int \Bigl(S_{\mu_1}(p,v) &- S_{\mu_2}(p,v)\Bigr) \, d_pf(v) \, d\mu_{2,p}(v) \\
&= \left( \frac{1}{\ell} \int v^i v^j \, dv \right) \frac{\partial}{\partial x^j} \left( \ln \frac{\sigma_2}{\sigma_1} \right) \frac{\partial f}{\partial x^i} \\
&= \frac{M_{ij}^{\varphi}}{\ell} \frac{\partial}{\partial x^j} \left( \ln \frac{\sigma_2}{\sigma_1} \right) \frac{\partial f}{\partial x^i}.
\end{align*}
Substituting this identity back into \eqref{eq:diff-densities} establishes \eqref{tilda}. Finally, since $\mathfrak{L}_{\mu_k}f$ carries $\sigma_k^2$ rather than $\sigma_k$ inside the divergence, repeating the same reasoning with $\sigma_k^2$ doubles the coefficient of the remaining term from $\frac{1}{2}$ to $1$, yielding \eqref{no-tilda}.
\end{proof}

In particular we have
\begin{equation*}
    \tilde{\mathfrak{L}}_{HT}=\frac{1}{2}(\mathfrak{L}_{HT}+\mathfrak{L}_{BH})
\end{equation*}
and for any measure $\mu$
\begin{equation}
    \tilde{\mathfrak{L}}_{\mu}=\frac{1}{2}(\mathfrak{L}_{\mu}+\mathfrak{L}_{BH})=\frac{1}{2}(\mathfrak{L}_{\mu}+\tilde{\mathfrak{L}}_{BH})
\end{equation}

\section{Examples}\label{sec:exs}

In this section, we compute the AMV/SAMV operators on various classes of measured Finsler manifolds. 

\subsection{Minkowski spaces}

Let $E$ be a real vector space of dimension $m$. Consider a Finsler structure $F$ on $E$ that is independent of the space variable $p$, and a weighted Lebesgue measure $\mu = e^{-V}\mathcal{L}^m$ where $V \in \cC^\infty(M)$. The triple $(E,F,\mu)$ is called a measured Minkowski normed space. A direct computation shows that, for any $(p,v) \in TE = E \times E$,
$$S(p,v) = d_pV(v), \qquad \Theta(p) = e^{-V(p)}\, \omega_{F},$$
where $\omega_F$ stands for the Lebesgue measure of the forward unit ball $\{v \in E : F(v) \le 1\}$. Then
\begin{align*}
        \mathfrak{L} f(p) &  =  \frac{1}{2}
    \fint_{\mathcal{B}_1^{F+}(p)}
        (\nabla_{v}^{v}
        \, df)_p(v)
            \di \mu_p(v)-\fint_{\mathcal{B}_1^{F+}(p)}
            d_pf
            (v)
            \, d_pV(v)
\di\mu_p(v),
\end{align*}

\begin{align*}
\tilde{\mathfrak{L}} f(p) = \frac{1}{2}\left(\fint_{\mathcal{B}_1^{F+}(p)}
        (\nabla_{v}^{v}
        \, df)_p(v)
            -
            d_pf
            (v)
            \, d_pV(v)
\di\mu_p(v) \right).
\end{align*}
Any basis $(e^{i})$ of $E$ induces a global set of coordinates $(x^{i},v^{i})$ on $TE$ characterized by $x^{i}(p)=v^{i}(p)=p_i$ for any $p = p^{i}e^{i} \in E$. For Minkowski spaces, the associated Christoffel symbols $\Gamma^{i}_{jk}$ are all equal to $0$. Therefore, we obtain the following result.

\begin{prop}
Let $(E,F,\mu)$ be a measured Minkowski normed space. For any $f \in \cC^\infty(E)$,
\[
\mathfrak{L}f(p)=\left( \frac{1}{2}\frac{\partial^2f}{\partial x^i\partial x^j}(p)- \frac{\partial f}{\partial x^i}(p)\frac{\partial V}{\partial x^j}(p)\right)\Bigg(\fint_{\cB_1^{F+}(p)}v^iv^j \di v\Bigg) 
\]
\[
\tilde{\mathfrak{L}}f(p)=\frac{1}{2}\left( \frac{\partial^2f}{\partial x^i\partial x^j}(p)- \frac{\partial f}{\partial x^i}(x)\frac{\partial V}{\partial x^j}(x)\right)\Bigg(\fint_{\mathcal{B}_1^{F+}(x)}v^iv^j \di v\Bigg) 
\]
\end{prop}

\subsection{Berwald spaces} We refer to \cite[Chapter 10]{BCS} for details.

\begin{definition}
A Finsler manifold $(M,F)$ is called a Berwald space if, in any local coordinate system $(x^{i},v^{i})$, the Christoffel symbols $\{\Gamma_{jk}^{i}\}$ are independent of $v$.
\end{definition}

Berwald spaces were completely classified by Szàbo \cite{Szabo1} who later provided explicit constructions in \cite{Szabo2}. In dimension $2$, all Berwald spaces are either Riemannian or locally Minkowskian. In general, the independence of the Christoffel symbols with respect to the second variable has several consequences. First, the covariant derivative $\nabla_{X}^V$ is
independent of the reference vector $V$. Secondly, the exponential map at any $p \in M$ is $\cC^2$ in $\cD_p$; actually, a Finsler manifold is Berwald if and only if $\exp_p$ is $\cC^2$ at any $p \in M$ \cite[Prop.~6.11]{Ohta}. Thirdly, all the tangent spaces are linearly isometric to a common Minkowski space.

We compute the AMV Laplacian only for Berwald spaces endowed with their Busemann--Hausdorff measure. The $S$-curvature in this case is constantly equal to $0$, see e.g., \cite[Proposition 4.3]{ShenShen}.

\begin{prop}
Let $(M,F)$ be a Berwald space
endowed with its Busemann--Hausforff measure. For any $f \in \cC^\infty(M)$, in any local coordinate system $(x^{i},v^{i})$,
\[
\mathfrak{L}f(x)=\frac{1}{2}\Bigg(\fint_{\cB_1^{F+}(x)}v^iv^j \di v\Bigg)\Bigg(\sum_{i,j=1}^m\frac{\partial^2f}{\partial x^i\partial x^j}(x)-\sum_{i,j,k=1}^m\Gamma^k_{ij}(x)\frac{\partial f}{\partial x^k}(x)\Bigg).
\]
\end{prop}

\subsection{Randers spaces}

\begin{definition}
    A Finsler manifold $(M,F)$ is called a Randers space if there exist a Riemannian metric $\alpha$ and a one-form $\beta$ on $M$ such that $\|\beta\|_\alpha < 1$ and for any $(p,v) \in TM$, 
    \[
    F(p,v) = \sqrt{\alpha_p(v,v)} + \beta_p(v).
    \]
    The Finsler structure $F$ is then called a Randers metric.
\end{definition}

From now on, we consider a fixed Randers space $(M,F=\sqrt{\alpha}+\beta)$ and a local chart $(U,\varphi)$. For any $p \in M$ and $v \in T_pM$, write
\[
\|v\|=\sqrt{\alpha_p(v,v)}.
\]
In the local coordinates $(x^{i},v^{i})$ induced by $(U,\varphi)$, for any $(p,v) \in TU$, write
\[
\alpha_p(v,v) =a_{ij}(p)v^iv^j, \qquad \beta_p(v)=b_i(p)v^i,
\]
where $a_{ij},b_i \in \cC^\infty(U)$. Set
\begin{align*}
    b^i=a^{ij}b_j, \qquad   \|\beta\|=\|\beta\|_{\alpha}=\sqrt{b^ib_i}.
\end{align*}
Let $\{\hat{\Gamma}^i_{jk}\}$ be the Christoffel symbols of the Riemannian manifold $(M,\alpha)$. Set
\begin{align}
    b_{jk}&\df\frac{\partial b_j}{\partial x^k}-b_i\, \hat{\Gamma}^i_{jk}.
\end{align}
Write $\sigma_{BH}$ for the density of the Busemann--Hausdorff measure $\mu^{BH}$ read in the coordinates induced by $(U,\varphi)$.

\subsubsection{A general formula}

\begin{prop}
    Let $(M,F)$ be a Randers space endowed with its Busemann-Hausdorff measure $\mu$. For any $f \in \cC^\infty(U)$,
    \begin{align}
        \mathfrak{L}f & = 
    \frac{1}{2}
    \frac{\partial^2f}{\partial x^i\partial x^j}\fint_{\mathcal{B}_1^{F+}}
        v^iv^j\di v\\
        & -\frac{1}{2}\frac{\partial f}{\partial x^i}\Bigg(\hat{\Gamma}^i_{jk}\fint_{\mathcal{B}_1^{F+}}v^jv^k
            \di v +b_{jk}a^{ij}\fint_{\mathcal{B}_1^{F+}}v^k\|v\|\di v -b_{jk}a^{ik}\fint_{\mathcal{B}_1^{F+}}v^j\|v\|\di v\\
            & \quad \quad +b_{jk}\fint_{\mathcal{B}_1^{F+}}\frac{v^iv^jv^k}{F(v)}\di v+b_{jk}b^k\fint_{\mathcal{B}_1^{F+}}\frac{v^iv^j\|v\|}{F(v)}\di v-b_{jk}b^j\fint_{\mathcal{B}_1^{F+}}\frac{v^iv^k\|v\|}{F(v)}\di v\Bigg)\\
            &-(m+1)\frac{\partial f}{\partial x^i}\Bigg((b_{jk}+b_{kj})\fint_{\mathcal{B}_1^{F+}}\frac{v^iv^jv^k}{F(v)}\di v+\frac{1}{2}(b_{jk}-b_{kj})b^k\fint_{\mathcal{B}_1^{F+}}\frac{v^iv^j\|v\|}{F(v)}\di v\\& \qquad \qquad \qquad \qquad  \qquad \qquad \qquad \qquad \qquad \qquad   +\frac{1}{1-\|\beta\|^2}b^jb_{jk}\fint_{\mathcal{B}_1^{F+}}v^jv^k\di v\Bigg)
    \end{align}
\end{prop}

\begin{proof}
    Use formula for S-curvature for Hausdorff-Busemann measure in Randers spaces and formula for $G^i$ for Randers spaces (see \cite[Prop. 6.15]{Ohta}).
\end{proof}

From the previous formula, we observe that it suffices to calculate integrals of the form
\begin{align}
 \int_{\mathcal{B}_1^{F+}(p)}\di v,  \qquad \int_{\mathcal{B}_1^{F+}(p)}\frac{(v^i)^{\tau_1}(v^j)^{\tau_2}(v^k)^{\tau_3}\|v\|^{\tau_4}}{(F(v))^{\tau_5}} \di v,
\end{align}
where in the second integral the coefficients $(\tau^{i})$ are either $0$ or $1$ and they satisfy $\tau_1 + \ldots + \tau_4 - \tau_5 = 2$, so that the resulting integrand is positively $2$-homogeneous. As a consequence, we can make explicit calculations on concrete examples.

\subsubsection{Katok-Ziller metrics on $\bS^2$} On the two-dimensional sphere, consider the classical spherical coordinate system given by
\[
[0,2\pi]\times [0,\pi] \ni (\theta,\phi) \mapsto  (\cos\theta\, \sin \phi,\sin\theta\, \sin\varphi,\cos \phi)
\]
and the Killing vector field
\[
X \df \sin \phi \frac{\partial}{\partial \theta}\, \cdot 
\]
The associated Katok--Ziller metrics are the Randers metrics $\{F_{\varepsilon}\}_{\eps>0}$ defined by
    \[
    F_{\varepsilon}(\phi,\theta,\xi_\phi,\xi_\theta)=\sqrt{\frac{1}{1-\varepsilon^2\sin^2\phi}\xi_\phi^2+\frac{\sin^2\phi}{(1-\varepsilon^2\sin^2\phi)^2}\xi_\theta^2}-\frac{\varepsilon\sin^2\phi}{1-\varepsilon^2\sin^2\phi}\xi_\theta.
    \]
They converge to the round metric of $\bS^2$ as $\eps \to 0$.

For any $\eps>0$, let $\mu_\eps^{BH}$ be the Busemann--Hausdorff measure induced by $F_\eps$, and $\mathfrak{L}^{(\eps)}$ the AMV Laplacian of the measured Finsler manifold $(\bS^2,F_\eps,\mu_\eps^{BH})$. Then the following holds.

\begin{prop}
For any $f \in \cC^\infty(\bS^2)$,
        \[
    \mathfrak{L}^{(\eps)}f=\frac{1}{8}\left(  
        \frac{\partial^2f}{\partial\phi^2}+\ell_{\theta \theta}^{(\eps)}\frac{\partial^2f}{\partial\theta^2}
        +\ell_{\phi}^{(\eps)}\frac{\partial f}{\partial\phi}\right)
    \]   
    with
    \begin{align*}
    \ell_{\theta \theta}^{(\eps)} & \df \frac{1}{\sin^2\phi} + 4\varepsilon^2\\
    \ell_{\phi}^{(\eps)} & \df 
\frac{\cot\phi
    + \varepsilon^{2}(11\sin\phi\cos\phi
   -1) + \tfrac{11}{2}\varepsilon^{4}\sin^{2}\phi\cos\phi
    + \varepsilon^{6}\sin^{4}\phi}
     {(1-\varepsilon^{2}\sin^{2}\phi)^{2}}\, \cdot 
    \end{align*}
\end{prop}
\begin{proof}
    Direct calculations give:
    \begin{align}
        a_{\phi\phi}& =\frac{1}{1-\varepsilon^2\sin^2\phi},  \qquad a_{\theta\theta}=\frac{\sin^2\phi}{(1-\varepsilon^2\sin^2\phi)^2},  \qquad  a_{\phi\theta}=a_{\theta\phi}=0,\\
        a^{\phi\phi}& =1-\varepsilon^2\sin^2\phi,  \,\qquad  a^{\theta\theta}=\frac{(1-\varepsilon^2\sin^2\phi)^2}{\sin^2\phi},  \qquad a^{\phi\theta}=a^{\theta\phi}=0,
    \end{align}
\begin{align*}
        b_\phi & =0,   \qquad   b_\theta=-\frac{\varepsilon\sin^2\phi}{1-\varepsilon^2\sin^2\phi}, \qquad  b^\phi=0, \qquad b^\theta=-\varepsilon(1-\varepsilon^2\sin^2\phi),
\end{align*}
\begin{align*}
\hat{\Gamma}^\phi_{\phi\phi}& =\frac{\varepsilon^2\sin\phi\cos\phi}{1-\varepsilon^2\sin^2\phi},  \qquad \hat{\Gamma}^\phi_{\theta\theta}=-\frac{\sin\phi\cos\phi(1+\varepsilon^2\sin^2\phi)}{(1-\varepsilon\sin^2\phi)^2},\\
\hat{\Gamma}^\theta_{\phi\theta} & =\hat{\Gamma}^\theta_{\phi\theta}=\frac{\cos\phi}{\sin\phi}\frac{1+\varepsilon^2\sin^2\phi}{1-\varepsilon^2\sin^2\phi}, \qquad 
\hat{\Gamma}^\phi_{\phi\theta}=\hat{\Gamma}^\phi_{\theta\phi}=\hat{\Gamma}^\theta_{\phi\phi}=\hat{\Gamma}^\theta_{\theta\theta}=0,
\end{align*}
\begin{align*}
        b_{\phi\phi}& =b_{\theta\theta}=0, \qquad  b_{\phi\theta}=\frac{\varepsilon\sin\phi\cos\phi(1+\varepsilon^2\sin^2\phi)}{(1-\varepsilon^2\sin^2\phi)^2}, \qquad b_{\theta\phi}=-\frac{\varepsilon\sin\phi\cos\phi}{1-\varepsilon^2\sin^2\phi},
        \end{align*}
        \begin{align*}
        \|\beta\|^2& =\varepsilon^2\sin^2\phi.
    \end{align*}
    What is more the needed integrals are
    \begin{align}
        \fint_{+}\xi_{\phi}^2&=\fint_{-}\xi_{\phi}^2=\frac{1}{4},\\
        \fint_{+}\xi_{\theta}^2&=\fint_{-}\xi_{\theta}^2=\varepsilon^2+\frac{1}{4\sin^2\phi},\\
        \fint_{+}\frac{\xi_\phi^2\|(\xi_\phi,\xi_\theta)\|}{F(\xi_\phi,\xi_\theta)}&=\fint_{-}\frac{\xi_\phi^2\|(\xi_\phi,\xi_\theta)\|}{F(\xi_\phi,\xi_\theta)}=\frac{4+\varepsilon^2\sin^2\phi}{16(1-\varepsilon^2\sin^2\phi)},\\
        \fint_{+}\frac{\xi_\phi^2\xi_\theta}{F(\xi_\phi,\xi_\theta)}&=\frac{5\varepsilon}{16},\\
        \fint_{-}\frac{\xi_\phi^2\xi_\theta}{F(\xi_\phi,\xi_\theta)}&=-\frac{5\varepsilon}{16},\\
    \end{align}
    where $+$ and $-$ under the integral denotes integration over a forward or backward ball, respectively. All other integrals are equal to $0$.\\
    Putting all these calculations together we obtained the desired result.
\end{proof}

\begin{rem}
In the spherical coordinate system, the Laplace--Beltrami of the round metric on $\bS^2$ writes as
\[
\Delta_{\bS^2} f
   = \frac{\partial^{2} f}{\partial\phi^{2}}
        + \cot\phi\,\frac{\partial f}{\partial\phi}
        + \frac{1}{\sin^{2}\phi}\,
         \frac{\partial^{2} f}{\partial\theta^{2}}
\]
Thus the pointwise limit as $\varepsilon\rightarrow0$  of $\mathfrak{L}^{(\eps)}$ is $\frac{1}{8}
\Delta_{\bS^2}$.
\end{rem}

\begin{rem}
The Barthelmé Laplacian of $(\bS^2,F_\eps)$ is
\[
\Delta_{F_\eps}^{\mathrm{Bart}}f=\frac{2\omega_\eps (\phi)}{1+\sqrt{\omega_\eps (\phi)}}
\left[ \frac{\partial^{2} f}{\partial\phi^{2}}
        + \cot\phi\,\frac{1-\omega_\eps (\phi)+\sqrt{\omega_\eps (\phi)}}{\omega_\eps (\phi)}\frac{\partial f}{\partial\phi}
        + \frac{\sqrt{\omega_\eps (\phi)}}{\sin^{2}\phi}\,
         \frac{\partial^{2} f}{\partial\theta^{2}}\right]
\]
where we have set $\omega_\eps (\phi) \df 1-\eps^2 \sin^2 \phi$. Note that $$\Delta_{F_\eps}^{\mathrm{Bart}} \neq \mathfrak{L}^{(\eps)}.$$ Moreover, the pointwise limit $\eps \to 0$ of $\Delta_{F_\eps}^{\mathrm{Bart}}$ is $ \Delta_{\bS^2}$.
\end{rem}

\subsection{$(\alpha,\beta)$-metrics}

\begin{definition}
    A Finsler structure $F$ is called an $(\alpha,\beta)$-metric if there exist a Riemannian metric $\alpha$, a one-form $\beta$ on $M$ such that $\|\beta\|_\alpha < b_0$ for some $b_0>0$, and a smooth function $\phi : (-b_0,b_0) \to (0,+\infty)$ with $\phi(s)-s\phi'(s)+(b^2-s^2)\phi''(s)>0$, such that for any $(p,v) \in TM$, 
    \[
    F(p,v) = \alpha(p,v) \phi \left( \frac{\beta(p,v)}{\alpha(p,v)}\right).
    \]
\end{definition}

Notice that a Randers metric $F = \alpha + \beta$ is an $(\alpha,\beta)$-metric with $\phi(s)=1+s$.

\begin{prop}
Let $(M, F)$ be an $m$-dimensional Finsler manifold ($m \ge 2$) equipped with an $(\alpha,\beta)$-metric $F(x,v) = \alpha(x,v)\,\phi\!\left(\frac{\beta(x,v)}{\alpha(x,v)}\right)$, where $\alpha = \sqrt{a_{ij}v^i v^j}$ is a Riemannian metric, $\beta = b_i v^i$ is a smooth $1$-form with $\alpha$-norm $b(x) := \|\beta(x)\|_\alpha = \sqrt{a^{ij}b_i b_j} \in (0,1)$, and $a := \det(a_{ij})$. Then, 
\begin{align}
V(x) &:= \int_{B_p^+} 1 \, dv = \frac{\omega_{m-1}}{m\sqrt{a}} \, C_0(b), \label{eq:ab_volume} \\
M^{ij}(x) &:= \int_{B_p^+} v^i v^j \, dv = \frac{\omega_{m-1}}{(m+2)\sqrt{a}} \Big( C_1(b)\, a^{ij} + C_2(b)\, b^i b^j \Big), \label{eq:ab_second_moment}
\end{align}
where $b^i := a^{ij}b_j$, and
\begin{align}
C_0(b) &:= \int_{-1}^{1} \frac{(1 - t^2)^{\frac{m-3}{2}}}{\phi(bt)^m} \, dt, \label{eq:C0_def} \\
C_1(b) &:= \frac{1}{m-1} \int_{-1}^{1} \frac{(1 - t^2)^{\frac{m-1}{2}}}{\phi(bt)^{m+2}} \, dt, \label{eq:C1_def} \\
C_2(b) &:= \frac{1}{b^2(m-1)} \int_{-1}^{1} \frac{(m t^2 - 1)(1 - t^2)^{\frac{m-3}{2}}}{\phi(bt)^{m+2}} \, dt. \label{eq:C2_def}
\end{align}
\end{prop}

\begin{proof}
Fix $x \in M$ with $b(x) > 0$, and let $(v^1, \dots, v^m)$ denote the induced coordinates on $T_pM$ with respect to the coordinate basis $\left\{\frac{\partial}{\partial x^1}, \dots, \frac{\partial}{\partial x^m}\right\}$. Choose an $\alpha$-orthonormal basis $\{e_1, e_2, \dots, e_m\}$ of $T_pM$ such that the first basis vector is aligned with the vector $b^i \frac{\partial}{\partial x^i}$, namely
\begin{equation*}
e_1 = \frac{b^i}{b} \frac{\partial}{\partial x^i}, \qquad a_{ij} e_c^i e_d^j = \delta_{cd} \quad (1 \le c,d \le m),
\end{equation*}
where $e_c = e_c^i \frac{\partial}{\partial x^i}$. Writing any tangent vector $v = v^i \frac{\partial}{\partial x^i} \in T_pM$ in the orthonormal coordinates $(u^1, \dots, u^m)$ via $v^i = \sum_{c=1}^m e_c^i u^c$, we obtain
\begin{align*}
\alpha(x,v) &= \sqrt{a_{ij} v^i v^j} = \sqrt{\sum_{c=1}^m (u^c)^2} =: \|u\|, \\
\beta(x,v) &= b_i v^i = a_{ij} b^j \left(\sum_{c=1}^m e_c^i u^c\right) = b \sum_{c=1}^m \left(a_{ij} e_1^j e_c^i\right) u^c = b\, u^1.
\end{align*}
Since the transition matrix $E = (e_c^i)$ satisfies $E^{\mathsf{T}} (a_{ij}) E = I_m$, its Jacobian determinant is $\det(E) = a^{-1/2}$, so the coordinate Lebesgue measure transforms as $dv^1 \cdots dv^m = a^{-1/2}\,du^1 \cdots du^m$.

Introducing $m$-dimensional spherical coordinates $u = r\xi$ with $r = \|u\| \ge 0$ and $\xi = (\xi^1, \dots, \xi^m) \in S^{m-1}$, we have $du^1 \cdots du^m = r^{m-1}\,dr\,d\sigma_{S^{m-1}}(\xi)$ and $s = \frac{\beta(x,v)}{\alpha(x,v)} = b\xi^1$. Hence, the unit forward ball condition $F(x,v) < 1$ becomes $0 \le r < \frac{1}{\phi(b\xi^1)}$. Evaluating the radial integral for $V(x)$ gives
\begin{equation*}
V(x) = \frac{1}{\sqrt{a}} \int_{S^{m-1}} \left( \int_0^{1/\phi(b\xi^1)} r^{m-1} \, dr \right) d\sigma_{S^{m-1}}(\xi) 
= \frac{1}{m\sqrt{a}} \int_{S^{m-1}} \frac{1}{\phi(b\xi^1)^m} \, d\sigma_{S^{m-1}}(\xi).
\end{equation*}
Parameterizing $S^{m-1}$ by the polar angle $\theta \in [0,\pi]$ via $\xi^1 = \cos\theta$ and $(\xi^2, \dots, \xi^m) = (\sin\theta)\,\eta$ with $\eta \in S^{m-2}$, the spherical measure decomposes as $d\sigma_{S^{m-1}}(\xi) = \sin^{m-2}\theta\,d\theta\,d\sigma_{S^{m-2}}(\eta)$. Integrating over $\eta \in S^{m-2}$ and substituting $t = \cos\theta$ (so $\sin^{m-2}\theta\,d\theta = (1-t^2)^{\frac{m-3}{2}}\,dt$) yields \eqref{eq:ab_volume} and \eqref{eq:C0_def}:
\begin{equation*}
V(x) = \frac{\omega_{m-1}}{m\sqrt{a}} \int_0^\pi \frac{\sin^{m-2}\theta}{\phi(b\cos\theta)^m} \, d\theta 
= \frac{\omega_{m-1}}{m\sqrt{a}} \int_{-1}^{1} \frac{(1 - t^2)^{\frac{m-3}{2}}}{\phi(bt)^m} \, dt.
\end{equation*}

Next, in the orthonormal coordinates $(u^1, \dots, u^m)$, define $J^{cd} := \int_{\tilde{B}_p^+} u^c u^d \, du$, so that $M^{ij}(x) = a^{-1/2} \sum_{c,d=1}^m J^{cd} e_c^i e_d^j$. Integrating radially over $r \in [0, 1/\phi(b\xi^1))$ gives
\begin{equation*}
J^{cd} = \int_{S^{m-1}} \xi^c \xi^d \left( \int_0^{1/\phi(b\xi^1)} r^{m+1} \, dr \right) d\sigma_{S^{m-1}}(\xi) 
= \frac{1}{m+2} \int_{S^{m-1}} \frac{\xi^c \xi^d}{\phi(b\xi^1)^{m+2}} \, d\sigma_{S^{m-1}}(\xi).
\end{equation*}
By rotational symmetry on $S^{m-2}$, all off-diagonal components $J^{cd}$ ($c \neq d$) vanish, while $J^{22} = J^{33} = \cdots = J^{mm}$. Setting $\xi^1 = \cos\theta = t$ and using $\sum_{c=2}^m (\xi^c)^2 = 1 - t^2$, we obtain
\begin{align*}
J^{11} &= \frac{\omega_{m-1}}{m+2} \int_{-1}^{1} \frac{t^2 (1 - t^2)^{\frac{m-3}{2}}}{\phi(bt)^{m+2}} \, dt, \\
J^{22} &= \frac{1}{m-1} \sum_{c=2}^m J^{cc} = \frac{\omega_{m-1}}{(m-1)(m+2)} \int_{-1}^{1} \frac{(1 - t^2)^{\frac{m-1}{2}}}{\phi(bt)^{m+2}} \, dt = \frac{\omega_{m-1}}{m+2} C_1(b).
\end{align*}
Finally, using the frame completeness relation $\sum_{c=1}^m e_c^i e_c^j = a^{ij}$, we have $\sum_{c=2}^m e_c^i e_c^j = a^{ij} - e_1^i e_1^j = a^{ij} - \frac{b^i b^j}{b^2}$, which transforms $J^{cd}$ back to the coordinates $(v^1, \dots, v^m)$:
\begin{equation*}
M^{ij}(x) = \frac{1}{\sqrt{a}} \left( J^{11} e_1^i e_1^j + J^{22} \sum_{c=2}^m e_c^i e_c^j \right) 
= \frac{1}{\sqrt{a}} \left( J^{22}\, a^{ij} + \frac{J^{11} - J^{22}}{b^2} \, b^i b^j \right).
\end{equation*}
Since
\begin{equation*}
t^2 (1 - t^2)^{\frac{m-3}{2}} - \frac{1}{m-1}(1 - t^2)^{\frac{m-1}{2}} = \frac{m t^2 - 1}{m-1}(1 - t^2)^{\frac{m-3}{2}},
\end{equation*}
we identify $\frac{J^{11} - J^{22}}{b^2} = \frac{\omega_{m-1}}{m+2} C_2(b)$, establishing \eqref{eq:ab_second_moment}--\eqref{eq:C2_def}.
\end{proof}

As a particular case of an $(\alpha,\beta)$-metric that is not Randers, let us consider Kropina spaces.

\begin{definition}
    A Kropina space is an $(\alpha,\beta)$-space $(M,F)$ such that $\phi(s) = 1/s$. In other words, for any $(p,v) \in TM$,
    \[
    F(p,v) = \frac{\alpha_p^2(v)}{\beta_p(v)} \, \cdot
    \]
\end{definition}

\begin{prop}
Let $(M,F)$ be a Kropina space. For any $f \in \cC^\infty(M)$, in any local coordinate system $(x^{i},v^{i})$,
    \[
    \mathfrak{L}f = \frac{\sqrt{\det(a)}}{8(m+2)\,\sigma^2\,\|\beta\|^m}\frac{\partial}{\partial x^j} \left( \frac{\sigma^2\,b}{\sqrt{\det(a)}} \left[ \|\beta\|^2\,a^{ij} + (m+2)\,b^ib^j \right] \frac{\partial f}{\partial x^i} \right).
    \]
\end{prop}

\section{Spectral results for $\tilde{\mathfrak{L}}_r$}\label{sec:L2}

In this section, we define the $L^2$ AMV and symmetrized AMV Laplacians on a measured Finsler manifold $(M,F,\mu)$ that we keep fixed throughout. We recall that the quasimetric $\dist$ induced by $F$ is locally Lipschitz with respect to each of its variables; as a consequence, for any $x \in M$, the forward  balls $\{B_r^+(x)\}_{r>0}$ and the backward balls $\{B_r^-(x)\}_{r>0}$ centered at $x$ form two systems of open neighborhoods of $x$. This ensures that, for any $u \in L^1_{\text{loc}}(M,\mu)$, there exists $r>0$ such that
\[
\int_{B_{r}^\pm(x)} u \di \mu < +\infty.
\]

\subsection{Averaging operators}
We introduce the vector spaces $L^1_{\text{loc},0\pm}(M,\mu)$ made of functions $u \in L^1_{\text{loc}}(M,\mu)$ for which there exists a constant $r_\pm^0(u)>0$ such that  for any $r \in (0,r_\pm^0(u))$,
        $$v_r^\pm(\cdot) \df \frac{u(\cdot)}{\mu(B_r^\pm(\cdot))} \in L^1_{\text{loc}}(M,\mu).$$
We also set
\[
L^1_{\text{loc},0}(M,\mu) \df L^1_{\text{loc},0+}(M,\mu) \cap L^1_{\text{loc},0-}(M,\mu).
\]

\begin{definition}[Forward and backward averaging, adjoint, and symmetrized averaged]
    Consider $u \in L^1_{\text{loc}}(M,\mu)$ and $x \in M$.
    \begin{enumerate}
        \item Set
\[
r_\pm(u,x) \df \sup \left\{r>0 : \int_{B_{r}^\pm(x)} u \di \mu < +\infty\right\}.
\]
For any $r \in (0,r_\pm(u,x))$, set
        \[
        A_r^\pm u(x) \df \fint_{B_r^\pm(x)} u \di \mu.
        \]
        \item Assume that $u \in L^1_{\text{loc},0\pm}(M,\mu)$.
        Set
        \[
        r_\pm^*(u,x) \df \sup \left\{r\in (0,r_\pm^0(u)) : \int_{B_r^\mp(x)} \frac{u(y)\di \mu(y)}{\mu(B_r^\pm(y))} < +\infty\right\}.
        \]
        For any $r \in (0,r_\pm^*(u,x))$, set
        \[
        (A_r^\pm)^*u (x) \df \int_{B_r^\mp(x)} \frac{u(y)\di \mu(y)}{\mu(B_r^\pm(y))}\, \cdot
        \]
        \item  Assume that $u \in L^1_{\text{loc},0\pm}(M,\mu)$. Set
        \[
        \tilde{r}_\pm(u,x) \df \min (r_\pm(u,x),r_\pm^*(u,x)).
        \]
        For any $r \in  (0,\tilde{r}_\pm(u,x))$, set
        \[
        \tilde{A}_r^\pm u(x) \df \frac{A_r^\pm u(x) + (A_r^\pm)^*u (x)}{2} \, \cdot
        \]
    \end{enumerate}
\end{definition}

\begin{rem}
In the definition of $(A_r^\pm)^*u(x)$, the type of ball (forward or backward) on which the integral is taken differs from the one appearing in the integrand. As we clarify later, this is due to the fact that for any $x,y \in M$:
    \[
    y \in B_r^+(x) \quad \iff \quad \dist(x,y)  < r \quad \iff \quad x \in B_r^-(y),
    \]
    which implies
    \[
    1_{B_r^+(x)}(y) = 1_{B_r^-(y)}(x).
    \]
\end{rem}

For $A_r^\pm,(A_r^\pm)^*,\tilde{A}_r^\pm$ to become well-defined operators on $L^2(M,\mu)$, we need to impose a condition that ensures the existence of $r>0$ such that, for any $u \in L^2(M,\mu)$ and $\mu$-a.e.~$x \in M$,
\begin{align*}
r &< r(u,x) \df \min (r_+(u,x),r_-(u,x)),\\
r & < r^*(u,x) \df \min (r_+^*(u,x),r_-^*(u,x)),\\
r & < \tilde{r}(u,x) \df \min (\tilde{r}_+(u,x),\tilde{r}_-(u,x)),
\end{align*}
respectively. For this purpose, we introduce the following conditions:
\begin{equation}\label{I}\tag{$\mathrm{I}_r^\pm$}
        \|(A_r^\pm)^*1\|_\infty < +\infty,
\end{equation}
\begin{equation}\label{eq:V-1_int}\tag{$\mathrm{II}_r^\pm$}
\mu(B_r^\pm(\cdot))^{-1} \in L^1(M,\mu).
\end{equation}
Of course, \eqref{eq:V-1_int} implies \eqref{I}, because
\[
 \|(A_r^\pm)^*1\|_\infty = \sup_{x \in X} |(A_r^\pm)^*1(x)|  = \sup_{x \in X} \int_{B_r^\mp(x)} \frac{\di \mu(y)}{\mu(B_r^\pm(y))} \le \int_X \frac{\di \mu(y)}{\mu(B_r^\pm(y))} \, \cdot
\]

\begin{remark}\label{rem:example}
Note that 
\begin{equation}\label{II+}\tag{$\mathrm{II}_r^+$}
\mu(B_r^+(\cdot))^{-1} \in L^1(M,\mu)
\end{equation}
may not be equivalent to
\begin{equation}\label{II-}\tag{$\mathrm{II}_r^-$}
\mu(B_r^-(\cdot))^{-1} \in L^1(M,\mu).
\end{equation}
For example, consider the measured non-reversible Finsler manifold $(\mathbb{R},F,\mathcal{L}^1)$, where $\mathcal{L}^1$ is the one-dimensional Lebesgue measure, and
\[
F(t,v) \df \begin{cases}
a(t) \, v & \text{if $v>0$,}\\
b(t)\,  v & \text{if $v<0$,}
\end{cases}
\]
for any $t \in \mathbb{R}$, where
\begin{align*}
b(t) & \df \frac{1}{1 + e^{-t}} = \frac{\di}{\di t} \left( \ln(1+e^t)\right) \qquad \text{for any $t \in \mathbb{R}$},\\
\hfill\\
a(t) & \df \begin{cases}
\displaystyle \, \, b(t)  & \text{for $t \le 0$,}\\ \hfill \\ \frac{1}{t \ln t} = \frac{\di}{\di t} \left( \ln \ln (t)\right) & \text{for $t \ge 3$,} \\
\hfill \\
\text{a smooth interpolant} & \text{on $[0,3]$.}
\end{cases}
\end{align*}
For any $x < 0$,
\[
\int_{-\infty}^x a(t) \di t = \int_{-\infty}^x b(t) \di t  = \ln(1+e^x)<1,
\]
so that $(-\infty,x) \subset B_1^+(x) \cap B_1^-(x)$ and then $\mu(B_1^+(x))= \mu(B_1^-(x)) = 0.$ On the contrary, for $x>0$ high enough, we have $B_1^+(x) = [x_\ell^+,x_r^+]$ and $B_1^-(x)=[x_\ell^-,x_r^-]$ with
\begin{align*}
\int_{x_\ell^+}^x b(t) \di t = 1, \quad \int_x^{x_r^+} a(t) \di t = 1, \quad  \int_{x_\ell^-}^x a(t) \di t = 1, \quad \int_x^{x_r^-} b(t) \di t = 1.
\end{align*}
A direct calculation shows that
\begin{align*}
\mu(B_1^+(x)) & = x^{e}-x+1-\ln(1+e^{-x}(1-e)) = x^{e} + o(x^{e}),\\
\mu(B_1^-(x)) & = x - x^{1/e} + 1 + \ln(1+e^{-x}(1-e^{-1})) = x + o(x),
\end{align*}
as $x \to +\infty$. As a consequence,
\[
\mu(B_1^-(x)) \sim x^{-e} \quad \text{and} \quad \mu(B_1^+(x)) \sim x^{-1},
\]
hence \eqref{II+} does not hold while \eqref{II-} does. In the same way,
\begin{equation}\label{I+}\tag{$\mathrm{I}_r^+$}
        \|(A_r^+)^*1\|_\infty < +\infty,
\end{equation}
may not be equivalent to \begin{equation}\label{I-}\tag{$\mathrm{I}_r^-$}
        \|(A_r^-)^*1\|_\infty < +\infty.
\end{equation} 
\end{remark}

\begin{lemma}
Assume there exists $r>0$ such that \eqref{I+} holds. Then  $A_r^+,(A_r^+)^*,\tilde{A}_r^+$ are well-defined linear operators acting on $L^2(M,\mu)$ such that
\[
\max(\| A_r^+, \|_{2 \to 2} ,\| (A_r^+)^* \|_{2 \to 2} ,\| \tilde{A}_r^+, \|_{2 \to 2})\le \|(A_r^+)^*1\|_\infty^{1/2}.
\]
Moreover, the operators $A_r^+$ and $(A_r^+)^*$ are adjoint to each other with respect to the $L^2$ inner product, and $\tilde{A}_r^+$ is self-adjoint for it. If \eqref{II+} additionally holds, then $A_r^+,(A_r^+)^*,\tilde{A}_r^+$ are compact. Finally, the statement remains true if we replace all exponents $+$ by $-$.
\end{lemma}

\begin{proof}
The proof is a direct adaptation of the arguments developed in \cite[Sections 2.1 \& 2.2]{DT26} for the general case $p \in [1,+\infty]$. Assume $(\mathrm{I}_r^+)$ holds. Consider $u \in L^2(M,\mu)$. Then
    \begin{align*}
   \|A_r^+u\|_{2}^2   & \le \int_X \frac{1}{\mu(B_r^+(x))} \int_{B_r^+(x)} |u(y)|^2 \di \mu(y) \di \mu (x)\\
    & = \int_X \int_X \frac{1}{\mu(B_r^+(x))} \underbrace{1_{B_r^+(x)}(y)}_{=1_{B_r^-(y)}(x)} |u(y)|^2 \di \mu(y) \di \mu (x)\\
    & = \int_X |u(y)|^2 \underbrace{\int_{B_r^-(y)} \frac{ \di \mu(x)}{\mu(B_r^+(x))} }_{=(A_r^+)^*1(y)} \di \mu (y) \le \|(A_r^+)^*1\|_\infty\|u\|_2^2
    \end{align*}
    where we have used the Jensen inequality for the first inequality, the Fubini--Tonelli theorem for the second equality, and $(\mathrm{I}_r^+)$ for the last inequality. This gives the desired bound on $\| A_r^+ \|_{2 \to 2}$. As for $\| (A_r^+)^* \|_{2 \to 2}$, the bound follows from showing that $\| (A_r^+)^* \|_{1 \to 1} \le 1$ and $\| (A_r^+)^* \|_{\infty \to \infty} \le \|(A_r^+)^*1\|_\infty$, and applying the Riesz--Thorin interpolation theorem; this is done as in the proofs of \cite[Lemmas 2.4 \& 2.5]{DT26}. The bound on $\|\tilde{A}_r^+\|_{2 \to 2}$ is a direct consequence of the two previous ones.
    
    Let us now prove that $A_r^+$ and $(A_r^+)^*$ are adjoint of each other. Consider $u,v \in L^2(M,\mu)$. Then
    \begin{align*}
    \int_X (A_r^*)^+u(x)\, v(x) \di \mu(x) & = \int_X \int_X 1_{B_r^-(x)}(y)\,  \frac{u(y)}{\mu(B_r^+(y))} \, v(x) \di \mu(y) \di \mu(x)\\
    & = \int_X \int_X 1_{B_r^+(y)}(x)\,  \frac{u(y)}{\mu(B_r^+(y))} \, v(x) \di \mu(x) \di \mu(y)\\
    & = \int_X u(y) A_r^+v(y) \di \mu(y).
\end{align*}
    
    Assume now that \eqref{II+} holds. Since $A_r^+$ is an integral operator with kernel
    \[
    a_r^+(x,y) \df \frac{1}{\mu(B_r^+(x))} 1_{B_r^+(x)}(y)
    \]
    satisfying
    \[
\int_X \int_X (a_r^+)^2(x,y) \di \mu(y) \di \mu(x) = \int_X 
\frac{1}{\mu(B_r^+(x))}\fint_{B_r^+(x)} \di \mu(y) \di \mu(x) = \int_X \frac{\di \mu(x)}{\mu(B_r^+(x))}
\]
we obtain that $A_r^+$ is Hilbert-Schmidt. Similarly, $(A_r^+)^*$ is an integral operator with kernel
    \[
    (a_r^+)^*(x,y) \df \frac{1}{\mu(B_r^+(y))} 1_{B_r^-(x)}(y)
    \]
    satisfying
\begin{align*}
\int_X \int_X [(a_r^+)^*]^2(x,y) \di \mu(y) \di \mu(x) & = \int_X \int_X  \frac{1}{\mu(B_r^+(y))^2} 1_{B_r^-(x)}(y) \di \mu(y) \di \mu(x) \\
& = \int_X \int_X  \frac{1}{\mu(B_r^+(y))^2} 1_{B_r^+(y)}(x) \di \mu(x) \di \mu(y) \\
& = \int_X \frac{\di \mu(y)}{\mu(B_r^+(y))} \, \cdot
\end{align*}
we obtain that $A_r$ is Hilbert-Schmidt. Since $M$ is second countable, the Banach space $L^2(M,\mu)$ is separable (see e.g.~\cite[Theorem 4.13]{Brezis}), so $A_r^+$ and $(A_r^+)^*$ are compact \cite[Section IV.6]{RS}. Obviously, $\tilde{A}_r^+$ is an integral operator with kernel
\begin{align*}
\tilde{a}_r^+(x,y) & \df \frac{a_r^+(x,y) + (a_r^+)^*(x,y)}{2}\\
& = \frac{1}{2} \left( \frac{1}{\mu(B_r^+(x))} 1_{B_r^+(x)}(y) + \frac{1}{\mu(B_r^+(y))} 1_{B_r^-(x)}(y)\right)
\end{align*}
hence it is compact as well.

The whole proof works similarly if we assume \eqref{I-} instead of \eqref{I+} and \eqref{II-} instead of \eqref{II+}
\end{proof}

\begin{remark}
    Acting like in \cite[Sections 2.1 \& 2.2]{DT26}, one can actually show that, under \eqref{I}, the linear operators $A_r^\pm,(A_r^\pm)^*,\tilde{A}_r^\pm : L^p(M,\mu) \to L^p(M,\mu)$ are bounded for any $p \in [1,+\infty]$.
\end{remark}

\subsection{AMV/SAMV Laplacians} We define these operators as follows.

\begin{definition}[Symmetrized AMV $r$-Laplacians] Let $(M,F,\mu)$ be a measured Finsler manifold. Consider $r>0$.

\begin{enumerate}
    \item Assume that $(\mathrm{I}_r^+)$ holds. The forward AMV $r$-Laplacian of $(M,F,\mu)$ is the bounded and self-adjoint operator
    \[
    \tilde{\mathfrak{L}}_r^+  \df \frac{1}{r^2} (\tilde{A}_r^+ - [\tilde{A}_r^+ 1]I) : L^2(M,\mu) \to L^2(M,\mu).
    \]
    \item Assume that $(\mathrm{I}_r^-)$ holds. The backward AMV $r$-Laplacian of $(M,F,\mu)$ is the bounded and self-adjoint operator
    \[
    \tilde{\mathfrak{L}}_r^-  \df \frac{1}{r^2} (\tilde{A}_r^- - [\tilde{A}_r^- 1]I) : L^2(M,\mu) \to L^2(M,\mu).
    \] 
    \item Assume that $(\mathrm{I}_r^+)$ and $(\mathrm{I}_r^-)$ hold. The symmetrized AMV $r$-Laplacian of $(M,F,\mu)$ is the bounded and self-adjoint operator
    \[
    \tilde{\mathfrak{L}}_r  \df \frac{\tilde{\mathfrak{L}}_r^+ + \tilde{\mathfrak{L}}_r^-}{2} : L^2(M,\mu) \to L^2(M,\mu).
    \]
\end{enumerate}
\end{definition}

Let us provide more explicit formulas for these operators. For any $f \in L^2(M,\mu)$ and $\mu$-a.e.~$x \in M$,
     \begin{align*}
    \tilde{\mathfrak{L}}_r^+ f(x)     & =\frac{1}{r^2} \int_X \tilde{a}_r^+(x,y)(f(y)-f(x))\di \mu(y)
    \end{align*}
    where
    \[\tilde{a}_r^+(x,y) = \frac{1}{2} \left( \frac{1}{\mu(B_r^+(x))} 1_{B_r^+(x)}(y) + \frac{1}{\mu(B_r^+(y))} 1_{B_r^-(x)}(y)\right).\]
    Similarly,
    \begin{align*}
    \tilde{\mathfrak{L}}_r^- f(x) & =\frac{1}{r^2} \int_X \tilde{a}_r^-(x,y)(f(y)-f(x))\di \mu(y)
    \end{align*}
    with 
    \[\tilde{a}_r^-(x,y) = \frac{1}{2} \left( \frac{1}{\mu(B_r^-(x))} 1_{B_r^-(x)}(y) + \frac{1}{\mu(B_r^-(y))} 1_{B_r^+(x)}(y)\right).\]
Therefore,
\begin{align*}
    \tilde{\mathfrak{L}}_r f(x) & = \frac{1}{2} \left(  \tilde{\mathfrak{L}}_r^+ f(x)  +  \tilde{\mathfrak{L}}_r^- f(x) \right)\\
    & = \frac{1}{r^2} \int_X \tilde{a}_r(x,y)(f(y)-f(x))\di \mu(y)
    \end{align*}
    with 
    \begin{align*}
    \tilde{a}_r(x,y) & = \frac{1}{2} \left( \tilde{a}_r^+(x,y) + \tilde{a}_r^-(x,y)\right)\\
    & = \frac{1}{4} \left( \left(\frac{1}{\mu(B_r^+(x))} + \frac{1}{\mu(B_r^-(y))} \right) 1_{B_r^+(x)}(y)  + \left( \frac{1}{\mu(B_r^-(x))} + \frac{1}{\mu(B_r^+(y))} \right) 1_{B_r^-(x)}(y) \right).
    \end{align*}

\subsection{AMV spectrum}

The quadratic energies associated with $\tilde{\mathfrak{L}}_r^\pm,\tilde{\mathfrak{L}}_r$ are easy to identify thanks to the next lemma. The proof is a straightforward calculation that we omit.

\begin{lemma}
\label{lem:energyFromOperator}
    Let $(X,\nu)$ be a measured space and $a \in L^2(X\times X, \nu \otimes \nu)$ be symmetric in the sense that $a(x,y) = a(y,x)$ for $\nu \otimes \nu$-a.e.~$(x,y) \in X\times X$. For any $u,v \in L^2(X,\nu)$, $\nu$-a.e.~$x \in X$, and $r>0$, set
    \[
    Au(x) \df \int_X a(x,y)u(y) \di \mu(y), \quad 
    L_ru \df \frac{1}{r^2} (Au-[A1]I),
    \]
    \[
    E_r(u,v) \df \frac{1}{2} \iint_{X\times X} a(x,y) \frac{(u(x)-u(y))(v(x)-v(y))}{r^2} \di \nu\otimes \nu(x,y).
    \]
    Then
    \[
    E_r(u,v) = \langle L_ru,v\rangle_{L^2(X,\nu)}.
    \]
\end{lemma}

Using the kernels $\tilde{a}^\pm$ and $\tilde{a}$, we are lead to the next definition.

\begin{definition}[Korevaar--Schoen $r$-energies]
Let $(M,F,\mu)$ be a measured Finsler manifold. Consider $r>0$.
    \begin{enumerate}
        \item Assume that $(\mathrm{I}_r^+)$ holds. The forward Korevaar--Schoen $r$-energy of $(M,F,\mu)$ is the quadratic form on $L^2(M,\mu)$ defined by
    \[
    \mathfrak{E}_r^+(u) \df \frac{1}{2} \int_{M} \int_M  \tilde{a}_r^+(x,y) \left( \frac{u(x)-u(y)}{r} \right)^2 \di \mu(y) \di \mu(x).
    \]
            \item Assume that $(\mathrm{I}_r^-)$ holds. The backward Korevaar--Schoen $r$-energy of $(M,F,\mu)$ is the quadratic form on $L^2(M,\mu)$ defined by
    \[
    \mathfrak{E}_r^-(u) \df \frac{1}{2} \int_{M} \int_M  \tilde{a}_r^-(x,y) \left( \frac{u(x)-u(y)}{r} \right)^2 \di \mu(y) \di \mu(x).
    \]
    \item Assume that $(\mathrm{I}_r^+)$ and $(\mathrm{I}_r^-)$ hold. The Korevaar--Schoen $r$-energy of $(M,F,\mu)$ is the quadratic form
    on $L^2(M,\mu)$ defined by \[
    \mathfrak{E}_r(u) \df \frac{1}{2} \int_M \int_M  \tilde{a}_r(x,y) \left( \frac{u(x)-u(y)}{r} \right)^2 \di \mu(y) \di \mu(x).
    \]
    \end{enumerate}
    We also use $\mathfrak{E}_r^\pm$, $\mathfrak{E}_r$ to denote the associated bilinear forms.
\end{definition}

Thanks to Lemma \ref{lem:energyFromOperator}, we immediately get the following.

\begin{corollary}\label{eq:r-association}
Let $(M,F,\mu)$ be a measured Finsler manifold. Consider $r>0$ and $u, v \in L^2(M,\mu)$.
\begin{enumerate}
    \item If $(\mathrm{I}_r^+)$ holds, then $\mathfrak{E}_r^+(u,v) = \langle \tilde{\mathfrak{L}}_r^+ u,v\rangle_{L^2(M,\mu)}$.
    \item If $(\mathrm{I}_r^-)$ holds, then $\mathfrak{E}_r^-(u,v) = \langle \tilde{\mathfrak{L}}_r^- u,v\rangle_{L^2(M,\mu)}$.
    \item If $(\mathrm{I}_r^+)$ and $(\mathrm{I}_r^-)$ hold, then $\mathfrak{E}_r(u,v) = \langle \tilde{\mathfrak{L}}_r u,v\rangle_{L^2(M,\mu)}$.
\end{enumerate}
In particular, under the corresponding assumptions, $\tilde{\mathfrak{L}}_r^\pm$ and $\tilde{\mathfrak{L}}_r$ are non-negative operators.
\end{corollary}

We define the associated variational eigenvalues as follows.

\begin{definition}[Variational eigenvalues]\label{def:min-max}
Let $(M,F,\mu)$ be a measured Finsler manifold. Consider $r>0$ Assume that the right assumptions $(\mathrm{I}_r^\pm)$ hold. For any $k \in \mathbb{N}$, the $k$-th variational eigenvalue of $\mathfrak{L}_r^\pm$, $\mathfrak{L}_r$, is
\begin{equation}\label{eq:min-max}
\tilde{\lambda}_{k,r}^\pm \df   \inf_{V \in \mathcal{G}_{k+1}(L^2(M,\mu))}
    \sup_{f \in V}
    \frac{\mathfrak{E}_r^\pm(f)}
    {\|f\|_2}, \qquad \tilde{\lambda}_{k,r} \df   \inf_{V \in \mathcal{G}_{k+1}(L^2(M,\mu))}
    \sup_{f \in V}
    \frac{\mathfrak{E}_r(f)}
    {\|f\|_2}, 
\end{equation}
respectively. Here $\mathcal{G}_{k+1}(L^2(M,\mu))$ is the $(k+1)$-th Grassmannian of $L^2(M,\mu)$.
\end{definition}

The next proposition may be proved as in \cite[Proposition 3.12]{DT26}. Though the context of the latter result is a metric measure space, the proof relies only on functional analytical arguments that are also valid without a distance.

\begin{prop}
    Let $(X,\nu)$ be a measured space, and $A$ a compact self-adjoint operator acting on $L^2(X,\nu)$. For $r>0$, set
    \[
    L_r \df \frac{1}{r^2} (A + [A1]I).
    \]
    Assume that there exists $\lambda \in \sigma(-L_r)$ such that
    \[
    \lambda < \inf_{x \in X} \frac{[A1](x)}{r^2}\, \cdot
    \]
    Then $\lambda$ is an isolated eigenvalue of $-L_r$ which does not belong to $\sigma_{\text{ess}}(-L_r)$.
\end{prop}

We apply the previous proposition to the cases $A=\tilde{A}_r^\pm$ and $A=\tilde{A}_r$. This leads to the following result, see \cite[Corollary 3.13]{DT26} for a proof.

\begin{prop}\label{prop:gather}
Let $(M,F,\mu)$ be a measured Finsler manifold.

 \begin{enumerate}
     \item Assume there exists $r_0>0$ such that \eqref{II+} holds for any $r \in (0,r_0)$. Then $$\lim\limits_{r \downarrow 0} \big( \min \sigma_{\text{ess}}(-\tilde{\mathfrak{L}}_r^+) \big) = +\infty.$$
    \item The previous statement remains true if we replace all exponents $+$ by $-$.
    \item Assume there exists $r_0>0$ such that \eqref{II+} and \eqref{II-} hold for any $r \in (0,r_0)$. Then $$\lim\limits_{r \downarrow 0} \big( \min \sigma_{\text{ess}}(-\tilde{\mathfrak{L}}_r) \big) = +\infty.$$
 \end{enumerate}   
\end{prop}

We deduce the following result.

\begin{prop}\label{prop:gather}
Let $(M,F,\mu)$ be a connected measured Finsler manifold.

 \begin{enumerate}
     \item Assume that there exists $r_0>0$ such that \eqref{II+} holds for any $r \in (0,r_0)$. Then  $\mathrm{ker}(-\tilde{\mathfrak{L}}_r^+) = \{\text{constant functions}\}$ and $\mathfrak{E}_r^+$ defines a scalar product on the $L^2$-orthogonal of $\mathrm{ker}(-\tilde{\mathfrak{L}}_r^+)$ for any $r \in (0,r_0)$.
    \item The previous statement remains true if we replace all exponents $+$ by $-$.
    \item Assume that there exists $r_0>0$ such that \eqref{II+} and \eqref{II-} hold for any $r \in (0,r_0)$. Then $\mathrm{ker}(-\tilde{\mathfrak{L}}_r) = \{\text{constant functions}\}$ and $\mathfrak{E}_r$ defines a scalar product on the $L^2$-orthogonal of $\mathrm{ker}(-\tilde{\mathfrak{L}}_r)$ for any $r \in (0,r_0)$.
 \end{enumerate}   
\end{prop}

\begin{proof}
    The first two points may be proved as \cite[Prop. 3.14]{DT26} using forward and backward balls instead of metric balls. The third one is a consequence of the other two and the non-negativity of the operators $\mathfrak{L}_r^\pm$.
\end{proof}

We are now in a position to establish the following existence result.

\begin{prop}\label{th:generalexistence}
Let $(M,F,\mu)$ be a connected measured Finsler manifold satisfying
\[
\mu(M) < +\infty, \qquad 
\Lambda_F < +\infty.
\]

\begin{enumerate}
    \item Assume there exist $r_0>0$ and $C \ge 1$ such that
    \[
   \sup_{r \in (0,r_0)} \|(A_r^-)^*\|_\infty \le C.
    \]
 For any integer $k \ge 2$, there exists $r_k^+>0$ such that for any $r \in (0,r_k^+)$, the operator $-\tilde{\mathfrak{L}}_r^+$ admits $k+1$ eigenvalues $ 0 = \lambda_0(-\tilde{\mathfrak{L}}_r^+) < \lambda_1(-\tilde{\mathfrak{L}}_r^+) \le  \ldots \le \lambda_k(-\tilde{\mathfrak{L}}_r^+)$ such that $\lambda_i(-\tilde{\mathfrak{L}}_r^+)=\tilde{\lambda}_{i,r}^+$ for any $i \in \{0,\ldots,k\}$.
\item Assume there exist $r_0>0$ and $C \ge 1$ such that
    \[
   \sup_{r \in (0,r_0)} \|(A_r^+)^*\|_\infty \le C.
    \]
    For any integer $k \ge 2$, there exists $r_k^->0$ such that for any $r \in (0,r_k^-)$, the operator $-\tilde{\mathfrak{L}}_r^-$ admits $k+1$ eigenvalues $0 = \lambda_0(-\tilde{\mathfrak{L}}_r^-) < \lambda_1(-\tilde{\mathfrak{L}}_r^-) \le  \ldots \le \lambda_k(-\tilde{\mathfrak{L}}_r^-)$ such that $\lambda_i(-\tilde{\mathfrak{L}}_r^-)=\tilde{\lambda}_{i,r}^-$ for any $i \in \{0,\ldots,k\}$.
\item Assume there exist $r_0>0$ and $C \ge 1$ such that
    \[
\sup_{r \in (0,r_0)} \max (\|(A_r^+)^*_r\|_\infty + \max (\|(A_r^-)^*_r\|_\infty) \le C
    \]
For any integer $k \ge 2$, there exists $r_k>0$ such that for any $r \in (0,r_k)$, the operator $-\tilde{\mathfrak{L}}_r$ admits $k+1$ eigenvalues $0 = \lambda_0(-\tilde{\mathfrak{L}}_r) < \lambda_1(-\tilde{\mathfrak{L}}_r) \le  \ldots \le \lambda_k(-\tilde{\mathfrak{L}}_r)$ such that $\lambda_i(-\tilde{\mathfrak{L}}_r)=\tilde{\lambda}_{i,r}$ for any $i \in \{0,\ldots,k\}$.

\end{enumerate}
\end{prop}

\begin{proof}
Let us first prove (1). Consider $k$ distinct points $x_0,\ldots,x_k \in X$, and set
\[
\bar{r}_k \df\min_{0\le i \neq j \le k} \frac{\dist(x_i,x_j)}{4} \, \cdot
\]
For any $i \in \{0,\ldots,k\}$ and $y \in X$, define
\[
 \tilde{f}_i^+ (y) \df \max \left( 1 - \frac{\dist(x_i,y)}{\bar{r}_k }, 0\right) \qquad \text{and} \qquad f_i^+(y) \df \frac{\tilde{f}_i^+(y)}{\|\tilde{f}_i^+\|_{2}}\, \cdot
\]
Each $f_i^+$ is an $L^2$-normalized Lipschitz function supported in $B_{\bar{r}_k}^+(x_i)$. Moreover, $f_0^+,\ldots,f_k^+$ are mutually $L^2$-orthogonal because they have disjoint supports. Set
\[
V^+ \df \mathrm{Span}(f_0^+,\ldots,f_k^+) \in \mathcal{G}_{k+1}L^2(M,\mu)
\]
and observe that, for any $r>0$,
\[
\tilde{\lambda}_{k,r}^+ \le \max_{\substack{f^+ \in V^+\\\|f^+\|_2 = 1}} \mathfrak{E}_r^+(f^+).
\]
Consider $r \in (0,\bar{r}_k)$. For any $i \neq j$ in $\{0,\ldots,k\}$ and $y \in B_r^+(x)$, if $x \in B_{2 \bar{r}_k}^+(x_i)$ then $f_j^+(y)=0$, while if $x \notin B_{2 \bar{r}_k}^+(x_i)$, then $f_i^+(y)=0$. In both cases,
\[
(f_i^+(x)-f_i^+(y))(f_j^+(x)-f_j^+(y)) = 0,
\]
hence
\[
\mathfrak{E}_r^+(f_i^+,f_j^+) = 0.
\]
Consider $f \in V^+$ such that $\|f^+\|_2=1$. Then there exist $a_0,\ldots, a_k \in \mathbb{R}$ such that $\sum_{i=0}^k a_i^2 = 1$ and $f^+=\sum_{i=0}^k a_i f_i^+$. By the previous displayed formula, we get
\[
\mathfrak{E}_r^+(f^+)  = \sum_{i=0}^k a_i^2 \mathfrak{E}_r^+(f_i^+) \le \max_{0 \le i \le k} \mathfrak{E}_r^+(f_i^+).  
\]
For any $i \in \{0,\ldots,k\}$,
\begin{align*}
& \phantom{=} \phantom{=} \mathfrak{E}_r^+(f_i^+)\\
& \le  \frac{\Lip^{ 2 }(f_i^+)}{4} \int_M  \int_M  \left( \frac{1}{\mu(B_r^+(x))} 1_{B_r^+(x)}(y) + \frac{1}{\mu(B_r^+(y))} 1_{B_r^-(x)}(y)\right) \frac{\dist^2(x,y)}{r^2}  \di \mu(y)\di \mu(x)\\
& =  \frac{\Lip^{ 2 }(f_i^+)}{4} \int_M   \left[ \fint_{B_r^+(x)}\underbrace{\frac{\dist^2(x,y)}{r^2}}_{\le 1} \di \mu(y) +   \int_{B_r^-(x)}\underbrace{\frac{\dist^2(x,y)}{r^2} }_{\le \Lambda_F^2}\frac{\di \mu(y)}{\mu(B_r^+(y))} \right] \di \mu(y)\di \mu(x) \\
& \le \frac{\Lip^{ 2 }(f_i^+)}{4} \int_M  \bigg[ 1 +  \Lambda_F^2 \, (A_r^-)^*(x) \bigg]\di \mu(x) \\
& \le \frac{1}{4}\left( \max_{0 \le i \le k} \Lip^{ 2 }(f_i^+) \right)(1+\Lambda_F^2 \, \|(A_r^-)\|_\infty)\mu(M) \le \frac{1}{4}\left( \max_{0 \le i \le k} \Lip^{ 2 }(f_i^+) \right)(1+\Lambda_F^2 \, C)\mu(M) \, \cdot
\end{align*}
Call $\tilde{C}_k^+$ the previous right hand side. Then we get
\begin{equation*}
\tilde{\lambda}_{k,r} \le \max_{\substack{f^+ \in V^+\\\|f^+\|_2 = 1}} \mathfrak{E}_r^+(f^+) = \max_{0 \le i \le k} \mathfrak{E}_r^+(f_i^+) \le \tilde{C}_{k}^+.
\end{equation*}
By the first statement in Proposition \ref{prop:gather}, there exists a value $r_k \in (0,\bar{r}_k)$ such that $\tilde{C}_k^+< \min \sigma_{\mathrm{ess}}(-\tilde{\mathfrak{L}}_r^+)$ for any $r \in (0,r_k)$. Then the Fischer--Polyà minimum-maximum principle (see, e.g.,~\cite[p.12]{WeinsteinStenger}) implies that for such an $r$ the operator $-\tilde{\mathfrak{L}}_r^+$ admits $k+1$ eigenvalues $ \lambda_0(-\tilde{\mathfrak{L}}_r^+) \le \lambda_1(-\tilde{\mathfrak{L}}_r^+) \le  \ldots \le \lambda_k(-\tilde{\mathfrak{L}}_r^+)$ such that $\lambda_i(-\tilde{\mathfrak{L}}_r^+)=\tilde{\lambda}_{i,r}^+$ for any $i \in \{0,\ldots,k\}$. Proposition \ref{prop:gather} also shows that the kernel of $-\tilde{\mathfrak{L}}_r^+$ coincides with the one-dimensional vector space $W$ consisting of constant functions only, and that the bilinear form $\mathfrak{E}_r^+$ defines a scalar product on the $L^2$-orthogonal $W^\perp$. This implies $\lambda_0(-\tilde{\mathfrak{L}}_r^+)=0$, and since 
\[
\tilde{\lambda}_{1,r}^+ = \min_{f \in W^\perp \backslash \{0\}} \frac{\mathfrak{E}_r^+(f)}{\|f\|_2},
\]
it also yields that $\lambda_1(-\tilde{\mathfrak{L}}_r^+) = \tilde{\lambda}_{1,r}^+
    >
        0.$

To prove (2), set
\[
 \tilde{f}_i^- (y) \df \max \left( 1 - \frac{\dist(y,x_i)}{\bar{r}_k }, 0\right) \qquad \text{and} \qquad f_i^-(y) \df \frac{\tilde{f}_i^-(y)}{\|\tilde{f}_i^-\|_{2}}
\]
and proceed similarly as for (1). This gives the desired result for the operator $-\mathfrak{L}_r^-$.

To prove (3), consider the functions $f_1^{+}, \ldots, f_k^+$ as above. We act as above to show that, for any $x \in M$ and $r \in (0,r_0)$,
\begin{align*}
     \int_M  \tilde{a}_r(x,y) \frac{\dist^2(x,y)}{r^2}  \di \mu(y) 
    & \le  \frac{1}{2}\left( \int_M  \tilde{a}_r^+(x,y) \frac{\dist^2(x,y)}{r^2}  \di \mu(y) + \int_M  \tilde{a}_r^-(x,y) \frac{\dist^2(x,y)}{r^2}  \di \mu(y) \right)\\
    & \le \frac{1}{2}\left( 1+ \Lambda_F^2 (A_r^-)^*(x) + 1+ \Lambda_F^2 (A_r^+)^*(x)\right)\\
    & \le 1 + \Lambda_F^2 C.
\end{align*}
Therefore, for any $i \in \{1,\ldots,k\}$,
\begin{align*}
 \mathfrak{E}_r(f_i^+)
& \le  \frac{\Lip^{ 2 }(f_i^+)}{4} \int_M  \int_M  \tilde{a}_r(x,y) \frac{\dist^2(x,y)}{r^2}  \di \mu(y)\di \mu(x)\\
& \le \frac{1}{4}\left( \max_{0 \le i \le k} \Lip^{ 2 }(f_i^+) \right)(1+\Lambda_F^2 \, C)\mu(M)
\end{align*}
and we can conclude as before.
\end{proof}

Note that Theorem \ref{th:main2} is a direct corollary of Proposition \ref{th:generalexistence} because the required assumptions follows from compactness. Indeed, if $(M,F,\mu)$ is a compact measured Finsler manifold, then there exists $C> 0$ such that for all $p \in M$ and $r \in (0,1]$,
    \begin{align}
        \frac{1}{C}
    \leq
        \frac
        {\mu(B_r^+(p))}
        {\mu(B_r^-(p))}
    \leq
        C, \qquad \max\left(\frac{\mu(B_{2r}^+(x))}{\mu(B_r^+(x))}, \frac{\mu(B_{2r}^-(x))}{\mu(B_{r}^-(x))}\right) \le C.
    \end{align}
    Therefore,
    \begin{align*}
        (A_r^+)^*(p) & \le C \int_{B_r^+(p)} \frac{\di \mu(q)}{\mu(B_r^+(q))} \le C \frac{\mu(B_r^+(p))}{\inf_{q \in B_r^+(p)} \mu(B_r^+(q))}\, \cdot
    \end{align*}
For any $q \in B_r^+(p)$, 
\[
\frac{\mu(B_r^+(p))}{\mu(B_r^+(q))} \le \frac{\mu(B_{2r}^+(q))}{\mu(B_r^+(q))} \le C.
\]
Thus $(A_r^+)^*(p)\le C^2$. Similarly, $(A_r^-)^*(p)\le C^2$.

\section{Spectral results for $\tilde{\mathfrak{L}}$}

In this section, we derive spectral results for the limit linear operator $\tilde{\mathfrak{L}}$.

\subsection{General case}

Let us consider a fixed measured Finsler manifold $(M,F,\mu)$. We initiate the spectral analysis of its symmetrized $\AMV$ operator $\tilde{\mathfrak{L}}$ through a series of preliminary results.

\subsubsection{Limit energy}
Let us first introduce the energy naturally associated with $\tilde{\mathfrak{L}}$.

\begin{definition}
    For any $f, g \in \cC_c^\infty(M)$, define
\begin{equation}
    \mathfrak{E}(f,g)
:=
    \frac{1}{2}
    \int_{M}
        \fint_{\cB_1^{F+}(p)}
        (d_pf)(v)
        (d_pg)(v)
        \di\mu_p(v)
        \di\mu(p).
\end{equation}
\end{definition}

From the formula of Theorem \ref{th:main1}, it might not be obvious that $\mathfrak{E}$ is the energy associated with $\tilde{\mathfrak{L}}$, because direct integration by parts seems difficult. Instead, we use the approximating operators $\tilde{\mathfrak{L}}_r$ and pass to the limit thanks to the dominated convergence theorem.

\begin{prop}
\label{prop:laplacianSymmetricEnergy}
 For any $f, g \in \cC_c^\infty(M)$,
    \begin{equation}
        \left\langle 
            -
            \tilde{\mathfrak{L}}
            f,
            g
        \right\rangle_{L^2(M,\mu)}
    =
         \mathfrak{E}(f,g).
    \end{equation}
    In particular, $\tilde{\mathfrak{L}}$ is a symmetric non-negative operator.
\end{prop}
\begin{proof}
We know from Proposition \ref{eq:r-association} that for all $r>0$,
\begin{align}
    &-
        \int_M
            \tilde{\mathfrak{L}}_r
            f(p)
            g(p)
        \di \mu(p)
    =
    \mathfrak{E}_r(f,g) \\
    =&
    \frac{1}{8} \int_M \int_M  \sum_\pm \frac{1}{\mu(B_r^\pm(p))} \sum_{\pm} 1_{B_r^\pm(p)}(y) \left( \frac{\left(f(p)-f(y)\right)\left(g(p)-g(y)\right)}{r^2} \right) \di \mu(y) \di \mu(p).
\end{align}
    Since the supports of $f$ and $g$ are compact, and $f,g$ are smooth, there exist $C,L> 0$ such that for all $p, y \in M$,
    \begin{align}
        \left|
            f(y)
        -
            f(p)
        \right|
    \leq
        L\min\left\{
            \dist(p,y),
            \dist(y,p)
        \right\},
    \end{align}
    \begin{align}
        \frac{1}{C}
    \leq
        \frac
        {\mu(B_r^+(p))}
        {\mu(B_r^-(p))}
    \leq
        C.
    \end{align}
    Thus,
    \begin{align}
        &\int_M  \sum_\pm \frac{1}{\mu(B_r^\pm(p))} \sum_{\pm} 1_{B_r^\pm(p)}(y) \left( \frac{\left(f(p)-f(y)\right)\left(g(p)-g(y)\right)}{r^2} \right) \di \mu(y)\\
    \leq&
        L^2
        \int_M  \sum_\pm \frac{1}{\mu(B_r^\pm(p))} \sum_{\pm} 1_{B_r^\pm(p)}(y) \di \mu(y)\\
    \leq&
        \left(
            2+
            \sup_{p \in M}
            \frac
            {\mu(B_r^+(p))}
            {\mu(B_r^-(p))}
            +
            \sup_{p \in M}
            \frac
            {\mu(B_r^-(p))}
            {\mu(B_r^+(p))}
        \right)
    \leq
        2\left(
            1+C
        \right)
        L^2.
        \label{eq:uniformBoundForDominatedConvergence}
    \end{align}
    For each $p \in M$, we can use Propositions \ref{prop:1}, \ref{prop:2}, and equation \ref{eq:differenceOfMeasureBalls} to conclude

    \begin{align}
        &\frac{1}{\mu\left(B^{+}_r(p)\right)r^2}
        \int_{B^+_r(p)}
        \left(
                f(p)
            -
                f(y)
            \right)
            \left(
                g(p)
            -
                g(y)
            \right)
        \di \mu(y)\\
    =&
        \frac{1}{\mu\left(B^{+}_r(p)\right)r^2}
        \int_{\cB^{F+}_r(p)}
        \left(
                f(\exp_p(0))
            -
                f(\exp_p(v))
            \right)
            \left(
                g(\exp_p(0))
            -
                g(\exp_p( v))
            \right)
        h_p(v)
        \di \mu_p(v)\\
    =&
        \fint_{\cB^{F+}_1(p)}
            (d_pf)(v)
            (d_pg)(v)
            \di\mu_p(v)
        +
        O(r).
    \end{align}
    Similarly,
    \begin{align}
        \frac{1}{\mu\left(B^{-}_r(p)\right)r^2}
        \int_{B^-_r(p)}
        \left(
                f(p)
            -
                f(y)
            \right)
            \left(
                g(p)
            -
                g(y)
            \right)
        \di \mu(y)
    =
        \fint_{\mathcal{B}^{F+}_1(p)}
            (d_pf)(v)
            (d_pg)(v)
            \di\mu_p(v)
        +
        O(r).
    \end{align}
    Thus, we have the pointwise convergence
    \begin{equation}
        \frac{1}{\mu\left(B^{\mp}_r(p)\right)r^2}
        \int_{B^\pm_r(p)}
        \left(
                f(p)
            -
                f(y)
            \right)
            \left(
                g(p)
            -
                g(y)
            \right)
        \di \mu(y)
        \rightarrow
        \fint_{\mathcal{B}^{F+}_1(p)}
            (d_pf)(v)
            (d_pg)(v)
            \di\mu_p(v).
    \end{equation}
    Thus,
    \begin{align}
        &\lim_{r \rightarrow 0}
        \int_M  \sum_\pm \frac{1}{\mu(B_r^\pm(p))} \sum_{\pm} 1_{B_r^\pm(p)}(y) \left( \frac{\left(f(p)-f(y)\right)\left(g(p)-g(y)\right)}{r^2} \right) \di \mu(y)\\
    =&
        4
        \fint_{\cB^{F +}_1(p)}
            (d_pf)(v)
            (d_pg)(v)
            \di\mu_p(v).
    \end{align}
    Since $M$ is compact, $\mu$ has finite measure, using \eqref{eq:uniformBoundForDominatedConvergence}  can apply the dominated convergence theorem to obtain
    \begin{align}
        &\lim_{r \rightarrow 0}
        -
        \int_M
            \tilde{\mathfrak{L}}_r
            f(p)
            g(p)
        \di \mu(p)\\
    =&
        \lim_{r \rightarrow 0}
        \frac{1}{8}
        \int_M
            \int_M  \sum_\pm \frac{1}{\mu(B_r^\pm(p))} \sum_{\pm} 1_{B_r^\pm(p)}(y) \left( \frac{\left(f(p)-f(y)\right)\left(g(p)-g(y)\right)}{r^2} \right) \di \mu(y)
        \di \mu(p)\\
    =&
        \frac{1}{2}
        \int_M
        \fint_{\cB^{F+}_1(p)}
            (d_pf)(v)
            (d_pg)(v)
            \di\mu_p(v)
        \di\mu(p).
    \end{align}
    On the other hand $\tilde{\mathfrak{L}}_r
            f(p)
            g(p)$ has support contained in $\textup{supp}(g)$. The local uniform convergence from Theorem 1 becomes uniform. In particular, there exists $K>0$ such that
            \begin{align}
                \sup_{p \in \textup{supp}( g)}\left|\tilde{\mathfrak{L}}_rf(p)
            \right|
            \leq K.
            \end{align}
            Thus, we have the bound given by
            \begin{align}
                \left|\tilde{\mathfrak{L}}_rf(p)\right|
                \leq
                K
                \|g\|_{L^\infty(M)}
                1_{\textup{supp}(g)}(p).
            \end{align}
        The function $K
                \|g\|_{L^\infty(M)}
                1_{\textup{supp}(g)}(p)$ is integrable. We can then apply the dominated convergence theorem. This gives
    \begin{equation}
        \lim_{r \rightarrow 0}
        -
        \int_M
            \tilde{\mathfrak{L}}_r
            f(p)
            g(p)
        \di \mu(p)
    =
        -
        \int_M
            \tilde{\mathfrak{L}}
            f(p)
            g(p)
        \di \mu(p),
    \end{equation}
    finishing the proof.
\end{proof}

\subsubsection{Divergence form} Let us show that the symmetric AMV Laplacian may be written in divergence form. For this we introduce a natural ``gradient'' vector field.

\begin{definition}
    For any $f \in \cC^\infty(M)$ and $p \in M$, set
\begin{equation}
    V_f(p)
:=
\frac{1}{2}
\fint_{\mathcal{B}_1^{F+}(p)}
        v
        \left(
        d_p
        f
        \right)
        (v)
        \di
        \mu_p(v).
\end{equation}
\end{definition}

Note that, in the local frame $(\frac{\partial}{\partial x^{i}})$ induced by a local chart $(U,\varphi)$, the $i$-th coordinate of this vector field at $p \in U$ is given by
\begin{align}
    V_f^{i}(p)
    =&
    \frac{1}{2}
    \fint_{\mathfrak{B}^{\varphi+}_1(p)}
        \xi_i
        (d_pf)(\xi)
        \di \xi.
\end{align}

\begin{prop}
\label{prop:divergenceAndLaplacian}
    For any $f \in \cC_c^\infty(M)$,
    \begin{equation}
        \textup{div}_{\mu}
        \left(
            V_f
        \right)
    =
        \tilde{\mathfrak{L}}
        f
    .
    \end{equation}
\end{prop}
\begin{proof}
For any $1$-form $\alpha$ on $M$, and any $p \in M$, we have
\begin{equation}
\label{eq:1FormAppliedToVector}
    \alpha_p
    \left(
        \fint_{B_1^{F+}(p)}
        v
        \left(
        d_p
        f
        \right)
        (v)
        \di
        \mu_p(v)
    \right)
    =
    \fint_{B_1^{F+}(p)}
        \alpha_p
        \left(
        v
        \right)
        \left(
        d_p
        f
        \right)
        (v)
        \di
        \mu_p(v)
\end{equation}
    Consider $g \in C_c^\infty(M)$. Then 
    \begin{align}
        \int_{M}
            \textup{div}
            \left(
                V_f
            \right)
            (p)
            g(p)
        d\mu(p)
    =&
        -
        \int_{M}
            \left(
            d_p
            \varphi
            \right)
            \left(
                V_f
            \right)
            \di\mu(p)\\
    =&
        -\frac{1}{2}
        \int_{M}
            \left(
            d_p
            g
            \right)
            \left(
                \fint_{B_1^{F+}(p)}
                    v
                    \left(
                    d_p
                    f
                    \right)
                    (v)
                    \di
                    \mu_p(v)
            \right)
            \di\mu(p)\\
    =&
        -\frac{1}{2}
        \int_{M}
                \fint_{B_1^{F+}(p)}
                    \left(
                    d_p
                    g
                    \right)(v)
                    \left(
                    d_p
                    f
                    \right)
                    (v)
                    \di
                    \mu_p(v)
            \di\mu(p)\\
    =&
        \int_{M}
            \tilde{\mathfrak{L}}
            f(p)
            g(p)
        \di\mu(p),
    \end{align}
    where we used Proposition \ref{prop:laplacianSymmetricEnergy} in the last equality. Since this is true for any $g \in \cC_c^\infty(M)$, we obtain the desired pointwise equality.
\end{proof}

\subsubsection{Existence of the spectrum} Let us briefly justify that the spectrum of $-\tilde{\mathfrak{L}}$ reduces to an unbounded sequence of non-negative numbers.

\begin{prop}
\label{prop:discreteSpectrum}
    The symmetric AMV Laplacian $-\tilde{\mathcal{L}}$ is an elliptic operator, and it has a discrete spectrum $0=\lambda_0\leq \lambda_1\leq \cdots \leq \lambda_i \rightarrow \infty$. 
\end{prop}
\begin{proof}
First, note that the principal symbol of $\tilde{\mathfrak{L}}$ is given by 
\begin{align}
\label{eq:symbolOfLaplacian1.0}
    (\sigma_F)_p(\omega,\omega)
=
    \frac{1}{2}
    \fint_{\cB_1^{F+}(p)}
        \left(
            \omega
            \left(
                v
            \right)
        \right)^2
        \di \mu_p(v)
\end{align}
for any $p \in M$ and $\omega \in T^*M\backslash \{0\}$.  Secondly, given $p \in M$ and $\omega \in T_p^*M \backslash \{0\}$, we know that there exists $v_\omega \in T_pM$ such that $\omega(v_\omega) > 0$. Furthermore, since $0$ is in the interior of $\mathfrak{B}_1^{F+}(p)$, up to rescaling, we may choose $v_\omega \in \mathfrak{B}_1^{F+}(p)$. By continuity of $\omega$, there exists an open neighborhood $V \subset \mathfrak{B}_1^F(x)$ of $v_\xi$ such that $\omega(v) > 0$ for any $v \in V$. Thus
    \begin{align}
        (\sigma_F)_p(\omega,\omega)
    \geq
        \frac{1}{2 \mathcal{L}^m(\mathfrak{B}_1^{\varphi+}(p))}
    \int_{V}
        \left(
            \omega
            \left(
                v
            \right)
        \right)^2
        \di \mathcal{L}^m(v)
    >
        0.
    \end{align}
    This shows the operator is elliptic. Since the operator is elliptic on a compact manifold, then it has a discrete spectrum (see for example \cite{ellipticOperatorsOnManifolds}).
\end{proof}

\subsection{Randers spaces}

\subsubsection{Navigation data} We can view Randers balls as translations of  balls for some Riemannian metric $g_F$ by some vector field $X_F$. This is described in the next result.

\begin{prop}
\label{prop:FinslerRandersTranslation}
    Let $g$ be a Riemannian metric on $M$ and $\alpha$ a $1$-form such that $\alpha_p(v)^2 < g_p(v,v)$. If $F(p,v) = \sqrt{g_p(v,v)}+\alpha_p(v)$, then there exists a vector field $X_F$ and a Riemannian metric $g_F$ such that
    \begin{equation}
        F(p,v) = 1
        \quad
        \Leftrightarrow
        \quad
        (g_F)_p(v+X_F,v+X_F) = 1.
    \end{equation}
    Furthermore
    \begin{equation}
        (g_F)_p(v,w)
    :=
        \frac{1}{1+\alpha_p(X_F)}
        \left(
            g_p(v,w)
        -
        \alpha_p(v)
        \alpha_p(w)
        \right).
    \end{equation}
    and
    \begin{equation}
        (g_F)_p(X_F,X_F) < 1.
    \end{equation}
\end{prop}
\begin{proof}
    Consider $X$ a vector field such that $g_p(X,v) = \alpha_p(v)$. Define the metric given by
    \begin{equation}
        (\tilde{g}_F)_p(v,w) 
    =
        g_p(v,w)
        -
        \alpha_p(v)
        \alpha_p(w).
    \end{equation}
    The condition $\alpha_p(v)^2 < g_p(v,v)$ implies that $g_F$ is a Riemannian metric. Thus, there exists a vector field $X_F$ such that
    \begin{equation}
        (\tilde{g}_F)_p(X_F,v)
    =
        \alpha_p(v).
    \end{equation}
    Furthermore define
    \begin{equation}
        (g_F)_p(v,w)
    :=
        \frac{1}{1+(\tilde{g}_F)_p(X_F,X_F)}
        \left(
            \tilde{g}_F
        \right)_p(v,w)
    =
        \frac{1}{1+\alpha(X_F)}
        \left(
            g_p(v,w)
        -
        \alpha_p(v)
        \alpha_p(w)
        \right).
    \end{equation}

    Let $v \in T_pM$, then
    \begin{align}
        F(p,v) = 1
    &\Leftrightarrow
        g_p(v,v)
        =
        1-2\alpha_p(v)+\alpha_p(v)^2
     \Leftrightarrow
        \left(\tilde{g}_F\right)_p(v,v)
        +2\left(\tilde{g}_F\right)_p(v,X_F)
        =
        1\\
    &\Leftrightarrow
        \left(\tilde{g}_F\right)_p(v+X_F,v+X_F)
        -\left(\tilde{g}_F\right)_p(X_F,X_F)
        =
        1\\
    &\Leftrightarrow
        \left(g_F\right)_p(v+X_F,v+X_F)
        =1.
    \end{align}
    Finally,
    \begin{equation}
        (g_F)_p(v,v)
        \leq
        \frac{1}{1+(\tilde{g}_F)_p(X_F,X_F)}
        (\tilde{g}_f)_p(X_F,X_F)
        \leq
        1,
    \end{equation}
    finishing the proof.
\end{proof}

\begin{corollary}
\label{cor:ballsAreTranslations}
    Let $g$ be a Riemannian metric on $M$ and $\alpha$ a $1$-form such that $\alpha_p(v)^2 < g_p(v,v)$ and $F(p,v) = \sqrt{g_p(v,v)}+\alpha_p(v)$. Then
    \begin{equation}
        \mathcal{B}_1^{F+}(p)
    =
        \mathcal{B}_1^{g_F}(p)
        +
        X_F(p).
    \end{equation}
\end{corollary}
\begin{proof}
        Consider $w \in \mathcal{B}^{F+}_1(p)$. Let $v,\eta \in \mathcal{S}^f_1(p)$ be points such that the curve $\gamma(t) = v + (1-t)\eta$ has one point such that $w = \gamma(t_0)$, (this is possible since the balls $\mathcal{B}^{F+}_1(p)$ are convex).

        By Proposition \ref{prop:FinslerRandersTranslation}, then $v+X_F(p) \in \mathcal{S}_1^{g_F}(x)$ and $\eta + X_F(p) \in \mathcal{S}_1^{g_F}(p)$. Since $\overline{\mathcal{B}_1^{F+}(p)}$ is convex, the curve $\tilde{\gamma}(t) = v+ (1-t)\eta + X_F(p)$ is contained in $\overline{\mathcal{B}_1^{F+}(p)}$ and by strict convexity of the balls $\tilde{\gamma}\left(\left(0,1\right)\right) \subset \mathcal{B}_1^{F+}(p)$. Thus, $\tilde{\gamma}(t_0) \in \mathcal{B}^{F+}_1(p)$ and $w = X_F + \tilde{\gamma}(t_0)$. This shows the equality.
\end{proof}

\begin{corollary}
\label{cor:busemannHausdorffIsRiemann}
     Let $(M, F)$ be a Randers Finsler structure with associated metric and vector field $g_F$ and $X_F$ from Proposition \ref{prop:FinslerRandersTranslation}. We have $\mu_{BH} = \vol_{g_F}$, where $\vol_{g_F}$ is the volume measure induced by the Riemannian metric $g_F$ and $\mu_{BH}$ is the Busemann-Hausdorff measure, .
\end{corollary}
\begin{proof}
    By Corollary \ref{cor:ballsAreTranslations}, we have for all $p \in M$
    \begin{align}
        \left(\vol_{g_F}\right)_p\left(\mathcal{B}_1^{F+}(p)\right)
    =
        \left(\vol_{g_F}\right)_p
        \left(
        \mathcal{B}_1^{g_F}(p)
        +
        X_F(p)
        \right)
    =
        \left(\vol_{g_F}\right)_p
        \left(
        \mathcal{B}_1^{g_F}(p)
        \right)
    =
        1.
    \end{align}
    Since $\mu_{BH}$ is the unique smooth measure that assigns volume $1$ to all unit tangent balls, we conclude $\mu_{BH} = \vol_{g_F}$
\end{proof}

\subsubsection{Spectral properties of AMV Laplacian on Randers spaces}

Consider a Randers Finsler structure on the spher $\left(\mathbb{S}^2, F\right)$. By Proposition \ref{prop:FinslerRandersTranslation}, there exists an associated Riemannian metric $g_F$ and vector field $X_F$ on $\mathbb{S}^2$ such that
\begin{equation}
    F(p,\eta) = 1
    \quad
    \Leftrightarrow
    \quad
    (g_F)_p(\eta + X_F, \eta + X_F)
    =
    1,
    \quad
    (g_F)_p(X_F, X_F) \leq 1.
\end{equation}

\begin{prop}
        Let $(M, F)$ be a Randers Finsler structure with associated metric and vector field $g_F$ and $X_F$ from Proposition \ref{prop:FinslerRandersTranslation}. If $\tilde{\mathcal{L}}$ is the SAMV Laplacian associated with the Busemann-Hausdorff measure $\mu_{BH}$, then
    \begin{align}
        \tilde{\mathfrak{L}}
        \left(
            f
        \right)
    =
        c_m
        \Delta_{g_F}
        f
        +
        \frac{1}{2}
        \textup{div}_{\vol_{g_F}}
        \left(
            \left(
                X_F
                \cdot
                f
            \right)
            X_F
        \right)
    \end{align}
\end{prop}
\begin{proof}
    By Proposition \ref{prop:divergenceAndLaplacian}, we have
    \begin{align}
        \tilde{\mathfrak{L}}(f)
    =
        \textup{div}_{\mu_{BH}}(V_f),
    \end{align}
    where
    \begin{align}
        V_f(p)
=
\frac{1}{2}
\fint_{\mathcal{B}_1^{F+}(p)}
        v
        \left(
        d_p
        f
        \right)
        (v)
        \di
        \mu_p(v).
    \end{align}
     By Corollary \ref{cor:busemannHausdorffIsRiemann}, we have $\mu_{BH} = \vol_{g_F}$. By Corollary \ref{cor:ballsAreTranslations}, we have
    \begin{align}
        \fint_{\cB_1^{F+}(p)}
        v(d_pf)(v)
        (\di\mu_{BH})_p(v)
    =&
        \fint_{\cB_1^{g_F}(p)}
        (v-X_F)(d_pf)(v - X_F)
        (\di\vol_{g_F})_p(v)\\
    =&  
        \fint_{\cB_1^{g_F}(p)}
        \left(
        v(d_pf)(v)
        +
        X_F(d_pf)(X_F)
        \right)
        (\di\vol_{g_F})_p(v),
        \label{eq:usefulEquality}
    \end{align}
    where $\mathcal{B}^{g_F}_1(p)$ is the Riemannian ball, thus \begin{align}\fint_{\cB_1^{g_F}(p)}X_F (d_pf)(v)(\di \vol_{g_F})_p(v) &= 0,\\
    \fint_{\cB_1^{g_F}(p)}v (d_pf)(X_F)(\di \vol_{g_F})_p(v) &= 0.
    \end{align}
    Furthermore, we notice
    \begin{align}
        \frac{1}{2}
        \fint_{\cB_1^{g_F}(p)}
        v(d_pf)(v)
        \di \vol (v)
    =
        c_m
        \nabla_{g_F} f(p),
    \end{align}
    where $c_m = 1/[2(m+2)]$. Thus,
    \begin{align}
        V_f(p)
    =
        c_m \nabla_{g_F}f(p)
        +
        \frac{1}{2}
        \left((d_pf)X_F\right)
        X_F.
    \end{align}
    So we conclude
    \begin{align}
        \tilde{\mathfrak{L}}(f)
    =&
        \textup{div}_{\mu_{BH}}(V_f)
    =
        \textup{div}_{\vol_{g_F}}(c_m \nabla_{g_F} f + 
        \frac{1}{2}\left(X_F\cdot f\right)
        X_F)\\
    =&
        c_m
        \Delta_{g_F}
        f
        +
        \frac{1}{2}
        \textup{div}_{\vol_{g_F}}
        \left(
            \left(
                X_F
                \cdot
                f
            \right)
            X_F
        \right).
    \end{align}

\end{proof}

\begin{prop}
\label{prop:boundForRanders}
    Given a Randers Finsler structure on a compact manifold $\left(M, F\right)$, then, if $\tilde{\mathfrak{L}}$ is the SAMV Laplacian associated with the Busemann-Hausdorff measure $\mu_{\textup{BH}}$, then we have
    \begin{equation}
        \lambda_1
        \left(
            -\tilde{\mathfrak{L}}
        \right)
        \leq
        \left(
            c_m+\frac{1}{2}
        \right)
        \lambda_1
        \left(
            -\Delta_{g_F}
        \right),
    \end{equation}  
    where $c_m = \frac{1}{2(m+2)}$ and $g_F$ is the associated metric from Proposition \ref{prop:FinslerRandersTranslation}.
\end{prop}
\begin{proof}
    Associated with our Finsler structure, there exists a Riemannian metric $g_F$ and a vector field $X_F$ that satisfy the Proposition \ref{prop:FinslerRandersTranslation}.
    By Corollary \ref{cor:busemannHausdorffIsRiemann}, we have $\mu_{\textup{BH}} = \vol_{g_F}$. By Corollary \ref{cor:ballsAreTranslations}, we have
    \begin{align}
        \fint_{\cB_1^{F+}(p)}
        (d_pf)(v)^2
        (\di\mu_{BH})_p(v)
    =&
        \fint_{\cB_1^{g_F}(p)}
        (d_pf)(v - X_F)^2
        (\di\vol_{g_F})_p(v)\\
    =&  
        \fint_{\cB_1^{g_F}(p)}
        \left(
        (d_pf)(v)^2
        +
        (d_pf)(X_F)^2
        \right)
        (\di\vol_{g_F})_p(v).
        \label{eq:usefulEquality}
    \end{align}
    Since $(g_F)(X_F, X_F) \leq 1$ we have that
    \begin{equation}
        (d_pf)(X_F)^2
    \leq
        (g_F)_p\left(
            \nabla_{g_F}
            f(p),
            \nabla_{g_F}
            f(p)
        \right).
    \end{equation}

    On the other hand we have
    \begin{equation}
        \fint_{\cB_1^{g_F}(p)}
        (d_pf)(v)^2
        (\di\vol_{g_F})_p(v)
        =
        2
        c_m
        (g_F)_p
        \left(
            \nabla_{g_F}
            f(p),
            \nabla_{g_F}
            f(p)
        \right).
    \end{equation}
    Thus, we have
    \begin{equation}
        \fint_{\cB_1^{F+}(p)}
        (d_pf)(v)^2
        (\di\mu_{BH})_p(v)
        \leq
        \left(
            1+2c_m
        \right)
        (g_F)_p
        \left(
    	    \nabla_{g_F}
            f(p)
            ,
            \nabla_{g_F}
            f(p)
        \right).
    \end{equation}
    This implies that for any function such that $\int_{\mathbb{S}^2}f(p)\di\mu(p) = 0$, which is an admissible function to test function for $\lambda_1\left(-\tilde{\mathfrak{L}}\right)$, (since the constants have eigenvalue zero), we have
    \begin{align}
        \lambda_1\left(-\tilde{\mathfrak{L}}\right)
        \leq&
        \frac{\mathfrak{E}(f,f)}
        {\|f\|_{L^2(M,\mu_{BH})}^2}
        =
        \frac{1}{2}
        \frac{\int_M\fint_{\cB_1^{F+}(p)}
        (d_pf)(v)^2
        (\di\mu_{BH})_p(v)
        \di\mu_{BH}(p)}
        {\|f\|_{L^2(M,\mu_{BH})}^2}\\
        =&
        \frac{1}{2}
        \frac{\int_M\left(
            1+2c_m
        \right)
        (g_F)_p
        \left(
    	    \nabla_{g_F}
            f(p)
            ,
            \nabla_{g_F}
            f(p)
        \right)
        \di\mu_{BH}(p)}
        {\|f\|_{L^2(M,\mu_{BH})}^2}\\
        =&
        \left(
            \frac{1}{2}+c_m
        \right)
        \frac{\int_M
        g_F
        \left(
    	    \nabla_{g_F}
            f(p)
            ,
            \nabla_{g_F}
            f(p)
        \right)
        \di\vol_{g_F}(p)}
        {\|f\|_{L^2(M,\vol_{g_F})}^2}.
    \end{align}
    By choosing $f$ such that $\frac{\int_M
        g_F
        \left(
    	    \nabla_{g_F}
            f(p)
            ,
            \nabla_{g_F}
            f(p)
        \right)
        \di\vol_{g_F}(p)}
        {\|f\|_{L^2(M,\vol_{g_F})}^2} = \lambda_1\left(-\Delta_{g_F}\right)$, where $\Delta_{g_F}$ is the Laplace Beltrami operator associated with $g_F$, we conclude the proof.
\end{proof}

\begin{corollary}
    Given a Randers Finsler structure $\left(\mathbb{S}^2, F\right)$, then, if $\tilde{\mathfrak{L}}$ is the SAMV Laplacian associated with the Busemann-Hausdorff measure $\mu_{BH}$, then
    \begin{align}
        \mu_{BH}\left(\mathbb{S}^2\right)
        \lambda_1\left(
            -\tilde{\mathfrak{L}}
        \right)
        \leq
        \left(
            c_2 + \frac{1}{2}
        \right)
        8\pi,
    \end{align} 
    where $c_2 = \frac{1}{8}$ and $g_F$ is the associated metric from Proposition \ref{prop:FinslerRandersTranslation}.
\end{corollary}
\begin{proof}
    By corollary \ref{cor:busemannHausdorffIsRiemann}, $\mu_{BH} = \vol_g$. By Proposition \ref{prop:boundForRanders} and Hersch's Theorem, we have
    \begin{align}
        \mu_{BH}\left(\mathbb{S}^2\right)
        \lambda_1\left(
            -\tilde{\mathfrak{L}}
        \right)
    \leq
        \vol_{g_F}\left(\mathbb{S}^2\right)
        \lambda_1\left(
            -\Delta_{g_F}
        \right)
        \left(
            c_2+\frac{1}{2}
        \right)
    \leq
        \left(
            c_2+\frac{1}{2}   
        \right)
        8
        \pi
    =
        \left(
            c_2+\frac{1}{2}    
        \right)
        8
        \pi.
    \end{align} 
\end{proof}

We can actually obtain a better bound by applying Hersch's proof and some further calculations.

\begin{prop}
    Given a Randers Finsler structure $\left(\mathbb{S}^2, F\right)$, then, if $\tilde{\mathfrak{L}}$ is the SAMV Laplacian associated with the Busemann-Hausdorff measure $\mu_{BH}$, then
    \begin{equation}
        \mu_{BH}\left(
            \mathbb{S}^2
        \right)
        \lambda_1\left(
            -\tilde{\mathfrak{L}}
        \right)
    \leq
        \left(
            c_2+ \frac{1}{4}
        \right)8\pi.
    \end{equation}
\end{prop}
\begin{proof}
    Let $g_{\mathbb{S}^2}$ be the round metric on $\mathbb{S}^2$. By Proposition \ref{prop:FinslerRandersTranslation}, there exist $g_F$ Riemannian metric, and vector field $X_F$ satisfying $g_F(X_F,X_F)<1$, such that the hypothesis of the proposition are satisfied.

    Let $\pi_i : \mathbb{S}^2 \rightarrow \mathbb{R}$ be the $i$-th coordinate function. We start by using Hersch's Lemma (\cite[Lemma 1.1]{Hersch1970}), to find a conformal transformation $\Phi : \mathbb{S}^2 \rightarrow \mathbb{S}^2$ such that
    \begin{equation}
        \Phi^*g_{\mathbb{S}^2}
    =
        e^u
        g_F,
    \quad
        \int_{\mathbb{S}^2}
            \Phi_i(p)
            \di \vol_{g_F}(p)
        =
        0
    \quad
        \forall
        i = 1,2,3,
    \end{equation}
    where $\Phi_i:= \pi_i\circ \Phi$. Since the average of the $\Phi_i$ is equal to zero, these are admissible functions to test $\lambda_1\left(-\tilde{\mathfrak{L}}\right)$. In fact we have
    \begin{align}
        &\lambda_1\left(
            -\tilde{\mathfrak{L}}
        \right)
        \left(
            \int_{\mathbb{S}^2}
                \Phi_i^2(p)
                \di \mu_{BH}(p)
        \right)\\
    \leq&
        \int_M
        \left(
            c_2
            \left(g_F\right)_p
            \left(
                \nabla_{g_F}
                \Phi_i,
                \nabla_{g_F}
                \Phi_i
            \right)
            +
            \frac{1}{2}
            \left(
                d_p
                \Phi_i
            \right)
            (X_F)^2
        \right)
        \di \mu_{BH}(x)\\
    =&
        \int_M
        \left(
            c_2
            \left(g_F\right)_p
            \left(
                \nabla_{g_F}
                \Phi_i,
                \nabla_{g_F}
                \Phi_i
            \right)
            +
            \frac{1}{2}
            \left(
                d_p
                \Phi_i
            \right)
            (X_F)^2
        \right)
        \di \vol_{g_F}(x)
    \end{align}     
    Notice that by the conformal change of coordinates, we have
    \begin{align}
    \label{eq:ineqForRandersHersch}
        \int_M
            \left(g_F\right)_p
            \left(
                \nabla_{g_F}
                \Phi_i,
                \nabla_{g_F}
                \Phi_i
            \right)
            \di
            \vol_{g_F}(x)
    =
        \int_M
            \left(g_{\mathbb{S}^2}\right)_p
            \left(
                \nabla_{g_{\mathbb{S}^2}}
                \pi_i,
                \nabla_{g_{\mathbb{S}^2}}
                \pi_i
            \right)
            \di
            \vol_{g_{\mathbb{S}^2}}(p)
    \end{align}
    Since $-\Delta_{g_{\mathbb{S}^2}}\pi_i = 2\pi_i$, we have
    \begin{align}
        \int_M
            \left(g_F\right)_p
            \left(
                \nabla_{g_F}
                \Phi_i,
                \nabla_{g_F}
                \Phi_i
            \right)
            \di
            \vol_{g_F}(p)
    =
        2
        \int_M
            \pi_i(p)^2
            \di
            \vol_{g_{\mathbb{S}^2}}(p)
    \end{align}
    Notice also that since $\sum_{i=1}^3\Phi_i(p)^2 = 1$ and $\sum_{i=1}^3\pi_i(p)^2 = 1$, summing all three inequalities \ref{eq:ineqForRandersHersch} we get
    \begin{align}
        \lambda_1\left(
            -\tilde{\mathfrak{L}}
        \right)
        \mu_{BH}
        \left(
            \mathbb{S}^2
        \right)
    =&
        \lambda_1\left(
            -\tilde{\mathfrak{L}}
        \right)
        \left(
            \sum_{i=1}^3
            \int_{\mathbb{S}^2}
                \Phi_i^2(p)
                \di \mu_{BH}(p)
        \right)\\
    \leq&
        \sum_{i=1}^3
        \int_M
        \left(
            C_2
            \left(g_F\right)_p
            \left(
                \nabla_{g_F}
                \Phi_i,
                \nabla_{g_F}
                \Phi_i
            \right)
            +
            \frac{1}{2}
            \left(
                d_p
                \Phi_i
            \right)
            (X_F)^2
        \right)
        \di \vol_{g_F}(p)\\
    =&
            2
            c_2
        \int_M
            \sum_{i=1}^3
            \pi_i(p)^2
            \di
            \vol_{g_{\mathbb{S}^2}}(p)
            +
            \frac{1}{2}
            \sum_{i=1}^3
            \int_{M}
            \left(
                d_p
                \Phi_i
            \right)
            (X_F)^2
            \di \vol_{g_F}(p)\\
    =&
        8\pi c_2
        +
        \frac{1}{2}
        \sum_{i=1}^3
            \int_{M}
            \left(
                d_p
                \Phi_i
            \right)
            (X_F)^2
            \di \vol_{g_F}(p)
    \end{align} 
    To calculate the other term, first notice that
    \begin{align}
        (g_F)_p(X_F,X_F) < 1
        \quad
        \Leftrightarrow
        \quad
        \left(
            g_{\mathbb{S}^2}
        \right)_{\Phi(p)}
        \left(
            (d\Phi)X_F,
            (d\Phi)X_F
        \right)
        <
        e^{u(p)}.
    \end{align}
    In particular we can write $(d\Phi)_pX_F = \sum_{i=1}a_i(p)e_i$ where $\sum_{i=1}^3a_i^2(p) = \left(
            g_{\mathbb{S}^2}
        \right)_{\Phi(p)}
        \left(
            (d\Phi)X_F,
            (d\Phi)X_F
        \right) < e^{u(p)}$.

    We then have
    \begin{align}
        \sum_{i=1}^3
            \int_{M}
            \left(
                d_p
                \Phi_i
            \right)
            (X_F)^2
            \di \vol_{g_F}(p)
    =&
        \sum_{i=1}^3
            \int_{M}
            \left(
                d_p
                \Phi_i
            \right)
            (X_F)^2
            \di \vol_{g_F}(p)\\
    =&
        \sum_{i=1}^3
            \int_{M}
            (d_p\pi_i)_{\Phi(p)}\left(
            (d\Phi)(X_F)
            \right)^2
            \di \vol_{g_F}(p)\\
    =&
        \sum_{i=1}^3
            \int_{M}
            (d_p\pi_i)_{\Phi(p)}\left(
            \sum_{j=1}
            a_j(p)e_j
            \right)^2
            \di \vol_{g_F}(p)\\
    =&
        \sum_{i=1}^3
            \int_{M}
            a_i(p)^2
            \di \vol_{g_F}(p)\\
    =&
            \int_{M}
            \sum_{i=1}^3
            a_i(p)^2
            e^{-u(p)}
            \di \vol_{\Phi^*g_{\mathbb{S}^2}}(p)\\
    <&
        \int_{M}
            1
            \di \vol_{\Phi^*g_{\mathbb{S}^2}}(p)
    =
        \int_{M}
            1
            \di \vol_{g_{\mathbb{S}^2}}(p)
    =
        4\pi,
    \end{align}
    which concludes the proof.
\end{proof}

\begin{prop}
    Given the round sphere metric $\left(\mathbb{S}^2,g_{\mathbb{S}^2}\right)$, there exists a Finsler structure $F$ such that $g_{F} = g_{ \mathbb{
S}^2}$, and the SAMV Laplacian $\tilde{\mathcal{L}}$ associated with the Busemann-Hausdorff measure satisfies
    \begin{equation}
        \lambda_1\left(
            -\tilde{\mathcal{L}}
        \right)
        \mu_{BH}
        \left(
            \mathbb{S}^2
        \right)
        >
        c_2 \lambda_1\left(
            -\Delta_{g_{\mathbb{S}^2}}
        \right)
        \vol_{g_{\mathbb{S}^2}}
        (\mathbb{S}^2)
        =c_28\pi
    \end{equation}  
\end{prop}
\begin{proof}

    The eigenspace of $\lambda_1\left(-\Delta_{\mathbb{S}^2}\right)$ is generated by the eigenfunctions $f_i(z):=\langle z, e_i \rangle$. Consider a smooth vector field $X$ such that 
    \begin{equation}
        X (0,0,1) = \left(\frac{1}{2},0,0\right),
        \,
        X(0,1,0) = \left(0,0,\frac{1}{2}\right),
        \,
        X(0,0,-1) = \left(0,\frac{1}{2},0\right),
        \,
        g_{\mathbb{S}^2}
        \left(
            X,
            X
        \right)
        <
        1.
    \end{equation}
    If $f_{(a,b,c)} = af_1 + bf_2 + cf_3$, if $(d_pf)(X) = 0$ for all $x \in \mathbb{S}^2$, we must have
    \begin{equation}
        (d_{(0,0,1)}f)(X)
        =
        0
        \Rightarrow
        a(d_{(0,0,1)}f_1)(e_1)
        +
        b(d_{(0,0,1)}f_2)(e_1)
        +
        c(d_{(0,0,1)}f_3)(e_1)
        =
        0
        \Rightarrow
        a = 0.
    \end{equation}
    Similarly $(d_{(0,1,0)}f)(X) = 0$  then $c = 0$ and $(d_{(1,0,0)}f)(X) = 0$ implies $b = 0$. Thus for any non zero $f = af_1+bf_2+cf_3$ we must have
    \begin{equation}
        (d_pf)(X)\neq 0
    \end{equation}
    for some $p \in M$, and since these functions are smooth, this implies
    \begin{equation}
    \label{eq:vectorPositiveOnEigenfunctions}
        \int_{\mathbb{S}^2}
        (d_pf)(X)^2
        \di\vol_{g_{\mathbb{S}^2}}(x)
        > 0.
    \end{equation}

    Since $g_{\mathbb{S}^2}(X,X) < 1$, we can define a Finsler structure such that
    \begin{equation}
        F(p,\eta) = 1
        \quad
        \Leftrightarrow
        \quad
        (g_{\mathbb{S}^2})_p
        \left(
            \eta + X,
            \eta + X
        \right)
        =
        1.
    \end{equation}
    By Corollary \ref{cor:busemannHausdorffIsRiemann}, we have $\mu_{BH} = \vol_{g_\mathbb{S}^2}$. Furthermore, since $\mathbb{S}^2$ is compact, by Proposition \ref{prop:discreteSpectrum}, $\lambda_1\left(-\tilde{\mathcal{L}}\right)$ is attained by an $L^2(M,\vol_{g_{\mathbb{S}^2}})$ eigenfunction $f_{\tilde{\mathcal{L}}}$. Since $\mathbb{S}^2$ is connected, this functions satisfies $\int_{M}f_{\tilde{\mathcal{L}}} \di\vol_g = 0$. By equation \eqref{eq:usefulEquality}, we have
    \begin{align}
        \frac{\fint_{\cB_1^{F+}(p)}
        (d_pf_{\tilde{\mathcal{L}}})(v)^2
        (\di\mu_{BH})_p(v)}
        {\left\|f_{\tilde{\mathcal{L}}}\right\|_{L^2(\mathbb{S}^2, \vol_{g_{\mathbb{S}^2}})}}
    =&
        \fint_{\cB_1^{g_{\mathbb{S}^2}}(p)}
        (d_pf_{\tilde{\mathcal{L}}})(v - X)^2
        (\di\vol_{g_{\mathbb{S}^2}})_p(v)\\
    =&  
        \fint_{\cB_1^{g_{\mathbb{S}^2}}(p)}
        \left(
        (d_pf_{\tilde{\mathcal{L}}})(v)^2
        +
        (d_pf_{\tilde{\mathcal{L}}})(X)^2
        \right)
        (\di\vol_{g_{\mathbb{S}^2}})_p(v)\\
    =&
        c_2
        \left(g_{\mathbb{S}^2}\right)_p\left(
            \nabla_{g_{\mathbb{S}^2}}
            f_{\tilde{\mathcal{L}}},
            \nabla_{g_{\mathbb{S}^2}}
            f_{\tilde{\mathcal{L}}}
        \right)
        +
        \fint_{\cB_1^{g_{\mathbb{S}^2}}(p)}
        (d_pf_{\tilde{\mathcal{L}}})(X)^2
        (\di\vol_{g_{\mathbb{S}^2}})_p(v).
    \end{align}

    If $f_{\tilde{\mathcal{L}}}$ is an eigenfunction of $-\Delta_{g_{\mathbb{S}^2}}$ with eigenvalue $\lambda_1\left(-\Delta_{g_{\mathbb{S}^2}}\right)$, then by \eqref{eq:vectorPositiveOnEigenfunctions}, we have
    \begin{align}
        \frac{\int_M\fint_{\cB_1^{F+}(p)}
        (d_pf_{\tilde{\mathcal{L}}})(v)^2
        (\di\mu_{BH})_p(v)
        \di\mu_{BH}(p)
        }{\left\|f_{\tilde{\mathcal{L}}}\right\|_{L^2(\mathbb{S}^2, \vol_{g_{\mathbb{S}^2}})}}
        >&
        \int_M
        \left(g_{\mathbb{S}^2}\right)_p\left(
            \nabla_{g_{\mathbb{S}^2}}
            f_{\tilde{\mathcal{L}}},
            \nabla_{g_{\mathbb{S}^2}}
            f_{\tilde{\mathcal{L}}}
        \right)
        \di \vol_{g_{\mathbb{S}^2}}(p)\\
        =&
        \lambda_1\left(-\Delta_{g_{\mathbb{S}^2}}\right)
    \end{align}
    On the other hand if $f_{\tilde{\mathcal{L}}}$ is not an eigenfunction of $-\Delta_{g_{\mathbb{S}^2}}$ with eigenvalue $\lambda_1\left(-\Delta_{g_{\mathbb{S}^2}}\right)$, since $\int_{M}f_{\tilde{\mathcal{L}}}\di \vol_{g_{\mathbb{S}^2}} = 0$, then
    \begin{align}
        \frac{\int_M\fint_{\cB_1^{F+}(p)}
        (d_pf_{\tilde{\mathcal{L}}})(v)^2
        (\di\mu_{BH})_p(v)
        \di\mu_{BH}(p)
        }{\left\|f_{\tilde{\mathcal{L}}}\right\|_{L^2(\mathbb{S}^2, \vol_{g_{\mathbb{S}^2}})}}
        \geq&
        \int_M
        \left(g_{\mathbb{S}^2}\right)_p\left(
            \nabla_{g_{\mathbb{S}^2}}
            f_{\tilde{\mathcal{L}}},
            \nabla_{g_{\mathbb{S}^2}}
            f_{\tilde{\mathcal{L}}}
        \right)
        \di \vol_{g_{\mathbb{S}^2}}(p)\\
        >&
        \lambda_1\left(
            -\Delta_{g_{\mathbb{S}^2}}
        \right),
    \end{align}
    which finishes the proof.
\end{proof}

The bound in Proposition \ref{prop:boundForRanders} is optimal for certain Finsler structures $(M,F)$, as we show below.

\begin{prop}
\label{prop:randersBoundIsOptimal}
    Consider a Riemannian metric $(M,F)$ such that 
    \begin{equation}\lambda_2\left(-\Delta_g\right) \geq \lambda_1\left(-\Delta_g\right)\left(
        1 + \frac{1}{2c_m}
    \right).
    \end{equation}
    Then, there exists a sequence of Randers spaces $(M, F_n)$ such that $g_{F_n} = g$ and if $\tilde{\mathfrak{L}}_n$ is the SAMV operator associated with the Busemann-Hausdorff measure $\mu_{n, BH}$, then
    \begin{equation}
        \lim_n \lambda_1\left(
        -\tilde{\mathfrak{L}}_n
        \right)
    =
        \left(
            c_m + \frac{1}{2}
        \right)
        \lambda_1\left(
            -\Delta_{g_{F_n}}
        \right).
    \end{equation}
\end{prop}
\begin{proof}
    Let $f_1$ be the eigenfunction associated with $\lambda_1(-\Delta_g)$. Since $M$ is connnected, we must have $f_1$ non-constant and $\int_M f_1 \di\vol_g = 0$. We know by \cite{HardtEtAl1999CriticalSets} that the set $\textup{Crit}(f_1)=\left\{p \in M : \nabla f_1(p) = 0\right\}$ has zero measure and is a closed set. Consider now $C^\infty$ functions $\rho_n : M \rightarrow \mathbb{R}$ such that
    \begin{align}
        &\rho_n
        \left(
            p
        \right)
        =
        1
        \quad
        \forall p:\dist_{g}(p,\textup{Crit}(f_1))> \frac{1}{n}
        ,
        \quad
        \rho_n
        \left(
            p
        \right)
        =
        1
        \quad
        \forall p:\dist_{g}(p,\textup{Crit}(f_1))> \frac{1}{2n},\\
        \quad
        \|
            &\rho_n
        \|_{L^\infty(M)}
        \leq
        1.
    \end{align}
    Consider now the vector field $X_n(p) = \rho_n(p)\left(1-\frac{1}{n}\right)\frac{\nabla_g f_1(p)}{g^\frac{1}{2}\left(\nabla_g f_1(p),\nabla_g f_1(p)\right)}$. Since $g^\frac{1}{2}(X_n,X_n)< 1$, we can define Finsler structures $F_n$ on $M$ such that
    \begin{align}
        F_n(p,\eta) = 1
        \quad
        \Leftrightarrow
        \quad
        g_p\left(
            \eta + X_n(p),
            \eta + X_n(p)
        \right) = 1.
    \end{align}     
    Let $\mu_{n,BH}$ be the associated Busemann-Hausdorff measures of $F_n$. By Corollary \ref{cor:busemannHausdorffIsRiemann} we have $\mu_{n, BH} = \vol_g$. Consider now $u_n:M \rightarrow \mathbb{R}$ the first eigenfunctions of $\lambda_1\left(-\tilde{\mathfrak{L}}
    _n\right)$ normalized in $L^2(M,\vol_g)$, which since $M$ is connected, then $\int_{M}u_n\di\vol_g = 0$.

    By equation \eqref{eq:usefulEquality}, we have
    \begin{align}
        \fint_{\cB_1^{F_n+}(p)}
        (d_pu_n)(v)^2
        (\di\mu_{n, BH})_p(v)
    =& 
        \fint_{\cB_1^{g}(p)}
        \left(
        (d_pu_n)(v)^2
        +
        (d_pu_n)(X_n)^2
        \right)
        (\di\vol_{g})_p(v)\\
    =&
        2c_m
        g_p\left(\nabla_g u_n(p),\nabla_g u_n(p)\right)
        +
        (d_pu_n)(X_n)^2
    \end{align}
    Calculating the energy, we have
    \begin{align}
        \lambda_1\left(
            -\tilde{\mathfrak{L}}_n
        \right)
    =&
        \frac{1}{2}
        \int_{M}
        \fint_{\cB_1^{F_n+}(p)}
        (d_pu_n)(v)^2
        (\di\mu_{n, BH})_p(v)
        \di\mu_{n,BH}(p)\\
    =&
        \int_M
        \left(
        C_m
        g_p\left(\nabla_g u_n(p),\nabla_g u_n(p)\right)
        +
        \frac{1}{2}
        (d_pu_n)(X_n)^2
        \right)
        \di \vol_g(p)
    \end{align}

    By Proposition \ref{prop:boundForRanders} we know that $\lambda_1\left(-\tilde{\mathfrak{L}}_n\right) \leq \lambda_1\left(-\Delta_g\right)\left(c_m + \frac{1}{2}\right)$. This implies that $\int_M
        g_p\left(\nabla_g u_n(p),\nabla_g u_n(p)\right)\di \vol_g(x)$ is uniformly bounded, thus, there exists a subsequence (which we leave with the same label) and a function $u \in H^1(M,g)$, such that $u \rightarrow_{L^2(M,\vol_g)} u$ and $\nabla_g u \rightharpoonup_{L^2(M,\vol_g)} \nabla_g u$ and converges weakly in $H^1(M,g)$. Since $\textup{Crit}(f)$ has measure zero, by the dominated convergence theorem we have
        \begin{align}
            \rho_n \nabla_g f_1\rightarrow_{L^2(M,\vol_g)}
            \nabla_g f_1.
        \end{align}
        Combining H\"older's inequality, the weak convergence $H^1(M,g)$ convergence of $u_n$ and strong convergence in $L^2(M,\vol_g)$ of $X_n$, we conclude
        \begin{align}
            \lim_{n \rightarrow \infty}\lambda_1\left(
            -\tilde{\mathfrak{L}}_n
        \right)
    =&
        \lim_{n \rightarrow \infty}
        \int_M
        \left(
        c_m
        g_p\left(\nabla_g u_n,\nabla_g u_n\right)
        +
        \frac{1}{2}
        (d_pu_n)(X_n)^2
        \right)
        \di \vol_g(p)\\
    \geq&
        \lim_{n \rightarrow \infty}
        \int_M
        \left(
        c_m
        g_p\left(\nabla_g u_n,\nabla_g u_n\right)
        +
        \frac{1}{2}
        g_p\left(
            \nabla_g u_n,
            X_n
        \right)^2
        \right)
        \di \vol_g(p)\\
    \geq&
        \lim_{n \rightarrow \infty}
        c_m
        \int_M
        g_p\left(\nabla_g u_n,\nabla_g u_n
        \right)
        \di\vol_g(p)+
        \frac{1}{2}
        \frac{
        \left(
        \int_M
        g_p\left(
            \nabla_g u_n,
            \rho_n(p)
            \nabla_g f_1
        \right)
        \di \vol_g(p)
        \right)^2
        }
        {
        \left(
            \int_{M}
             g_p\left(
                 \nabla_g f_1
                ,
                \nabla_g f_1
             \right)
             \di \vol_g(p)
        \right)
        }\\
    \geq&
        c_m
        \int_M
        g_p\left(\nabla_g u,\nabla_g u
        \right)
        \di\vol_g(p)+
        \frac{1}{2}
        \frac{
        \left(
        \int_M
        g_p\left(
            \nabla_g u,
            \nabla_g f_1
        \right)
        \di \vol_g(p)
        \right)^2
        }
        {
        \left(
            \int_{M}
             g_p\left(
                \nabla_g f_1
                ,
                \nabla_g f_1
             \right)
             \di \vol_g(p)
        \right)
        }\\
    =&
        c_m
        \int_M
        g_p\left(\nabla_g u,\nabla_g u
        \right)
        \di\vol_g(p)
        +
        \frac{1}
        {
        2\lambda_1\left(
            -\Delta_g
        \right)
        }
        \left(
        \int_M
        g_p\left(
            \nabla_g u,
            \nabla_g f_1
        \right)
        \di \vol_g(p)
        \right)^2.
        \end{align}
    Notice that, since $\int_M u_n \di\vol_g = 0$ and $\int_M u_n^2 \di\vol_g = 1$, since the sequence converges strongly in $L^2(M,\vol_g)$, we also have $\int_M u \di\vol_g = 0$ and $\int_M u^2 \di\vol_g = 1$.

    Let $\left\{f_i\right\}_{i \in \mathbb{N}}$ be the orthonormal set of eigenfunctions of $-\Delta_g$. Since $\left\{f_i\right\}_{i = 1}^\infty$ spans the space of $L^2(M,\vol_g)$ functions such that $\int_M f \di\vol_g = 0$, we have
    \begin{equation}
        u 
    = 
        \sum_{i=1}^\infty
        a_i
        f_i,
    \end{equation}
    with $\sum_{i=1}^\infty a_i^2 = 1$. Since $\lambda_2\left(-\Delta_g\right) \geq \lambda_1\left(-\Delta_g\right)\left(
        1 + \frac{1}{2C_m}
    \right)$, we have
    \begin{align}
        \lim_{n \rightarrow \infty}\lambda_1\left(
            -\tilde{\mathfrak{L}}_n
        \right)
    &\geq
        c_m
        \int_M
        g_p\left(\nabla_g u,\nabla_g u
        \right)
        \di\vol_g(p)
        +
        \frac{
        1
        }
        {2\lambda_1\left(
            -\Delta_g
        \right)}
        \left(
        \int_M
        g_p\left(
            \nabla_g u,
            \nabla_g f_1
        \right)
        \di \vol_g(p)
        \right)^2\\
    &=
        c_m
        \sum_{i=1}^\infty
        a_i^2
        \lambda_i\left(
            -\Delta_g
        \right)
        +
        a_1^2
        \frac{\lambda_1\left(
            -\Delta_g
        \right)}{2}\\
    &=
        a_1^2\left(
            c_m\lambda_1\left(-\Delta_g\right)
        +
            \frac{1}{2}
        \right)
        +
        \sum_{i=2}^\infty
        a_i^2
        \left(
            c_m
            \lambda_i\left(
                -\Delta_g
            \right)
        \right)\\
    &\geq
        \sum_{i=1}^\infty
         a_i^2
        \left(
            c_m\lambda_1\left(
                -\Delta_g
            \right)
            +
            \frac{1}{2}
        \right)
    =
        c_m\lambda_1\left(
                -\Delta_g
            \right)
            +
            \frac{1}{2},
    \end{align}
    finishing the proof.
\end{proof}

\subsection{Spectral gap in Hilbert geometries}

Let $\Omega \subset \mathbb{R}^m$ be a bounded convex open set. Given $p,y \in \Omega$, define $p' := p + s(y-p)$ and $y':= p + t(y-p)$ the intersections of the boundary $\partial \Omega$ and the line passing through $p$ and $y$, with $s < 0 < t$. Define
\begin{align}
    \dist_\Omega(p,y)
:=
    \frac{1}{2}
    \ln
    \left(
        \frac{\left\|p-p'\right\| \cdot \left\|p-y'\right\|}
        {\left\|
            p'-p
        \right\|
        \cdot
        \left\|
            y-y'
        \right\|}
    \right),
\end{align}
where $\|\cdot\|$ is the Euclidean norm. This is a distance on $\Omega$. Furthermore if $\Omega$ is strictly convex and $\partial \Omega$ is smooth, then $\dist_\Omega$ comes from a Finsler structure $F_\Omega$. Observe that since $\dist_\Omega$ is symmetric, then $F_\Omega$ is reversible.

\begin{definition}
    A Finsler structure $(M,F)$ on a manifold is called asymptotically Riemannian if for any $C>1$ there exists a compact set $K \subset M$ such that for all $p \in M\setminus K$, there exists a scalar product $g_p$ on $T_pM$ satisfying for all $v \in T_pM \setminus \{0\}$,
    \begin{align}
        \frac{1}{C}
    \leq
        \frac{F(p,v)}
        {\sqrt{g_p(v,v)}}
    \leq
        C.
    \end{align}
\end{definition}

\begin{definition}
    Let $(M,F)$ be a smooth Finsler manifold and $\mu$ a smooth measure and $p \in M$ any point. The volume entropy of $F$ with respect to $\mu$ is defined as
    \begin{align}
        h_{F,\mu} 
    := 
        \limsup_{R \rightarrow \infty}
        \frac{1}{R}
        \ln
        \left(
            \mu
            \left(
                B_R\left(p\right)
            \right)
        \right).
    \end{align}
\end{definition}

\begin{prop}
\label{prop:HilbertGeometryIsAsymptoticallyRiemannian}
    If $(\Omega, \dist_\Omega)$ is a Hilbert geometry, then the associated Finsler structure $(\Omega, F_\Omega)$ is asymptotically Riemannian.
\end{prop}
\begin{proof}
    Check \cite[Corollary 3.7]{barthelmeSpectralHilbertGeomtries}.
\end{proof}

\begin{prop}
\label{prop:volumeEntropyOfHilbertGeometry}
    If $(\Omega, \dist_\Omega)$ is a Hilbert geometry with $\Omega \subset \mathbb{R}^m$ and $(\Omega, F_\Omega)$ is the associated Finsler structure. Let $\mu$ be a smooth measure such that there exists $C>1$ such that for all $p \in \Omega$
    \begin{align}
    \label{eq:uniformComparisonOfBalls}
        C^{-1}
        \leq
        \frac{\mu(\cB_1^{F_\Omega}(p))}{\mu_{HT}(\cB_1^{F_\Omega}(p))}
        \leq
        C,
    \end{align} 
    then we have $h_{F_\Omega, \mu} = m-1$.
\end{prop}
\begin{proof}
    By \eqref{eq:uniformComparisonOfBalls} we have $h_{F_\Omega, \mu} = h_{F_\Omega, \mu_{HT}}$. Furthermore there exists a dimensional constant such that $\mu_{BH}$ satisfies \eqref{eq:uniformComparisonOfBalls}, thus $h_{F_\Omega, \mu_{BH}}= h_{F_\Omega, \mu_{HT}}$. The result then follows by \cite[Theorem 3.1]{HilbertGeometryNotInL2Colbois2004}.
\end{proof}

Consider the tensor on $T^*M$ given by
\begin{align}
\label{eq:symbolOfLaplacian}
    (\sigma_F)_p(\xi,\xi)
:=
    \frac{1}{2}
    \fint_{\cB_1^F(p)}
        \left(
            \xi
            \left(
                v
            \right)
        \right)^2
        (\di \mu)_p(v).
\end{align}
Notice that $\sigma_p$ is the principal symbol of the operator $\tilde{\mathfrak{L}}$ which is the SAMV Laplacian limit of the Finsler structure $(M,F)$ with respect to any measure.

Let $(\sigma_F)^*:TM\rightarrow \mathbb{R}$ be the metric dual to $\sigma_F$.

\begin{prop}
\label{prop:controllOfPrincipalSymbol}
    Let $(M,F)$ be a smooth Finsler manifold with a measure $\mu$. Let $\mu_{BH} = \nu_{BH}(p)\di\vol_{\sigma_F^*}$ and $\mu_{HT} = \nu_{HT}(p)\di\vol_{\sigma_F^*}$ Suppose there exists $C\geq 1$ such that for all $p \in M$ there exists $g_p$ a scalar product on $T_pM$ such that for all $v \in T_pM \setminus \{0\}$,
    \begin{align}
    \label{eq:ineqBetweenStructures}
        \frac{1}{C}
    \leq
        \frac{F(p,v)}
        {\sqrt{g_p(v,v)}}
    \leq
        C.
    \end{align}
    Then, there exists $C'_F, C_{BH}, C_{HT} \geq 1$ that depends only on $m = \dim(M)$ and $C$ such that for all $\xi \in T_p^*M$
    \begin{align}
        \label{eq:controlOfPrincipalSymbol}
        \frac{c_m}{C'_F}
    \leq    \frac{(\sigma_F)_p(\xi,\xi)}
        {g_p^*(\xi,\xi)}
    \leq
        c_mC'_F,
    \end{align}
    \begin{align}
        c_m^{m/2}C_{BH}^{-1}
        \leq
        \nu_{BH}(p) 
        \leq 
        c_m^{m/2}C_{BH},
        \quad\quad
        c_m^{m/2}C_{HT}^{-1}
        \leq
        \nu_{HT}(p) 
        \leq 
        c_m^{m/2}C_{HT},
    \end{align}
    where $c_m = \frac{1}{2(m+2)}$. Furthermore, 
    \begin{equation}\lim_{C \rightarrow 1} C'_F(C,m) = \lim_{C \rightarrow 1}C_{BH}(C) = \lim_{C \rightarrow 1}C_{HT}(C)=1.
    \end{equation}
\end{prop}
\begin{proof}
    By equation \eqref{eq:ineqBetweenStructures}, we have
    \begin{align}
        \cB_{C^{-1}}^{g_p}
        (p)
    \subset
        \cB_1^F(p)
    \subset
        \cB_{C}^{g_p}
        (p).
    \end{align}
    Thus, we have
    \begin{align}
        2(\sigma_F)_p(\xi,\xi)
&=
    \fint_{\cB_1^F(p)}
        \left(
            \xi
            \left(
                v
            \right)
        \right)^2
        (\di \mu)_p(v)
=
    \frac{1}{\mathcal{L}^m\left(\cB_1^F(p)\right)}
    \int_{\cB_1^F(p)}
        \left(
            \xi
            \left(
                v
            \right)
        \right)^2
        \di \mathcal{L}^m(v)\\
&\leq
    \frac{1}{\mathcal{L}^m\left(\cB_{C^{-1}}^{g_p}(p)\right)}
    \int_{\cB_C^{g_p}(p)}
        \left(
            \xi
            \left(
                v
            \right)
        \right)^2
        \di \mathcal{L}^m(v)
=
\frac{C^{2m+2}}{\mathcal{L}^m\left(\cB_{1}^{g_p}(p)\right)}
    \int_{\cB_1^{g_p}(p)}
        \left(
            \xi
            \left(
                v
            \right)
        \right)^2
        \di \mathcal{L}^m(v)\\
&=
    C^{2m+2}
    \fint_{\cB_1^{g_p}(p)}
        \left(
            \xi
            \left(
                v
            \right)
        \right)^2
        \di \vol_{g_p}(v)
=
    2C^{2m+2}
    c_m
    g^*_p(\xi, \xi),
    \end{align}
    Similarly,
    \begin{align}
        2(\sigma_F)_p(\xi,\xi)
    \geq&
        \frac{1}{\mathcal{L}^m\left(\cB_{C}^{g_p}(p)\right)}
    \int_{\cB_{C^{-1}}^{g_p}(p)}
        \left(
            \xi
            \left(
                v
            \right)
        \right)^2
        \di \mathcal{L}^m(v)
    =
        \frac{2c_m}{C^{2m+2}}
        g_p^*(\xi,\xi).
    \end{align}
    Taking $C'_F(C,m) := C^{2m+2}$, we have $C'_F(C,m) \rightarrow 1$ as $C \rightarrow 1$. This establishes \eqref{eq:controlOfPrincipalSymbol}-

    Inequalities \eqref{eq:ineqBetweenStructures} and \eqref{eq:controlOfPrincipalSymbol} imply
    \begin{align}
    \label{eq:dualInequalities}
        C^{-1}
            &\leq
        \frac{F^*(p,v)}{\sqrt{g_p^*(v,v)}}
        \leq
            C,\\
        1/\left(c_mC'_F\right)
        &\leq
        \frac{(\sigma_F^*)_p(v,v)}{g_p(v,v)} \leq C'_F/c_m.
    \end{align}

    Given a local chart $\varphi$ with $p \in \varphi(U)$, consider the isomorphism $\Upsilon_p:\mathbb{R}^m \rightarrow T_p^*M$ given by \eqref{eq:cotangentspaceIsomorphism}. We then have
    \begin{align}
        \nu_{HT}(p)
    =&
        \mathcal{L}^m
        \left(\mathfrak{B}^{\varphi,\sigma_F^*}_1(p)
        \right)
            \mathcal{L}^m
        \left(
            (\mathfrak{B}^{\varphi, F}_1)^*(p)
        \right)\\
    =&
        \frac{
        \mathcal{L}^m
        \left(
            \left\{
                \xi \in \mathbb{R}^m:
                F^*(p,\Upsilon_p \xi)
                \leq 1
            \right\}
        \right)
        }
        {
            \mathcal{L}^m
        \left((\mathfrak{B}^{\varphi,\sigma_F^*}_1)^*(x)
        \right)
        }\\
    =&
        \frac{
        \mathcal{L}^m
        \left(
            \left\{
                \xi \in \mathbb{R}^m:
                F^*(p,\Upsilon_p \xi)
                \leq 1
            \right\}
        \right)
        }
        {
            \mathcal{L}^m
        \left(
            \left\{
                \xi \in \mathbb{R}^m:
                (\sigma_F)_p(\Upsilon_p \xi,\Upsilon_p \xi)^2
                \leq 1
            \right\}
        \right)
        }.
    \end{align}
    The inequalities \eqref{eq:controlOfPrincipalSymbol} and \eqref{eq:dualInequalities} then imply
    \begin{align}
        \nu_{HT}(p)
    \leq&
        \frac{
        \mathcal{L}^m
        \left(
            \left\{
                \xi \in \mathbb{R}^m:
                \sqrt{
                g_p^*(\Upsilon_p \xi, \Upsilon_p \xi)
                }
                \leq C
            \right\}
        \right)
        }
        {
            \mathcal{L}^m
        \left(
            \left\{
                \xi \in \mathbb{R}^m:
                \sigma_F(p,\Upsilon_p \xi)
                \leq 1
            \right\}
        \right)
        }\\
    \leq&
        \frac{
        \mathcal{L}^m
        \left(
            \left\{
                \xi \in \mathbb{R}^m:
                \sqrt{g^*_p(\Upsilon_p \xi, \Upsilon_p \xi)}
                \leq C
            \right\}
        \right)
        }
        {
            \mathcal{L}^m
        \left(
            \left\{
                \xi \in \mathbb{R}^m:
                \sqrt{g^*_p(\Upsilon_p \xi, \Upsilon_p \xi)}
                \leq 
                \sqrt{\frac{1}{c_mC_F'}}\right\}
        \right)
        }
        =
        c_m^{m/2}C^m(C_F')^{m/2},
    \end{align}
    and similarly
    \begin{align}
        \nu_{HT}(p)
    \geq
        c_m^{m/2}
        /\left((C_F')^{\frac{m}{2}}C^m\right).
    \end{align}
    Furthermore, we have
    \begin{align}
        \nu_{BH}(p)
    =
        \frac
        {
             \mathcal{L}^m
        \left(\mathfrak{B}^{\varphi,\sigma_F^*}_1(p)
        \right)
        }
        {
             \mathcal{L}^m
        \left(\mathfrak{B}^{\varphi,F}_1(p)
        \right)
        }.
    \end{align}
    Again, by \eqref{eq:dualInequalities} we can conclude in a similar way
    \begin{align}
        c_m^{m/2}/\left(C^m(C_F')^{m/2}\right)
        \leq
        \nu_{BH}(p)
        \leq
        c_m^{m/2}C^m(C_F')^{m/2},
    \end{align}
    and taking $C_{HT}(C) = C_{BH}(C) = C^m(C_F'(C))^{m/2}$, finishes the proof.
\end{proof}

Given a Finsler manifold $(M,F)$, fix a point $p_0 \in M$ and define
\begin{align}
    \rho_F(x) = \dist_F(p_0,x).
\end{align}

\begin{prop}
    Let $(M,F)$ be a smooth Finsler manifold with a smooth measure $\mu$. If $h_{F,\mu}$ is the volume entropy, for any $s \in \mathbb{R}$ such that $2s > h_{F,\mu}$ then $e^{-s\rho_F(\cdot)} \in L^2\left(M, \mu\right)$
\end{prop}
\begin{proof}
Let $\delta >0$ such that $2s>h_{F,\mu}+\delta$. Let $\tilde{R}>0$ large enough, such that for all $R\geq \tilde{R}$ we have
    \begin{align}
        \mu(B_R(p_0))
    <
        e^{R(h_{F,\mu}+\delta)}.
    \end{align}
    We then have
    \begin{align}
        \int_{M}
        \left(
            e^{-s\rho_F(p)}
        \right)^2
        \di \mu(p)
    \leq&
        \sum_{n=1}^\infty
        \int_{B_{nR}(p_0) \setminus B_{(n-1)R}(p_0)}
        e^{-2s(n-1)R}
        \di \mu(x)\\
    \leq&
        \sum_{n=1}^\infty
        \mu\left(B_{nR}(p_0)\right)
        e^{-2s(n-1)R}\\
    \leq&
        \sum_{n=1}^\infty
        e^{-2s(n-1)R}
        e^{nR(h_{F,\mu}+\delta)}\\
    =&
        e^{2sR}
        \sum_{n=1}^\infty
        e^{-nR\left((h_{F,\mu}+\delta)-2s\right)}
    <
        \infty,
    \end{align}
    and the series is convergent since $2s>h_{F,\mu}+\delta$.
\end{proof}

\begin{prop}
\label{prop:boundOnFirstEigenvalue}
    Let $(M,F)$ be an asymptotically Riemannian Finsler manifold and $\mu$ a smooth measure on it. If $\tilde{\mathfrak{L}}$ is the SAMV Laplacian of $(M,F)$ with respect to the measure $\mu$, then
    \begin{align}
        \lambda_1
        \left(
            \tilde{\mathfrak{L}}
        \right)
        \leq
        c_m
        \frac{h_{F,\mu}^2}
        {4}.
    \end{align}     
\end{prop}
\begin{proof}

Let $C>1$. Since $(M,F)$ is an asymptotically Riemannian Finsler manifold, there exists a compact $K_C \subset M$ such that for all $p \in M\setminus K_C$ there exists a scalar product $g_p$ on $T_pM$ such that
\begin{align}
\label{eq:controllOfFinsler2.0}
    \frac{1}{C}
    \leq
        \frac{F(p,v)}
        {\sqrt{g_p(v,v)}}
    \leq
        C.
\end{align}
Let $R(C)>0$ large enough such that $K_C\subset B_{R\left(C\right)}\left(p_0\right)$. Define
\begin{align}
    f_C(p)
:=
    \begin{cases}
        e^{-sR(C)}
        &
        \text{ if }
        p \in B^F_C(p_0)\\
        e^{-s\rho_F(p)}
        &
        \text{ if }
        p\in M\setminus B^F_C(p_0).
    \end{cases}
\end{align}
The energy $\mathfrak{E}$ of $f_C$ is given by
\begin{align}
    \mathfrak{E}
    \left(
        f_C, f_C
    \right)
=&
    \int_{M}
        (\sigma_F)_p
        \left(
            (df_C)_p,
            (df_C)_p
        \right)
        \di \mu(p)\\
=&
    \int_{M}
        s^2
        (\sigma_F)_p
        \left(
            (d\rho_F)_p
            ,
            (d\rho_F)_p
        \right)
        e^{-2s\rho_F(p)}
        \di \mu(p).
\end{align}
By equation \ref{eq:controllOfFinsler2.0} and Proposition \ref{prop:controllOfPrincipalSymbol}, we obtain
\begin{align}
    (\sigma_F)_p
        \left(
            (d\rho_F)_p
            ,
            (d\rho_F)_p
        \right)
    \leq
        c_m
        C'_F
        g_p^*
        \left(
            (d\rho_F)_p
            ,
            (d\rho_F)_p
        \right)
    \leq
        c_m
        C
        C'_F
        F^*\left(p,d\rho_F\right).
\end{align}
Notice by the definition of $\rho_F$ that
\begin{align}
    F^*\left(p,d\rho_F\right)
=
    \sup\left\{
        d\rho_p(v):
        v \in T_pM, F(p,v) = 1
    \right\}
=
    1,
\end{align}
because $\rho$ is the distance function of $F$. Thus we have
\begin{align}
    \mathfrak{E}
    \left(
        f_C, f_C
    \right)
\leq
    s^2
    c_m
    C
    C'_F
    \int_{M \setminus B_{R(C)}(p_0)}
    e^{-2s\rho_{F}(p)}
    \di \mu(p).
\end{align}
We also have 
\begin{align}
    \int_{M}
    f_C(p)^2
    \di \mu(p)
    \geq
    \int_{M \setminus B_{R(C)}(p_0)}
    e^{-2s\rho_{F}(p)}
    \di \mu(p)
\end{align}
Thus, we have
\begin{align}
    \frac{
    \mathfrak{E}
    \left(
        f_C, f_C
    \right)
    }
    {\int_{M}
    f_C(p)^2
    \di \mu(p)}
\leq
    s^2c_m CC'_F.
\end{align}
Since this is true for all $s > h_{F,\mu}/2$ and $C > 1$, since $C'_F(C,m) \rightarrow 1$ as $C \rightarrow 1$, we get
\begin{align}
    \lambda_1\left(
        \tilde{\mathfrak{L}}
    \right)
\leq
    \frac{\mathfrak{E}
    \left(
        f_C, f_C
    \right)}
    {\int_{M}
    f_C(p)^2
    \di \mu(p)}
\leq
    c_m\frac{h_{F,\mu}^2}{4}.
\end{align} 

\end{proof}

\begin{prop}
    Let $(\Omega, \dist_\Omega)$ be a regular Hilbert geoemtry, and $(\Omega, F_\Omega)$ its associated Finsler structure. Let $\mu$ be a smooth measure such that there exists $C>1$ such that for all $p \in \Omega$
    \begin{align}
        C^{-1}
        \leq
        \frac{\mu(\cB_1^{F}(p))}{\mu_{HT}(\cB_1^{F}(p))}
        \leq
        C.
    \end{align}
    If $\tilde{\mathfrak{L}}$ is the SAMV Laplacian associated with the measure $\mu$, then
    \begin{align}
        \lambda_1\left(
            \tilde{\mathfrak{L}}
        \right)
        \leq
        \frac{c_m(m-1)^2}{4}.
    \end{align} 
\end{prop}
\begin{proof}
    Applying Propositions \ref{prop:HilbertGeometryIsAsymptoticallyRiemannian}, \ref{prop:volumeEntropyOfHilbertGeometry} and \ref{prop:boundOnFirstEigenvalue} we obtain the desired result.
\end{proof}

\subsubsection{Dirichlet eigenvalues}

\begin{lemma}
\label{lem:dirichletEigenvalueBound1}
    Let $(M,F)$ be an asymptotically Riemannian Finsler manifold with a smooth measure $\mu$, and $K \subset M$ a compact set. Let $\tilde{\mathfrak{L}}$ be the SAMV Laplacian of $(M,F)$ with the measure $\mu$. If $p \mapsto e^{-h_{F,\mu} \rho(p)}$ is not in $L^2(M, \mu)$, then
    \begin{align}
        \lambda_{1,\textup{Dirichlet}}
        \left(
            \tilde{\mathfrak{L}},
            M\setminus K
        \right)
        \leq
        c_m\frac{h_{F,\mu}^2}
        {4}.
    \end{align}   
    where $\lambda_{1,\textup{Dirichlet}}
        \left(
            \tilde{\mathfrak{L}},
            M\setminus K
        \right)$ is the first eigenvalue of $\tilde{\mathfrak{L}}$ in $H^1_0(M\setminus K,F, \mu)$.
\end{lemma}
\begin{proof}
    Consider $2s > h_{F,\mu}$. Let $\epsilon>0$ be such that $2s-\epsilon > h_{F,\mu}$. Choose $\tilde{R}>0$ large enough, such that for all $R> \tilde{R}$ we have $\frac{1}{R}\ln\left(\mu\left(B_R(p_0)\right)\right) < 2s-\epsilon$. Fix $C_0>1$. Consider $R_K>0$ such that $K \subset B_{R_K}(p_0)$ and for each point $p \in M \setminus B_{R_K}(p_0)$, there exists an inner product $g_p$ on $T_pM$ such that
    \begin{align}
    \label{eq:equivWithInner1}
        C_0^{-1}
        \leq
        \frac{F(p,v)}
        {\sqrt{g_p(v,v)}}
        \leq
        C_0.
    \end{align}

    Let $C>1$. Let $R(C) > \max\left\{R_K, \tilde{R}\right\}$ large enough such that for all points $p \in M \setminus B_{R(C)}(p_0)$, there exists an inner product $g_p$ on $T_pM$ such that
    \begin{align}
    \label{eq:equivWithInner2}
        C^{-1}
    \leq
        \frac{F(p,v)}
        {\sqrt{g_p(v,v)}}
    \leq
        C,
    \end{align}
    and the function
    \begin{align}
        f_C(p)
    :=
        \begin{cases}
            0 & \text{ if } p \in B_{R_K}(p_0)\\
            e^{-sR(C)}
            \left(
            \frac{
                \rho_F(p)
                -
                R_K
            }
            {R(C) - R_K}
            \right)
            &
            \text{ if }
            p \in 
            B_{R(C)}(p_0)
            \setminus
            B_{R_K}(p_0)\\
            e^{-s\rho(p)} & \text{ if } p \in B_{R(C)}(p_0)^c\\
        \end{cases}
    \end{align}
satisfies
\begin{align}
    \int_{B_{R(C)}(p_0)
            \setminus
            B_{R_K}(p_0)}
        F^*(p, df_C)^2
        \di\mu(p)
=&
    \int_{B_{R(C)}(p_0)
            \setminus
            B_{R_K}(p_0)}
            \frac{
                e^{-2sR(C)}
            }
            {\left(R(C) - R_K\right)^2}
            \di\mu(p)\\
=&
\frac{
    e^{-2sR(C)}
    \mu_{HT}\left(
        B_{R(C)}(p_0)
            \setminus
            B_{R_K}(p_0)
    \right)
}
{
    (R(C)-R_K)^2
}\\
\leq&
\frac{
    e^{-\epsilon R(C)}
}
{
    (R(C)-R_K)^2
}
\leq
1.
\end{align}
and
\begin{align}
    \int_{M\setminus K} f_C(p)^2\di \mu(p)
\geq
    \int_{M\setminus B_{R(C)}(p_0)} e^{-c2\rho_F(p)}\di \mu(p).
\end{align}
Since $\overline{B_{R_K}(p_0)}$ is compact,

We have $f_C \in H^1_0(M\setminus K, F, \mu)$, thus, by equations \eqref{eq:equivWithInner1}, \eqref{eq:equivWithInner2} and Proposition \ref{prop:controllOfPrincipalSymbol}
\begin{align}
    &\lambda_{1,\textup{Dirichlet}}
        \left(
            \tilde{\mathfrak{L}},
            M\setminus K
        \right)\\
\leq&
    \frac{
        \int_{M \setminus K}
            (\sigma_F)_p(df_C, df_C)
        \di\mu(p)
    }
    {
        \int_{M\setminus K} f_C(p)^2\di \mu(p)
    }\\
=&
    \frac{
        \int_{B_{R(C)}(p_0) \setminus B_{R_K}(p_0)}
            (\sigma_F)_p(df_C, df_C)
        \di\mu_{HT}(p)
        +
        \int_{M \setminus B_{R(C)}(p_0)}
            (\sigma_F)_p(df_C, df_C)
        \di\mu(x)
    }
    {
        \int_{M\setminus K} f_C(p)^2\di \mu(p)
    }\\
\leq&
    \frac{
        \int_{B_{R(C)}(p_0) \setminus B_{R_K}(p_0)}
            c_mC_0
            C'_F(C_0,m)
            F^*(p,df_C)^2
        \di\mu(p)
    }
    {
        \int_{M\setminus B_{R(C)}(p_0)} e^{-2s\rho_F(p)}\di \mu(p)
    }\\
&
\quad\quad\quad
+
\frac{
        \int_{M \setminus B_{R(C)}(p_0)}
            c_mC
            C'_F(C,m)
            F^*(p,df_C)^2
        \di\mu(p)
    }
    {
        \int_{M\setminus B_{R(C)}(p_0)} e^{-2s\rho_F(p)}\di \mu(p)
    }\\
\leq&
    \frac{c_m\tilde{C}
            C'_F(\tilde{C},m)
            +
            c_m
            C
            C'_F(C,m)
            s^2
            \int_{M \setminus B_{R(C)}(p_0)}
            e^{-s2\rho_F(p)}\di \mu(p)
        }
        {
            \int_{M\setminus B_{R(C)}(p_0)} e^{-s2\rho_F(p)}\di \mu(p)
        }\\
\leq&
    \frac{c_m
        \tilde{C}
            C'_F(\tilde{C},m)
        }
        {
            \int_{M\setminus B_{R(C)}(p_0)} e^{-s2\rho_F(p)}\di \mu(p)
        }
    +
    c_m
    C
    C'_F(C,m)
    s^2.
    \label{eq:boundOfDirichlterEigenvalue}
\end{align}
Since $p \mapsto e^{-h_F \rho(p)}$ is not in $L^2(M)$ then, since $\int_{B_{R(C)}(p_0)} e^{-s2\rho(p)}\di \mu(p) < \infty$ for all $s$, taking $2s \rightarrow h_{F,\mu}$ in \eqref{eq:boundOfDirichlterEigenvalue}, we have $\int_{M\setminus B_{R(C)}(p_0)} e^{-s2\rho_F(p)}\di \mu(p) \rightarrow \infty$. Thus,
\begin{align}
    \lambda_{1,\textup{Dirichlet}}
        \left(
            \tilde{\mathfrak{L}},
            M \setminus K
        \right)
\leq
    c_mCC'_F(C, m)
    \frac{h_{F,\mu}^2}{4}.
\end{align}
Taking $C \rightarrow 1$ since, by Proposition \ref{prop:controllOfPrincipalSymbol} we have $C'(C,m) \rightarrow 1$, we have
\begin{align}
    \lambda_{1,\textup{Dirichlet}}
        \left(
            \tilde{\mathfrak{L}},
            M \setminus K
        \right)
    \leq
    c_m\frac{h_{F,\mu}^2}{4}
\end{align}
\end{proof}

\begin{prop}
\label{prop:dirichletBound2.0}
    Let $(\Omega, \dist_\Omega)$ be a regular Hilbert geometry, and $K \subset \Omega$ a compact set. Let $F_\Omega$ be the associated Finsler structure and $\mu$ a smooth measure such that \eqref{eq:uniformComparisonOfBalls}. Let $\tilde{\mathfrak{L}}$ be the SAMV Laplacian of $(\Omega,F_\Omega)$ associated with the measure $\mu$. If $\lambda_{1,\textup{Dirichlet}}(\tilde{\mathfrak{L}}, \Omega\setminus K)$ is the first eigenvalue of $\tilde{\mathfrak{L}}$ on $H^1_0(M\setminus K, F_\Omega)$, then
    \begin{align}
        \lambda_{1,\textup{Dirichlet}}(\tilde{\mathfrak{L}}, \Omega\setminus K)
    \leq
        c_m\frac{(m-1)^2}{4}.
    \end{align}
\end{prop}
\begin{proof}
    By Lemma \ref{lem:dirichletEigenvalueBound1}, since $h_{F_\Omega, \mu} = m-1$, we only need to prove the function $p \mapsto e^{-(m-1) \rho_F(p)}$ is not in $L^2(M, \mu)$. Since the measure $\mu$ satisfies \eqref{eq:uniformComparisonOfBalls}, and $\mu_{BH}$ also satisfies \eqref{eq:uniformComparisonOfBalls}, we only need to prove that $e^{-(m-1) \rho_F(p)}$ is not in $L^2(M,\mu_{BH})$. This follows from the proof of \cite[Theorem 3.1]{HilbertGeometryNotInL2Colbois2004}.
\end{proof}

\subsection{Essential spectrum}

\subsubsection{Upper bound on the bottom of the essential spectrum}
Consider the metric $\sigma_F^*:TM \rightarrow \mathbb{R}$ the dual of $\sigma_F$ given by \eqref{eq:symbolOfLaplacian}.

\begin{prop}[Cheeger's inequality]
\label{prop:CheegerInequality}
    Let $(M,F)$ be a Finsler structure and $\mu$ a measure on $F$. If $\vol_{\sigma_F^*}$ is the volume of $\sigma_F^*$ and let $\nu : M \rightarrow \mathbb{R}$ such that $\mu=\nu\cdot\vol_{\sigma_F^*}$ and let $\textup{area}_{\sigma_F^*}$ be the $m-1$-dimensional area form. Define
    \begin{align}
        h_{\textup{Cheeger}}^{\sigma_F, \mu}
    :=
        \inf_{D}
        \left\{
            \frac
            {
            \int_{\partial D}
            \nu(p)
            \di \textup{area}_{\sigma_F^*}(p)
            }
            {
            \int_{D}
            \nu(p)
            \di \vol_{\sigma_F^*}(p)
            }
        \right\},
    \end{align}
    where the infimum is taken over the compact sets with smooth boundary. Then if $\tilde{\mathfrak{L}}$ is the SAMV Laplacian of $(M,F)$ with respect to the measure $\mu$, then $\lambda_1\left(\tilde{\mathfrak{L}}\right) \geq \frac{\left(h_{\textup{Cheeger}}^{\sigma_F, \mu}\right)^2}{4}$.
\end{prop}
\begin{proof}
    Let $\mathfrak{E}$ be the energy associated with $\tilde{\mathfrak{L}}$. Let $f \in C^\infty(M)$ and consider the Riemannian metric $g = \sigma_F^*$. We have
    \begin{align}
        \frac{\mathfrak{E}(f,f)}
        {\left\|f\right\|_{L^2(M,\mu)}}
    &=
        \frac{
            \int_M
                (\sigma_F)_p(df, df)
            \di\mu(p)
        }
        {\left\|f\right\|_{L^2(M,\mu)}}\\
    &=
        \frac{
            \int_M
                g_p
                (\nabla_{g}f, \nabla_{g}f)
            \di\mu(p)
        }
        {\left\|f\right\|_{L^2(M,\mu)}}.
    \end{align}
    By the co-area formula, Sard's theorem, and $\mu = \nu(x)\di\vol_g$ we have
    \begin{align}
        2\int_Mg_p(\nabla^gf,\nabla^gf)^\frac{1}{2}|f(p)|
        \di \mu(p)
    =&
        \int_{\mathbb{R}}
        \left(
            \int_{(f^2)^{-1}(\{t\})}
            \nu(p)
            \di\textup{area}_g(p)
        \right)\\
    \geq&
    h_{\textup{Cheeger}}^{\sigma_F,\mu}
        \int_{\mathbb{R}}
        \int_{(f^{2})^{-1}\left(
            [t,\infty[
        \right)}
        \nu(p)
        \di \vol_g(p)\\
    =&
        h_{\textup{Cheeger}}^{\sigma_F,\mu}
        \int_{M}
            f^2(p)
            \di\mu(p).
    \end{align}
    Applying H\"older's inequality, we obtain
    \begin{align}
        \frac{(h_{\textup{Cheeger}}^{\sigma_F,\mu})^2}
        {4}
    \leq
        \frac
    {\int_Mg_p(\nabla^gf,\nabla^gf)
        \di \mu(p)}
        {\int_Mf^2(p)
        \di \mu(p)}
        \leq
        \frac{\tilde{\mathfrak{E}}(f,f)}
        {\left\|f\right\|_{L^2(M,\mu)}}.
    \end{align}
    Taking the infimum we conclude the proof.
\end{proof}

\begin{prop}[Decomposition principle of Donnely and Li]
\label{prop:DonnelyLiDecomposition}
    Let $M$ be a non-compact manifold and $F$ a Finsler structure on $M$. Let $M' \subset M$ be a compact submanifold of the same dimension. Then
    \begin{align}
        \sigma_{\textup{ess}}
        \left(
            \tilde{\frak{L}},
            M
        \right)
    =
        \sigma_{\textup{ess}}
        \left(
            \tilde{\frak{L}},
            M\setminus M'
        \right).
    \end{align}
    In particular
    \begin{align}
        h_{\textup{Cheeger}}^{\sigma_F, \mu}\left(
            M\setminus M'
        \right)^2
    \leq
        4\inf \sigma_{\textup{ess}}
        \left(
            \tilde{\frak{L}},
            M
        \right).
    \end{align}
\end{prop}
\begin{proof}
    This follows by the proof in \cite{DonnellyLiDecomposition1979} and Proposition \ref{prop:CheegerInequality}.
\end{proof}

\begin{lemma}
\label{lem:essentialSpectrumLimit}
    Let $(M,F)$ be a Finsler manifold. Let $\tilde{\mathfrak{L}}$ be the SAMV Laplacian operator with respect to the measure $\mu_{HT}$. Let $\{M_i'\}_{i=1}^\infty$ is a sequence of compact sub-manifolds of the same dimension, such that $M = \cup_{i=1}^\infty M_i'$. Then
    \begin{align}
        \inf \sigma_{\textup{ess}}
        \left(
            \tilde{\frak{L}},
            M
        \right)
    =
        \lim_{i \rightarrow \infty}
        \lambda_{1,\textup{Dirichlet}}
        \left(
            \tilde{\mathfrak{L}},
            M \setminus M'_i
        \right).
    \end{align}
\end{lemma}
\begin{proof}
    Check \cite[Lemma 5.4]{barthelmeSpectralHilbertGeomtries}
\end{proof}

\begin{prop}
\label{prop:upperBoundOfEssentialSpectrum}
    Let $(\Omega, \dist_\Omega)$ be a regular Hilbert geometry and $\mu$ a smooth measure that satisfies \eqref{eq:uniformComparisonOfBalls}. Let $\tilde{\mathfrak{L}}$ be the SAMV Laplacian associate with the Finsler structure $(\Omega, F_\Omega)$ and measure $\mu$. Then
    \begin{align}
        \inf
        \sigma_{\textup{ess}}
        \left(
            \tilde{\frak{L}}
        \right)
        \leq
        c_m
        \frac{(m-1)^2}
        {4}.
    \end{align}
\end{prop}
\begin{proof}
    Applying Proposition \ref{prop:dirichletBound2.0} and Lemma \ref{lem:essentialSpectrumLimit} we obtain the result.
\end{proof}

\subsubsection{Lower bound on the bottom of the essential spectrum}

For the rest of this subsection we will consider a fixed Hilbert geometry $(\Omega,\dist_\Omega)$ with a Finsler structure $(\Omega, F_\Omega)$. Now consider $h_{\textup{Cheeger}}$ to be the Cheeger energy associated with the Riemannian metric $\sigma_{F_\Omega}^*$, that is
\begin{align}
    h_{\textup{Cheeger}}
:=
    \inf_{D}
        \left\{
            \frac
            {
            \int_{\partial D}
            \di \textup{area}_{\sigma_F^*}(p)
            }
            {
            \int_{D}
            \di \vol_{\sigma_F^*}(p)
            }
        \right\},
\end{align}

\begin{lemma}
\label{lem:compareCometricWithStructure}
    For all $C>1$, there exists $R(C)>0$ and a constant $\tilde{C}_1(C)$ such that for all $x \in \Omega \setminus B_{R(C)}(p_0)$ and $v \in T_p\Omega$
    \begin{align}
        \frac{1}
        {c_m\tilde{C}_1}
        \leq
        \frac{(\sigma_{F_\Omega}^*)_p(v,v)}{F_\Omega^2(p,v)}
        \leq
        \frac{\tilde{C}_1}{c_m}.
    \end{align}
    Furthermore, $C_1(C)\rightarrow 1$ as $C \rightarrow 1$.
\end{lemma}
\begin{proof}
    Using Propositions \ref{prop:HilbertGeometryIsAsymptoticallyRiemannian} and \ref{prop:controllOfPrincipalSymbol}, we can conclude that for all $C>1$, there exist $C>1$, $C_{F_\Omega}'(C)$ and $R(C)>0$ such that for all $p \in \Omega \setminus B_{R(C)}(p_0)$ there exists an inner product $g_p$ on $T_pM$ such that
    \begin{align}
        C^{-1}
    \leq&
        \frac{
            F_\Omega(p,v)
        }
        {
            \sqrt{g_p(v,v)}
        }
    \leq
        C,\\
        c_mC_{F_\Omega}'^{-1}
    \leq&
        \frac
        {
            \left(
                \sigma_{F_\Omega}
            \right)_p
            (\xi,\xi)
        }
        {
            g_p^*(\xi,\xi)
        }
    \leq
        c_mC_{F_\Omega}',
    \end{align}
    where $\lim_{C \rightarrow 1} C_{F_\Omega}'(C) = 1$. This implies
    \begin{align}
        \frac{1}{c_mC_{F_\Omega}'}
    \leq
        \frac
        {
            \left(
                \sigma_{F_\Omega}^*
            \right)_p
            (v,v)
        }
        {
            g_p(v,v)
        }
    \leq
        \frac{C_{F_\Omega}'}{c_m},
    \end{align}
    thus
    \begin{align}
        \frac
        {1}
        {c_m C_{F_\Omega}'C^2}
    \leq
        \frac
        {
            \left(
                \sigma_{F_\Omega}^*
            \right)_p
            (v,v)
        }
        {
            F^2_\Omega(p,v)
        }
    \leq
        \frac{C_{F_\Omega}' C^2}{c_m},
    \end{align}
    thus taking $\tilde{C}_1(C) = C^2 C'_{F_\Omega}(C)$, since $C^2C_{F_\Omega}'(C) \rightarrow 1$ as $C \rightarrow 1$, this finishes the proof.
\end{proof}

\begin{lemma}
\label{lem:comparisonOfCheegerConstants}
    Let $\mu$ be either the Busemann-Hausdorff measure or the Holmes-Thompson measure. For any $C>1$ there exist $R(C)>0$ and a constant $\tilde{C}_2(C)$ such that we have 
    \begin{align}
        h_{\textup{Cheeger}}^{\sigma_{F_\Omega}, \mu}
        \left(
            \Omega 
        \setminus 
            B_{R(C)}(p_0)
        \right)
    \geq
        \tilde{C}_2^{-1}
        h_{\textup{Cheeger}}
        \left(
            \Omega 
        \setminus 
            B_{R(C)}(p_0)
        \right)
        ,
    \end{align}
    where $\tilde{C}_2(C)\rightarrow 1$ as $C\rightarrow 1$.
\end{lemma}
\begin{proof}
    We do the proof for $\mu = \mu_{HT}$, the proof for the Busemann-Hausdorff measure is the same.
    By Propositions \ref{prop:HilbertGeometryIsAsymptoticallyRiemannian} and \ref{prop:controllOfPrincipalSymbol}, we can conclude that for all $C>1$, there exist $C>1$, $C_{HT}(C)$ and $R(C)>0$ such that for all $p \in \Omega \setminus B_{R(C)}(p_0)$
    \begin{align}
        c_m^{m/2}
        C_{HT}^{-1}
    \leq
        \nu_{HT}(p)
    \leq
        c_m^{m/2}
        C_{HT}.
    \end{align}
    Thus, for all smooth compact $D \subset \Omega \setminus B_{R(C)}(p_0)$ we have
    \begin{align}
        h_{\textup{Cheeger}}
        \left(
            \Omega
        \setminus
            B_{R(C)}(p_0)
        \right)
    \leq
        \frac
        {
            \int_{\partial D}
            \di\textup{area}_{\sigma_{F_\Omega}^*}
        }
        {
            \int_{D}
            \di \vol_{\sigma_{F_\Omega}^*}
        }
    \leq
        C_{HT}^2
        \frac
        {
            \int_{\partial D}
            \nu(p)\di \textup{area}_{\sigma_{F_\Omega}^*}(p)
        }
        {
            \int_{D}
            \nu(p)\di \vol_{\sigma_{F_\Omega}^*}(p)
        }.
    \end{align}
    Taking the infimum in $D$ we conclude
    \begin{align}
        h_{\textup{Cheeger}}
        \left(
            \Omega
        \setminus
            B_{R(C)}(p_0)
        \right)
    \leq
        C_{HT}^2
        h_{\textup{Cheeger}}
        \left(
            \Omega \setminus B_{R(C)}(p_0)
        \right).
    \end{align}
    Since $\lim_{C \rightarrow 1}C_{HT}(C) = 1$, this finishes the proof.
\end{proof}

\begin{lemma}
\label{lem:boundOnCheegerConstant}
    For any $C> 1$, there exist $R(C)>0$ and $\tilde{C}_3(C)>1$ such that
    \begin{align}
        h_{\textup{Cheeger}}
        \left(
            \Omega
            \setminus
            B_{R(C)}(p_0)
        \right)
    \geq
        c_m\tilde{C}_3^{-1}
        (m-1).
    \end{align}
    Furthermore, $\tilde{C}_3(C) \rightarrow 1$ as $C \rightarrow 1$.
\end{lemma}
\begin{proof}
    Use Lemma \ref{lem:compareCometricWithStructure} and the proof in \cite[Lemma 5.8.]{barthelmeSpectralHilbertGeomtries}.
\end{proof}

\begin{prop}
    Let $(\Omega, \dist_\Omega)$ be a regular Hilbert geometry and $\mu$ either the Busemann-Hausdorff measure or the Holmes-Thompson. Let $\tilde{\mathfrak{L}}$ be the SAMV Laplacian associate with the Finsler structure $(\Omega, F_\Omega)$ and measure $\mu$. Then
    \begin{align}
        \inf
        \sigma_{\textup{ess}}
        \left(
            \tilde{\frak{L}}
        \right)
        =
        c_m
        \frac{(m-1)^2}
        {4}.
    \end{align}
\end{prop}
\begin{proof}
    By Proposition \ref{prop:upperBoundOfEssentialSpectrum} we obtain the lower bound. Apply Proposition \ref{prop:DonnelyLiDecomposition} and Lemmas \ref{lem:comparisonOfCheegerConstants} and \ref{lem:boundOnCheegerConstant} to conclude the upper bound.
\end{proof}

\bibliographystyle{plain} 
\bibliography{Ref}

\end{document}